\documentclass[11pt,a4paper,reqno]{amsart}
\usepackage[T1]{fontenc}
\usepackage{lmodern}
\usepackage{amsmath,amssymb,mathtools}
\usepackage{enumitem,xcolor}
\usepackage[numbers,sort]{natbib}
\usepackage[a4paper,textwidth=163mm,textheight=242mm,headheight=14pt,headsep=6mm,centering]{geometry}
\usepackage[colorlinks=true,linkcolor=blue,citecolor=blue,urlcolor=black,
            bookmarksnumbered=true,pdfencoding=auto]{hyperref}
\usepackage{bookmark}
\hypersetup{pdfauthor={Kaiwen Guo},
 pdftitle={Uniqueness and stability of Trudinger--Moser extremals on higher-dimensional balls},
 pdfkeywords={Trudinger--Moser inequality, positive critical points, uniqueness of extremals, stability, n-Laplacian}}
\allowdisplaybreaks[2]
\setlist[enumerate]{leftmargin=*,topsep=4pt,itemsep=3pt}
\newtheorem{theorem}{Theorem}
\newtheorem{prop}{Proposition}[section]
\newtheorem{lemma}[prop]{Lemma}
\newtheorem{cor}[prop]{Corollary}
\numberwithin{equation}{section}
\newcommand{\dd}{\,\mathrm d}
\newcommand{\R}{\mathbb R}
\newcommand{\E}{\mathcal E}
\newcommand{\eps}{\varepsilon}
\newcommand{\OO}{O_1}
\newcommand{\farB}{\mathcal B}
\newcommand{\F}{\mathcal F}
\newcommand{\Max}{\mathcal M}
\newcommand{\HH}{\mathcal H}
\newcommand{\D}{\mathcal D}
\newcommand{\A}{\mathcal A}
\newcommand{\cS}{\mathbb S^{n-1}}

\title[Uniqueness and stability of Trudinger--Moser extremals]%
{Uniqueness and stability of Trudinger--Moser\\
 extremals on higher-dimensional balls}
\author[Kaiwen Guo]{Kaiwen Guo}
\address{Mathematical Research Center, Shandong University, Jinan 250100, P. R. China}
\email{kwguo@mail.nankai.edu.cn}
\date{}

\begin{document}
\begin{abstract}
Let $B$ be a ball in $\R^n$, $n\ge3$, and let $q=n/(n-1)$. We consider
\[
 \frac1{|B|}\int_B e^{|v|^q}\dd x,\qquad
 v\in W^{1,n}_0(B),\qquad \|\nabla v\|_{L^n(B)}^n=t\,n^{n-1}|\cS|.
\]
For $0<t\le1$ there is exactly one positive critical point. It is a nondegenerate maximizer. The deficit divided by $t^{1/(n-1)}$ controls the $n$th power of the gradient distance to the two maximizers after rescaling to unit energy. The power $n$ is optimal.
For $t$ slightly above one there are exactly two positive critical points, a strict local maximizer and a saddle point of constrained Morse index one.
We prove that the energy increases with the central value up to the threshold and decreases towards it at large central values.
On the unit ball the count and stability bound hold uniformly for the integrands $(1-\beta)|x|^{-n\beta}e^{(1-\beta)|v|^q}$, $0\le\beta<1$.
\end{abstract}

\maketitle

\section{Introduction}\label{sec:intro}

We prove uniqueness of the positive extremal in the sharp Trudinger--Moser inequality on a ball in dimension $n\ge3$. At each energy up to and including the critical energy, every positive critical point is a maximizer. Just above this energy, the extremal continues as a strict local maximizer and a second critical point concentrates at the centre of the ball.

Let $B$ be the unit ball in $\R^n$, $n\ge3$. We write $\|\cdot\|_p$ for the $L^p(B)$ norm and set
\[
 m=n-1,\qquad q=\frac{n}{n-1},\qquad
 \alpha_n=n|\cS|^{1/m},\qquad c_n=\alpha_n^{1/q}.
\]
For $t>0$ consider
\[
 \mathcal J(v)=\frac1{|B|}\int_B e^{|v|^q}\dd x,\qquad
 \mathcal T_t=\{v\in W^{1,n}_0(B):\|\nabla v\|_n^n=c_n^nt\}.
\]
Thus $c_n^n=n^m|\cS|$. Writing $v=c_n t^{1/n}u$ gives $\|\nabla u\|_n=1$ and $|v|^q=\alpha_n t^{1/m}|u|^q$.
In this normalization the sharp form of Trudinger's embedding \cite{Tr}, due to Moser \cite{Mo}, gives
\[
 \sup_{\mathcal T_t}\mathcal J<\infty\quad\Longleftrightarrow\quad 0<t\le1.
\]
Carleson and Chang \cite{CC} proved attainment at $t=1$.
Adimurthi, Karthik and Giacomoni \cite[Remark 1.4 and the conjecture following (1.7)]{AKG} asked whether the positive maximizer is unique. We address this question for the whole interval $0<t\le1$ by allowing the multiplier to vary with the solution.

\subsection{Critical points at prescribed energy}\label{sec:fixedenergy}
A nonnegative critical point satisfies
\begin{equation}\label{eq:superPDE}
 -\Delta_n v=\mu v^{1/m}e^{v^q}\quad\text{in }B,\qquad v\in\mathcal T_t,\quad v\ge0 ,
\end{equation}
where $\Delta_n v=\operatorname{div}(|\nabla v|^{n-2}\nabla v)$ and the multiplier $\mu>0$ is unknown.
Every such solution is positive, radial and strictly decreasing in the radius, as we prove in Sections~\ref{sec:sym} and~\ref{sec:initial}.
We use the Lagrangian
\[
 \frac1n\|\nabla v\|_n^n-\frac{\mu |B|}{q}\mathcal J(v).
\]
The constrained Morse index is the largest dimension of a tangent subspace on which its second variation is negative definite. Nondegeneracy means that the restricted form has trivial kernel. The space of variations is defined before Theorem~\ref{th:unique} and studied in Section~\ref{sec:var}.

\begin{theorem}[Positive critical points]\label{th:super}
Let $n\ge3$. There exists $\delta_n>0$, depending only on $n$, with the following properties.
\begin{enumerate}[label=\textup{(\roman*)}]
 \item For $0<t\le1$ the functional $\mathcal J$ on $\mathcal T_t$ has exactly one nonnegative critical point. It is nondegenerate and is the unique maximizer up to sign. Denote it by $v_*$ when $t=1$.
 \item For $1<t<1+\delta_n$ there are exactly two nonnegative critical points $v_-,v_+$, with $v_-(0)<v_+(0)$. Both are nondegenerate.
 The function $v_-$ is a strict local maximizer in the $W^{1,n}_0(B)$ topology and $v_-\to v_*$ in $C^1(\overline B)$ as $t\downarrow1$.
 The function $v_+$ is a saddle point of constrained Morse index one. With $H_m=\sum_{j=1}^m j^{-1}$ and $A_n=e^{-H_m}\Gamma(q+1)$,
 \[
 v_+(0)\sim\left(\frac{A_n}{t-1}\right)^{1/q^2},\qquad
 c_n^{-n}|\nabla v_+|^n\dd x\rightharpoonup\delta_0
 \quad(t\downarrow1).
 \]
 \item The number of nonnegative critical points is bounded in terms of $n$ alone for all $t>0$. Only finitely many values of $t$ admit a degenerate nonnegative critical point. At every other $t>1$, the numbers of nonnegative critical points of even and odd constrained Morse index are equal.
\end{enumerate}
\end{theorem}

Here and below measures on $\overline B$ are tested against $C(\overline B)$, and $X\sim Y$ means that $X/Y\to1$ in the indicated limit.
Translation and dilation preserve both the averaged integral and the Dirichlet energy, so the result holds on any ball, with concentration at its centre.

Prescribing the coefficient $\mu$ in \eqref{eq:superPDE} leads to a different count.
On the two-dimensional disk Chen, Lu, Xue and Zhu \cite{CLXZ} proved uniqueness for each coefficient between zero and the first Dirichlet eigenvalue.
In higher dimensions Theorem~1.1 of Adimurthi, Karthik and Giacomoni \cite{AKG} concerns uniqueness among radial solutions of sufficiently large central value for small positive coefficients under Hypothesis~1 with (H1), (H3) and (1.5).
The nonlinearity in \eqref{eq:superPDE} fails (H3) \cite[Example~\textup{(i)}]{AKG}.
In fact, for $n\ge3$ and all sufficiently small $\mu>0$, there are exactly two positive solutions on the unit ball. Only one has energy at most $c_n^n$.
The complete count for small $\mu$ follows from Corollary~\ref{cor:multiplicity} and Proposition~\ref{prop:far}, as explained in Section~\ref{sec:node}.

\subsection{The energy and the multiplier}
For each $s>0$ there is a unique choice $\mu=\Xi(s)$ for which the positive radial solution $Y_s$ with $Y_s(0)=s$ vanishes first at radius one. Write
\[
 \E(s)=c_n^{-n}\|\nabla Y_s\|_n^n .
\]
Theorem~\ref{th:super} concerns the roots of $\E(s)=t$. The key estimate is
\[
 \E(s)\le1\quad\Longrightarrow\quad \E'(s)>0 .
\]
Since a maximizer exists at $t=1$, there is a crossing of this level. Every crossing is upward, so there is only one, at a height $s_*$. On $(0,s_*)$ the multiplier $\Xi$ has a unique turning point. There the linearized equation at fixed coefficient has a nonzero solution with zero boundary values. This solution is $\partial_sY_s$, whose energy variation is $c_n^n\E'(s)>0$. The kernel at fixed coefficient is therefore transverse to the constraint.

For the count above the critical energy we also need the direction from which the energy approaches one. We prove
\[
 \E(s)-1\sim A_ns^{-q^2},\qquad s\E'(s)\sim-q^2 A_ns^{-q^2}
 \qquad (s\to\infty).
\]
The term of order $s^{-q}$ cancels for the power $1/m$ in \eqref{eq:superPDE}. The first nonzero correction comes from the part of the profile where the solution is small.
Its sign gives a second solution by continuity. To prove that there is exactly one such solution at large heights, we estimate the derivative of the remainder. Strict decrease at large heights and the exclusion of a second finite crossing then give the exact count in Theorem~\ref{th:super}~\textup{(ii)}.

On the disk, Struwe \cite[Theorems 1.7 and 1.8]{St} obtained a local maximizer at every energy slightly above $4\pi$ and a second critical point at almost every such energy.
Lamm, Robert and Struwe \cite{LRS} used a heat flow to obtain at least two positive critical points at every energy in a right neighbourhood of $4\pi$ on smooth bounded planar domains.
On the disk Malchiodi and Martinazzi \cite[Theorems 1 and 2]{MaM} proved that the energy tends to $4\pi$ as the central value tends to infinity. They found a threshold $\Lambda^\sharp>4\pi$ with at least two positive critical points at every energy in $(4\pi,\Lambda^\sharp)$ and none above $\Lambda^\sharp$.
Mancini and Martinazzi \cite[Theorems 1 and 5]{MM} showed that the approach to $4\pi$ is from above and obtained multiplicity for a class of perturbed functionals.

\subsection{Extremals and the singular weight}
To compare the maximizers at different energies we now keep the gradient norm fixed.
Let
\[
 \A=\{u\in W^{1,n}_0(B):\|\nabla u\|_n\le1\},\qquad
 0\le\beta<1,\qquad \kappa=1-\beta .
\]
For the weight $|x|^{-n\beta}$ the sharp exponent on $\A$ is $\kappa\alpha_n$ by Adimurthi and Sandeep \cite[Theorem 2.1]{AS}.
At this exponent Csat\'o and Roy \cite[Theorem 1]{CR} proved attainment on smooth bounded domains containing the origin in dimension two, and Csat\'o, Nguyen and Roy \cite[Theorem 1]{CRN} proved it in higher dimensions.
For $0\le\lambda\le1$ put
\[
 E_\lambda(a)=
 \begin{cases}(e^{\lambda a}-1)/\lambda,&\lambda>0,\\ a,&\lambda=0,\end{cases}
 \qquad
 \F_{\lambda,\beta}(u)=\frac{\kappa}{|B|}\int_B |x|^{-n\beta} E_\lambda(\alpha_n\kappa |u|^q)\dd x .
\]
The exponent is $\alpha=\lambda\kappa\alpha_n$ when $\lambda>0$.
Dividing by $\lambda$ retains the limiting problem as $\lambda\downarrow0$, since
\[
 \F_{0,\beta}(u)=\frac{\alpha_n\kappa^2}{|B|}
 \|u\|_{L^q(B,|x|^{-n\beta}\dd x)}^q.
\]
Write $\Max_\lambda=\sup_{u\in\A}\F_{\lambda,0}(u)$.
For $\beta=0$ and $t=\lambda^m>0$, the two normalizations are related by
\[
 \mathcal J(c_n\lambda^{1/q}u)=1+\lambda\F_{\lambda,0}(u),\qquad
 \sup_{\mathcal T_t}\mathcal J=1+\lambda\Max_\lambda .
\]

With $v=c_nu$, a nonnegative critical point on $\|\nabla u\|_n=1$ satisfies
\begin{equation}\label{eq:mainPDE}
 \begin{cases}
 -\Delta_n v=\Lambda\,\kappa^2|x|^{-n\beta}v^{1/m}e^{\lambda\kappa v^q}
       &\text{in }B,\\
 v\in W^{1,n}_0(B),\quad v\ge0,\quad \|\nabla v\|_n=c_n .
 \end{cases}
\end{equation}
The multiplier $\Lambda$ is part of the unknown.
Since $n>2$, the second variation of the Dirichlet energy degenerates where $\nabla v=0$.
We take variations in the completion of $C^\infty_c(B\setminus\{0\})$ in the norm
\[
 \|\phi\|_v^2=\int_B|\nabla v|^{n-2}|\nabla\phi|^2\dd x.
\]
The tangent space consists of those $\phi$ for which $\int_B|\nabla v|^{n-2}\nabla v\cdot\nabla\phi\dd x=0$.
Denote by $Q_{\lambda,\beta}$ the continuous extension to this space of the second variation at $v$ of
\[
 \frac{\|\nabla v\|_n^n}n-\frac{\Lambda\kappa}{q}
 \int_B |x|^{-n\beta}E_\lambda(\kappa|v|^q)\dd x.
\]

\begin{theorem}[Uniqueness and coercivity]\label{th:unique}
Let $0\le\lambda\le1$ and $0\le\beta<1$. There is exactly one pair $(v,\Lambda)\in W^{1,n}_0(B)\times\R$ satisfying \eqref{eq:mainPDE} in the weak sense. It is given by
\[
 v=c_n U_{\lambda,\beta},\qquad
 U_{\lambda,\beta}(x)=\kappa^{-1/q}U_\lambda(|x|^\kappa),\qquad
 \Lambda=\Lambda_\lambda>0,
\]
where $U_\lambda=U_{\lambda,0}$ is positive and strictly decreasing in the radial variable.
The maximum of $\F_{\lambda,\beta}$ on $\A$ is $\Max_\lambda$ and its maximizers are precisely $\pm U_{\lambda,\beta}$.
Moreover, for some $b>0$ depending only on $n$,
\[
 Q_{\lambda,\beta}(\phi,\phi)\ge b\|\phi\|_v^2
\]
on the tangent space.
\end{theorem}

In particular, $v_*=c_nU_1$. For each $t>0$ the weighted functional
\[
 \mathcal J_\beta(v)=\frac{\kappa}{|B|}\int_B |x|^{-n\beta}e^{\kappa |v|^q}\dd x
\]
on $\mathcal T_t$ has the same number of nonnegative critical points as $\mathcal J$. The correspondence preserves the constrained index and nullity, and the same $\delta_n$ works for every $\beta$ (Corollary~\ref{cor:superweight}).
For the weighted integral of $e^{\alpha|u|^q}$ on $\|\nabla u\|_n=1$ the corresponding exponent is $\alpha=\kappa\alpha_n t^{1/m}$.

\subsection{A uniform deficit estimate}
The second variation controls a weighted quadratic norm. Near the centre, where the gradient of the unweighted extremal vanishes, perturbations can have a much smaller quadratic term than their $n$th power term.
Both terms enter the deficit estimate. We formulate it on the entire energy ball, including sign-changing functions, using the supporting functionals at the two maximizers.
For $u\in\A$ let
\[
 L_{\lambda,\beta}(u)=\int_B|\nabla U_{\lambda,\beta}|^{n-2}
      \nabla U_{\lambda,\beta}\cdot\nabla u\dd x,\qquad
 \D_{\lambda,\beta}(u)=1-|L_{\lambda,\beta}(u)|.
\]
By H\"older's inequality $|L_{\lambda,\beta}(u)|\le1$, with equality precisely at the two maximizers.
For nonnegative quantities, $X\simeq Y$ means $cY\le X\le CY$ for some $0<c\le C<\infty$. Unless specified otherwise, the constants depend only on $n$ and the comparison holds uniformly over the indicated ranges. In particular, in Theorem~\ref{th:full} the same constants work for all $u\in\A$, $0\le\lambda\le1$ and $0\le\beta<1$.

\begin{theorem}[Stability]\label{th:full}
Let $0\le\lambda\le1$, $0\le\beta<1$ and $u\in\A$. With $h_\sigma=u-\sigma U_{\lambda,\beta}$ one has
\begin{align}
 \Max_\lambda-\F_{\lambda,\beta}(u)&\simeq \D_{\lambda,\beta}(u)\notag\\
 &\simeq 1-\|\nabla u\|_n^n+\min_{\sigma=\pm1}\left\{\|\nabla h_\sigma\|_n^n+
  \int_B|\nabla U_{\lambda,\beta}|^{n-2}|\nabla h_\sigma|^2\dd x\right\}.
 \label{eq:global}
\end{align}
In particular, for some $C(n)>0$,
\[
 \Max_\lambda-\F_{\lambda,\beta}(u)\ge
 C(n)\min_{\sigma=\pm1}\|\nabla(u-\sigma U_{\lambda,\beta})\|_n^n .
\]
The exponent $n$ cannot be decreased, even for fixed $\lambda,\beta$ and radial functions of unit energy.
\end{theorem}

In terms of the energy parameter, let $0<t\le1$, $\lambda=t^{1/m}$ and $u=v/(c_n t^{1/n})$ for $v\in\mathcal T_t$. Then
\[
 \frac{\sup_{\mathcal T_t}\mathcal J_\beta-\mathcal J_\beta(v)}{t^{1/m}}
 =\Max_\lambda-\F_{\lambda,\beta}(u).
\]
Thus the lower bound is uniform after rescaling both $v$ and the maximizing pair to unit energy.
For fixed $\lambda,\beta$ the optimal upper bound for the quotient of the deficit in \eqref{eq:global} by $\D_{\lambda,\beta}$ is $qn^n/\Lambda_\lambda$. It is approached by radial perturbations on shrinking balls, which also show the optimality of the power $n$ (Corollary~\ref{cor:sharp}).

For the Sobolev inequality on $\R^n$, Bianchi and Egnell \cite{BE} obtained a quadratic stability estimate for $p=2$.
Figalli and Zhang \cite{FZ} proved that the optimal power of the relative gradient distance in the normalized inequality is $\max\{2,p\}$ for $1<p<n$.
Here $p=n$. In addition to degeneracy of the gradient term at the centre, we have to account for the singular second derivative of $|v|^q$ at the boundary, since $q<2$.

\subsection{Outline of the proof}
The reduction to a single curve requires symmetry of every nonnegative critical point, including those above the critical energy. Rearrangement alone gives a radial maximizer.
In Section~\ref{sec:shoot} we use the radial change of variables of Csat\'o, Nguyen and Roy \cite[Lemma 15]{CRN}. For general functions it changes the angular part of the energy. Keeping this term in a level set argument related to \cite{KP,Se} gives radial symmetry. The first moments of the level sets determine their common centre.

Section~\ref{sec:reduction} reduces the count to two estimates on $\E$.
To obtain the first, we remove the coefficient from the radial equation by scaling the radius and differentiate the slope at a fixed solution value. A first zero of this derivative determines a truncated interval.
An identity for a signed measure gives a lower bound for the energy on this interval. The contribution from the inner region may fall short of one. The contribution from the outer region more than compensates for the loss. Section~\ref{sec:flux} reduces the comparison to \eqref{eq:targetthree} and \eqref{eq:targethigher}. Sections~\ref{sec:compare} and~\ref{sec:high} prove the respective inequalities.
This rules out a first zero at energy at most one and gives $\E'>0$ there.

Section~\ref{sec:turn} locates the turning point of the multiplier and relates it to the curvature of the optimal value.
In Section~\ref{sec:uniform} the strict inequality $\E'>0$ excludes a radial constrained kernel. Positivity on variations of zero spherical mean then gives coercivity. A compactness argument turns the local estimate into \eqref{eq:global}.

The second estimate on $\E$ concerns large central values. In Section~\ref{sec:super} we match the expansions near the centre and near the zero of the radial solution, controlling the derivative of the error in each region. Finally we count zeros of the linearized solution to distinguish the two critical points above the threshold.

\section{Compactness and radial symmetry}\label{sec:shoot}
We first prove compactness of unweighted maximizing sequences with varying exponents. We then deduce symmetry of all nonnegative critical points directly from the weak equation, including the weighted case and energies above the threshold.

\subsection{The concentration level and compactness}\label{sec:compact}
We begin with the unweighted problem $\beta=0$. For a nonnegative radially decreasing function $u$ set $w(\tau)=c_n u(e^{-\tau/n})$. Since $c_n^n=n^m|\cS|$ and $c_n^q=\alpha_n$,
\begin{equation}\label{eq:rad}
 \|\nabla u\|_n^n=\|w'\|_{L^n(0,\infty)}^n,\qquad
 \frac1{|B|}\int_B e^{\alpha_n u^q}\dd x
 =\int_0^\infty e^{w^q-\tau}\dd\tau,\qquad w(0)=0 .
\end{equation}
By equimeasurability and the P\'olya--Szeg\H{o} inequality, passing to the decreasing rearrangement of $|u|$ leaves the supremum unchanged.

In dimension two the compactness criterion of Flucher \cite[Theorem 3]{Fl} compares the supremum with the concentration level.
Suppose that $u_j\in\A$ and $u_j\rightharpoonup u\ne0$ in $W^{1,n}_0(B)$. By the concentration-compactness principle of Lions \cite[Theorem I.6]{Lions}, the sequence $e^{\alpha_n|u_j|^q}$ is bounded in $L^p(B)$ for some $p>1$.
For $n\ge3$ the symmetrization in \cite[p.~198]{Lions} may decrease the energy of the weak limit and hence gives a smaller range in general.
\v{C}ern\'y, Cianchi and Hencl \cite[Theorem 1.1 and Eqs.~(1.5)--(1.7)]{CCH} proved that for each such sequence the bound holds for every $1<p<(1-\|\nabla u\|_n^n)^{-1/m}$, with upper endpoint $+\infty$ if $\|\nabla u\|_n=1$.
Indeed, from any subsequence along which the integrals tend to infinity one could extract a further subsequence with almost everywhere convergence and weak-$*$ convergence of the energy measures on $\overline B$, as required in that theorem.
The bound may depend on the sequence. For the compactness assertion below we shall obtain uniform integrability directly by estimating the tail of the integral in \eqref{eq:rad}.
Recall that $\Max_\lambda=\sup_{\A}\F_{\lambda,0}$ and $H_m=\sum_{k=1}^m1/k$.

\begin{prop}\label{prop:compact}
We have $e^{H_m}<\Max_1<\infty$.
The map $\lambda\mapsto\Max_\lambda$ is continuous on $[0,1]$.
If $\lambda_j\in[0,1]$, $\lambda_j\to\lambda$, $u_j\in\A$ and
$\Max_{\lambda_j}-\F_{\lambda_j,0}(u_j)\to0$, then a subsequence converges strongly in $W^{1,n}_0(B)$ to a maximizer for $\Max_\lambda$.
\end{prop}
\begin{proof}
We treat $\lambda=1$ first, writing $t$ for the logarithmic variable in \eqref{eq:rad}. Following the linearization in Hudson and Leckband \cite[Lemma 1.1, Eqs.~(4)--(8)]{HL}, we prove the estimate with the constant needed for the tail integral. If $\varphi$ is locally absolutely continuous, $\varphi(0)=0$ and $\varphi'\in L^n(0,\infty)$, then
\begin{equation}\label{eq:onofri}
 \log\int_0^\infty e^{\varphi(t)-t}\dd t
 \le H_m+\frac{m^m}{n^n}\|\varphi'\|_{L^n(0,\infty)}^n.
\end{equation}
Denote the integral on the left by $D$ and put $f=e^{\varphi-t}/D$, $P(t)=\int_t^\infty f$.
Since $|\varphi(t)|\le\|\varphi'\|_{L^n(0,\infty)} t^{1/q}$, both $f$ and $P$ decay exponentially.
Interchanging the order of integration and using Young's inequality gives
\[
 \log D=\int_0^\infty (P\varphi'-P-f\log f)\dd t,\qquad
 P\varphi'\le(m^m/n^n)|\varphi'|^n+P^q.
\]
For $d=P-P^q$, the inequality $\log(d/f)\le d/f-1$ gives $-d-f\log f\le-f-f\log d$.
Changing variables to $p=P(t)$ bounds the remaining integral by
\[
 -1-\int_0^1\log\big(p(1-p^{1/m})\big)\dd p
 =-m\int_0^1 z^{m-1}\log(1-z)\dd z=H_m.
\]
For the last equality integrate by parts with $1-z^m$ and expand a finite geometric sum.
The logarithmic singularities at both ends are integrable.

We next estimate the integral for sequences converging to zero on compact intervals.
Suppose $w_j$ are locally absolutely continuous with $w_j(0)=0$, $w_j'\ge0$, $\|w_j'\|_{L^n(0,\infty)}\le1$ and $w_j\to0$ locally uniformly. We claim that
\begin{equation}\label{eq:conclevel}
 \limsup_j\int_0^\infty e^{w_j^q-t}\dd t\le1+e^{H_m}.
\end{equation}
Let $a_j$ be the first $t\ge2$ with $w_j(t)^q=t-2\log t$, setting $a_j=\infty$ if there is none.
The right hand side is bounded away from zero, so $a_j\to\infty$.
For large $j$ the integrand is bounded by $t^{-2}$ on $[2,a_j)$ and by one on $[0,2]$.
Consequently $\int_0^{a_j}e^{w_j^q-t}\dd t\to1$.

It remains to consider a subsequence with $a=a_j<\infty$.
Write $b=w_j(a)$, $\delta=\|w_j'\|_{L^n(a,\infty)}^n$ and $\eta=1-\delta^{1/m}$.
By H\"older's inequality,
\[
 \delta\le1-(1-2\log a/a)^m\le2m\log a/a,\qquad
 0\le h(s):=w_j(a+s)-b\le\delta^{1/n}s^{1/q}.
\]
Integrate $(b+h)^{q-1}\le b^{q-1}+h^{q-1}$ to get
$w_j(a+s)^q\le b^q+q b^{q-1}h(s)+\delta^{1/m}s$.
For large $j$ we have $\eta>0$. Use $\varphi(t)=q b^{q-1}h(t/\eta)$ in \eqref{eq:onofri} to obtain
\[
 \int_a^\infty e^{w_j^q-t}\dd t
 \le\eta^{-1}\exp\left(H_m+b^q-a+\frac{b^q\delta}{m\eta^m}\right).
\]
Since $b^q-a=-2\log a$, the last two terms in the exponent have sum at most
$2\log a\,(\eta^{-m}-1)=O_m(\log a\,(\log a/a)^{1/m})=o(1)$.
This proves \eqref{eq:conclevel}.

To exceed the right hand side of \eqref{eq:conclevel}, we use the following test function. For $X>1$ put
\[
 b=\log(1+X),\quad a=\frac X{1+X},\quad
 H(a)=\sum_{k=1}^m \frac{a^k}k,\quad D=b-H(a)>0,
\]
\[
 z(t)=b-\log(1+X e^{-t/m}),\qquad
 w(t)=m^{1/q}D^{-1/n} z(t).
\]
We take $z$ from \cite[Eq.~(6)]{HL} with their $B=1/X$ and $c=n$, and normalize the energy on the entire half-line.
First set $r=Xe^{-t/m}$ and then $p=r/(1+r)$. This gives
\[
 \|w'\|_{L^n(0,\infty)}^n
 =\frac1D\int_0^X\frac{r^m}{(1+r)^n}\dd r
 =\frac1D\int_0^a\frac{p^m}{1-p}\dd p=1 .
\]
The tangent line at $z=D$ yields $w^q=mD^{-1/m}z^q\ge nz-D$.
Using $\frac{\dd}{\dd r}(r/(1+r))^m=m r^{m-1}/(1+r)^n$ gives
\[
 \int_0^\infty e^{nz-D-t}\dd t
 =e^{mb+H(a)}\int_0^\infty \frac{e^{-t}}{(1+X e^{-t/m})^n}\dd t=e^{H(a)} .
\]
On $0\le t\le mb/2$ the integrand on the left is at most $C_m e^{-b+t/m}$, with integral $O_m(e^{-b/2})$.
On this interval we use $e^{w^q}\ge1+w^q$ instead.
As $z(t)\to t/m$ uniformly on $[1,2]$, for all sufficiently large $X$ and some $c_m>0$,
\[
 \int_0^\infty e^{w^q-t}\dd t
 \ge e^{H(a)}+1-e^{-mb/2}+c_m D^{-1/m}-C_m e^{-b/2}.
\]
Since $0\le H_m-H(a)\le m(1-a)=m e^{-b}$ and $D\le b$, the right hand side is strictly larger than $1+e^{H_m}$.

Let $u_j$ be any maximizing sequence for $\Max_1$, allowing at this stage for a sequence of integrals tending to infinity.
Apply \eqref{eq:rad} to the decreasing rearrangements of $|u_j|$ to obtain $w_j$.
Since $|w_j(t)-w_j(s)|\le|t-s|^{1/q}$, a subsequence converges uniformly on compact intervals.
The limit is nonzero by the strict inequality and \eqref{eq:conclevel}.
Hence there are $L>0$ and $\lambda_*<1$ with $\|w_j'\|_{L^n(L,\infty)}^n\le\lambda_*$ for large $j$, since $\|w_j'\|_{L^n(0,L)}^n\ge w_j(L)^n/L^m$.
Using
\[
 w_j(t)\le L^{1/q}+\lambda_*^{1/n}(t-L)^{1/q},\qquad t\ge L,
\]
choose $p>1$ and $\theta<1$ with $p\lambda_*^{1/m}<\theta$.
Then $p w_j(t)^q\le\theta t$ for uniformly large $t$.
Equimeasurability gives a uniform $L^p(B)$ bound on $e^{\alpha_n|u_j|^q}$ along this subsequence. In particular $\Max_1<\infty$.
Passing to a further subsequence, we have $u_j\rightharpoonup u$ in $W^{1,n}_0(B)$ and $u_j\to u$ almost everywhere.
By uniform integrability $u$ attains $\Max_1$. Every maximizer has unit energy, since multiplication by a factor greater than one strictly increases the integral of a nonzero function. Thus the gradient norms converge, and uniform convexity gives strong convergence.

Now let $\lambda_j\to\lambda$ and $u_j$ be as in the statement. For $t\ge0$ the representation $E_\lambda(t)=\int_0^t e^{\lambda r}\dd r$ gives monotonicity in $\lambda$.
Testing on each fixed $u\in\A$ and using $0\le E_{\lambda_j}(t)\le E_1(t)$ for $t\ge0$ gives
$\liminf_j\Max_{\lambda_j}\ge\Max_\lambda$.
For $\lambda=1$ the reverse upper bound follows from $\Max_{\lambda_j}\le\Max_1$. Moreover $\F_{1,0}(u_j)\ge\F_{\lambda_j,0}(u_j)$, so the preceding argument applies.
For $\lambda<1$, pass to a subsequence along which $\Max_{\lambda_j}$ tends to its upper limit, $u_j\rightharpoonup u$ in $W^{1,n}_0(B)$ and $u_j\to u$ almost everywhere, with $u\in\A$.
Choose $\lambda<\lambda'<1$. For large $j$,
$E_{\lambda_j}(t)\le t e^{\lambda't}$ for $t\ge0$.
Choose $p>1$ with $p\lambda'<1$. Since $t^p e^{p\lambda't}\le C_{p,\lambda'}e^t$ for $t\ge0$, the critical bound just proved gives uniform integrability for $t=\alpha_n|u_j|^q$.
Hence $\limsup_j\Max_{\lambda_j}=\F_{\lambda,0}(u)\le\Max_\lambda$.
Again $u$ is a maximizer and convergence is strong.
\end{proof}

\subsection{The change of radius and the Euler--Lagrange equation}\label{sec:transform}
The change of radius removes the weight from the potential. Its effect on the angular derivatives will be used both for symmetry and for stability.
For $u\in W^{1,n}_0(B)$ and $\kappa=1-\beta$ define $v=T_\kappa u$ by
\[
 v(r^\kappa,\omega)=\kappa^{1/q}u(r,\omega),\qquad
 0<r<1,\quad \omega\in\cS .
\]
Setting $s=r^\kappa$ gives
\begin{equation}\label{eq:transformb}
 \begin{aligned}
 \F_{\lambda,\beta}(u)&=\F_{\lambda,0}(v),\\
 \|\nabla v\|_n^n&=\int_B\left(|u_r|^2+\kappa^2\,r^{-2}|\nabla_{\cS} u|^2\right)^{n/2}\dd x
 \le\|\nabla u\|_n^n.
 \end{aligned}
\end{equation}
Indeed $v_s=\kappa^{-1/n}r^{1-\kappa}u_r$,
$s^{-1}\nabla_{\cS}v=\kappa^{1/q}r^{1-\kappa}r^{-1}\nabla_{\cS}u$ and
$s^m\dd s=\kappa r^{n\kappa-1}\dd r$.
For the energy formula one can start with smooth functions compactly supported away from zero. The cutoff which is zero for $r\le\eps^2$, one for $r\ge\eps$ and affine in $\log r$ in between has energy $|\cS||\log\eps|^{1-n}$.
Multiplication by this cutoff followed by smoothing gives the required density.
The integral identity follows by the change of variables for nonnegative functions. The inverse $T_{1/\kappa}$ is bounded for each fixed $\kappa>0$ by the same energy formula.
By Proposition~\ref{prop:compact} and rearrangement there is a radial maximizer for $\Max_\lambda$. Applying $T_{1/\kappa}$ to this maximizer proves $\max_{\A}\F_{\lambda,\beta}=\Max_\lambda$.

For each fixed $v\in W^{1,n}_0(B)$ we have $e^{b|v|^q}\in L^1(B)$ for every $b>0$. Indeed, the gradient norm of $(|v|-M)_+$ tends to zero, and $|v|\le2(|v|-M)_+$ on $\{|v|>2M\}$. Apply the critical inequality to this truncation.
If $v_j\to v$ in $W^{1,n}_0(B)$, then $e^{b|v_j|^q}$ is bounded in every finite $L^p(B)$ for fixed $b>0$. Indeed, use $|v_j|^q\le2^{q-1}(|v|^q+|v_j-v|^q)$, H\"older's inequality and the critical inequality for the difference.
As $|x|^{-n\beta}\in L^{1+\delta}(B)$ for some $\delta>0$, multiplication by this weight and any fixed nonnegative power of $|v_j|$ still gives boundedness in $L^{1+2\eta}(B)$ for $0<2\eta<\delta$.
These bounds justify differentiation along lines by dominated convergence, using $|v|+|\phi|$ for the line $v+t\phi$, $|t|\le1$.
They also give convergence of the first derivatives of the integrands in $L^{1+\eta}$ by convergence in measure and uniform integrability.
Since $W^{1,n}_0(B)$ embeds into $L^{(1+\eta)/\eta}(B)$, the functionals are continuously differentiable at every energy.
For a nonnegative critical point $u$ on the unit sphere, let $v=c_nu$ and vary $v$ along
$c_n(v+t\phi)/\|\nabla(v+t\phi)\|_n$.
The first variations of $\|\nabla v\|_n^n/n$ and $|B|\F_{\lambda,\beta}(v/c_n)/q$ are proportional. Both are positive in the direction $v$, giving \eqref{eq:mainPDE} with a positive multiplier. Conversely, the equation gives stationarity along the sphere. Testing with $v$ shows that $\Lambda>0$ for every nonzero nonnegative solution.

\subsection{Symmetry of nonnegative weak solutions}\label{sec:sym}
Let $v\ge0$ be a nonzero weak solution of the equation in \eqref{eq:mainPDE}, now allowing any positive finite energy. We show that its level sets are concentric balls. This will allow us to parametrize all solutions by their central value.
Set $z=T_\kappa v$, $\omega=x/|x|$ and
\[
 C_\kappa(x)=\omega\otimes\omega+\kappa^{-2}(\mathrm{Id}-\omega\otimes\omega),\qquad
 |\xi|_\kappa^2=\xi\cdot C_\kappa(x)\xi .
\]
The inverse change of variables gives $\|\nabla v\|_n^n=\int_B|\nabla z|_\kappa^n\dd x$.
For $z\ge0$ write $f(z)=\Lambda z^{1/m}e^{\lambda z^q}$ and $F(t)=\int_0^t f(b)\dd b$.
Changing variables in the first variation yields
\begin{equation}\label{eq:angular}
 \int_B|\nabla z|_\kappa^{n-2} C_\kappa(x)\nabla z\cdot\nabla\phi\dd x
 =\int_B f(z)\phi\dd x,\qquad \phi\in W^{1,n}_0(B).
\end{equation}
In particular $f(z)\in L^p(B)$ for every finite $p\ge1$.
Let $\sigma=|\cS|$, $V(t)=|\{z>t\}|$, $J(t)=\int_{\{z>t\}} f(z)\dd x$ and $b_*=\operatorname*{ess\,sup}_B z$.
We compare two estimates for the total mass $J(0)$. Truncation on level sets gives a lower bound, while dilation towards the centre gives the reverse inequality. Equality will determine both the profile of the rearrangement and the centre of symmetry.

Extend $z$ by zero and write
\[
 E_t=\{z>t\},\qquad r(t)=(V(t)/|B|)^{1/n},\qquad
 A_i(t)=\int_{E_t} x_i\dd x\quad(1\le i\le n).
\]
We keep the first moments $A_i$ to locate the centres in the equality case.
Since $|A_i(s)-A_i(t)|\le V(s)-V(t)$ for $0<s<t$, these functions have bounded variation. Fix $t\in(0,b_*)$ at which $V$ and all the $A_i$ are differentiable.
Testing \eqref{eq:angular} with $\phi_h=\min\{h,(z-t)_+\}$ gives
$\int_{\R^n}|\nabla\phi_h|^n\dd x\le hJ(t)$, since $|\xi|_\kappa\ge|\xi|$.

Let $a(x)=1+\delta x_i$ with $|\delta|\le1/2$ and let $\zeta$ be a smooth compactly supported vector field on $\R^n$ with $|\zeta|\le1$.
Since $\phi_h/h\to\mathbf1_{E_t}$ in $L^1$, integration by parts and H\"older's inequality give
\begin{align*}
 \int_{E_t}\operatorname{div}(a\zeta)\dd x
 &\le J(t)^{1/n}\limsup_{h\downarrow0}
 \left(\frac1h\int_{E_t\setminus E_{t+h}} a^q\dd x\right)^{1/q}\\
 &\le J(t)^{1/n}
 \big[-V'(t)-q\delta A_i'(t)+C_n\delta^2(-V'(t))\big]^{1/q}.
\end{align*}
Here $a^q\le1+q\delta x_i+C_n\delta^2$ on $B$.
Taking $\delta=0$ and the supremum over $\zeta$ gives finite perimeter in $\R^n$. The isoperimetric inequality with its equality case \cite[Proposition 2.2]{BZ} gives
\[
 \sigma r(t)^m\le\operatorname{Per}(E_t)\le J(t)^{1/n}(-V'(t))^{1/q}.
\]
Raising to the power $q$ and using the measure identity $-\dd J=f(t)(-\dd V)$, we have
\[
 J^{1/m}(-V')\ge n\sigma^{1/m}V,\qquad
 -(J^q)'\ge qn\sigma^{1/m}f(t)V(t)
 \quad\text{a.e. in }(0,b_*).
\]
Extend $J,V$ by zero above $b_*$ when it is finite.
Integrating the absolutely continuous part of the derivative and using the layer cake formula gives
\begin{equation}\label{eq:symlower}
 J(0)^q\ge\int_0^\infty -(J^q)'\dd t
 \ge qn\sigma^{1/m}\int_B F(z)\dd x.
\end{equation}

For the reverse inequality we use dilations of the ball. Put $z_t(x)=z(x/t)$ and $\mathcal C_t=B\setminus tB$ for $0<t<1$.
Since $C_\kappa$ depends only on direction, $z_t$ and $z$ have the same energy for the metric $C_\kappa$.
Expand $|\xi|_\kappa^n/n$ at $\nabla z$ using the tangent plane inequality with $\xi=\nabla z_t$.
On $\mathcal C_t$ the convexity remainder is exactly $|\nabla z|_\kappa^n/q$.
Testing with $z-z_t$ gives
\begin{align}
 \frac1{q(1-t)}\int_{\mathcal C_t}|\nabla z|_\kappa^n\dd x
 &\le\int_B f(z)\frac{z-z_t}{1-t}\dd x\notag\\
 &\longrightarrow -\int_B x\cdot\nabla F(z)\dd x
 = n\int_B F(z)\dd x \quad(t\uparrow1).\label{eq:collar}
\end{align}
Here the difference quotient converges in $L^n$ to $-x\cdot\nabla z$.
For smooth functions this follows by differentiation and in general by density, since integration in the dilation parameter gives
$\|(z-z_t)/(1-t)\|_n\le4\|\nabla z\|_n$ for $t\ge1/2$.
The chain rule on truncations, together with $f(z)|\nabla z|\in L^1$, gives $F(z)\in W^{1,1}_0(B)$.

Now test with $\eta_t=\min\{1,(1-|x|)/(1-t)\}$.
Using $C_\kappa\omega=\omega$ and $\nabla z=0$ a.e. on $\{z=0\}$ we obtain
\[
 \left(\int_B f(z)\eta_t\dd x\right)^q
 \le\left(\frac{|\mathcal C_t\cap\{z>0\}|}{1-t}\right)^{1/m}
          \frac{\int_{\mathcal C_t}|\nabla z|_\kappa^n\dd x}{1-t}.
\]
Since $|\mathcal C_t|/(1-t)\to\sigma$, \eqref{eq:collar} gives
$J(0)^q\le qn\sigma^{1/m}\int_B F(z)\dd x$.

We now determine the equality case. Both inequalities in \eqref{eq:symlower} are equalities. Since $-\dd(J^q)$ is a positive measure of total mass $J(0)^q$ on $(0,\infty)$, its singular part vanishes.
On compact subintervals of $(0,b_*)$, $J$ and $f$ are bounded away from zero. Hence $J$ is locally absolutely continuous, and so is $V$ since $-\dd J=f(t)(-\dd V)$ as measures. Equality gives
$-V'/V=n\sigma^{1/m}J^{-1/m}$. The right hand side is continuous, whence $r$ is continuously differentiable and strictly decreasing.
If $b_*<\infty$, the absence of a jump at $b_*$ implies that the top level set is null. If $b_*=\infty$, then $V(t)\to0$ by integrability.
Equality in the perimeter bounds implies that for almost every $t$ the set $E_t$ agrees up to a null set with a ball of radius $r(t)$. Its centre has coordinates $A_i(t)/V(t)$. For such a level take $\zeta$ equal to the outer unit normal on the sphere, extending it smoothly by a radial cutoff about its centre. The divergence theorem gives
\[
 \int_{E_t}\operatorname{div}(a\zeta)\dd x
 =\sigma r(t)^m\big(1+\delta A_i(t)/V(t)\big).
\]
The upper bound for this integral is attained at $\delta=0$. Since $V'<0$, comparison of the derivatives there, using both signs of $\delta$, gives $A_i/V=A_i'/V'$ almost everywhere.
The bound on increments of $A_i$ and local absolute continuity of $V$ imply that $A_i/V$ is locally absolutely continuous. Its derivative vanishes almost everywhere, so the centre is independent of $t$. The layer cake formula now shows that $z$ is a translate of its decreasing rearrangement.
If $r(0)<1$, the closure of the translated ball of positivity meets $\partial B$ in at most one point. Dominated convergence along rays then gives $|\mathcal C_t\cap\{z>0\}|/(1-t)\to0$.
This contradicts the estimate with $\eta_t$, \eqref{eq:collar} and $J(0)>0$.
Consequently $r(0)=1$ and the translation is zero. The inverse of $t\mapsto r(t)$ gives a strictly decreasing representative of $z$ on $(0,1)$.
Both $v$ and $z$ are radial, $\|\nabla z\|_n^n=\|\nabla v\|_n^n$ and $-\Delta_n z=f(z)$.

If $u$ is a real maximizer, then so is $|u|$. The preceding argument applied to $c_n|u|$ gives a positive essential lower bound on each compact subset of $B$. Hence $u/|u|\in W^{1,n}_{\rm loc}(B)$. Its square is one, so its gradient vanishes and it is constant by connectedness.

\section{Parametrization by the central value}\label{sec:reduction}
\subsection{Central values and the first zero}\label{sec:initial}
Let $(v,\Lambda)$ solve \eqref{eq:mainPDE}. By Section~\ref{sec:sym}, $z=T_\kappa v$ is radial and has the same energy as $v$. With $w(\tau)=z(e^{-\tau/n})$ we have
\begin{equation}\label{eq:EL}
 -(w'^m)'=\frac{\Lambda}{n^n} w^{1/m}e^{\lambda w^q-\tau},\qquad
 w(0)=0,\qquad w'\ge0,\qquad \|w'\|_{L^n(0,\infty)}=1 .
\end{equation}
Splitting the integral of $w'$ at a fixed large number and using H\"older's inequality on the tail yields $w(\tau)=o(\tau^{1/q})$.
The right hand side is therefore $O(e^{-\tau/2})$ at infinity.
Since $w'$ is nonnegative, decreasing and in $L^n$, it tends to zero.
Integration from infinity shows that $w'$ is integrable and positive at finite $\tau$. In particular $0<w(\infty)<\infty$.
Only finiteness of the energy is needed for this argument.

We absorb the coefficient into the radius and use the central value as a parameter. For $s>0$ consider
\begin{equation}\label{eq:radial}
 \begin{gathered}
 (\rho^m |h|^{m-1}h)'=\rho^m g(V),\qquad h=-V',\\
 g(v)=v^{1/m}e^{v^q},\qquad V(0)=s,\quad V'(0)=0 .
 \end{gathered}
\end{equation}
Denote the solution by $V_s$ and its first zero by $R=R(s)$.
As long as $V_s>0$, integration gives
\[
 \rho^m |h|^{m-1}h=\int_0^\rho r^m g(V_s(r))\dd r>0\qquad(\rho>0).
\]
Thus $h>0$ and we may henceforth write $h^m$ for $|h|^{m-1}h$. Since $\rho h$ increases, a solution positive on the whole half-line would satisfy $-V_s'\ge c/\rho$ for $\rho\ge1$, which is impossible. Thus $R<\infty$ and $h(R)>0$.

We need differentiability in $s$ up to the first zero and, for the count in Section~\ref{sec:count}, real analyticity of the boundary data. Near the centre put $x=\rho^q$ and $U(x)=V_s(\rho)$. Integration of \eqref{eq:radial} gives
\[
 U'(x)=-\frac1q\left(\frac1q\int_0^1 t^{m-1}g(U(tx))\dd t\right)^{1/m},
 \qquad U(0)=s.
\]
Fix $s_b>0$. In a small complex disk about $s_b$, $g$ is holomorphic and the quantity in parentheses stays close to $g(s_b)/n$ if $U$ takes values in this disk. Choose the root positive on the positive real axis. Integrate in $x$ along the segment from zero to $x$. On a disk $|x|\le a$ the integral term is bounded by $Ca$ and has Lipschitz constant $Ca$ in the uniform norm. Thus for $s$ in a smaller disk and $a$ sufficiently small the map preserves a closed ball about the constant $s_b$ and is a contraction there. Iteration starting at $U=s$ gives a locally uniform limit holomorphic in $(s,x)$.

Away from the centre the differential equation is analytic while $V_s>0$ and $h>0$. Fix $0<\eta<s_b$. The implicit function theorem gives analytic dependence of the radius and the slope at $V_s=\eta$.
To continue down to zero use $v=V_s(\rho)$ as independent variable. Write $\rho(s,v)$ for the inverse and $h(s,v)$ for the slope in these coordinates. Then
\begin{equation}\label{eq:inv}
 \rho_v=-1/h,\qquad h_v=1/\rho-g(v)/(m h^m).
\end{equation}
The right hand side is continuous in $v$ and holomorphic in $(\rho,h)$ in a neighbourhood of the positive trajectory on $[0,\eta]$. Successive approximations on finitely many short intervals, shrinking the disk in $s$ if needed, give real analyticity of $R$ and $h(R)$ at $s_b$.
In particular the map $s\mapsto Y_s$, $Y_s(r)=V_s(Rr)$, is $C^1$ with values in $C^1[0,1]$. At $r=1$ this follows by inverting \eqref{eq:inv} with $\rho_v\ne0$, since $h,h_v,\partial_s h$ are continuous up to $v=0$.

Write $y=\rho h$, so that $y^m$ is the radial flux, and let $y_b=y(s,0)=R h(R)$. Then $y_v=-\rho^n g(v)/(m y^m)<0$. Define
\[
 \E(s)=\frac1{n^m}\int_0^R \rho^m h^n\dd\rho
       =\int_0^s(y/n)^m\dd v,\qquad
 M(s)=\frac{n}{R^n}\int_0^R \rho^m e^{V^q}\dd\rho .
\]
With $\Xi(s)=R(s)^n$ we have
$\E=c_n^{-n}\|\nabla Y_s\|_n^n$, $M=\mathcal J(Y_s)$ and
\begin{equation}\label{eq:EM}
 M=1+(y_b/R)^n,\qquad \E'=\frac{mR^n}{n^n} M'.
\end{equation}
For the first equality in \eqref{eq:EM} integrate $(y^n)_v=-q\rho^n g(v)$ and integrate $e^{V^q}$ by parts.
For the second, differentiate on the unit ball and use the equation for $Y_s$. This gives
\[
\E'=n^{1-m}R^n\int_0^1 r^m g(Y_s)\partial_s Y_s\dd r,\qquad
M'=nq\int_0^1 r^m g(Y_s)\partial_s Y_s\dd r.
\]
Thus $M$ and $\E'$ are real analytic for $s>0$, and so is $\E$.

If $0<\lambda\le1$, multiplication of $w$ in \eqref{eq:EL} by $\lambda^{1/q}$ changes the coefficient to $\Lambda\lambda^{m-1}/n^n$ and removes $\lambda$ from the exponent.
Put $s=\lambda^{1/q}w(\infty)$ and $\rho=(\lambda^{m-1}\Lambda)^{1/n}e^{-\tau/n}$. In this variable $\lambda^{1/q}w$ solves \eqref{eq:radial} with zero central flux. By uniqueness it coincides with $V_s$ and its first zero occurs at $\rho=R(s)$, corresponding to $\tau=0$. Thus
\begin{equation}\label{eq:root}
 Y_s=\lambda^{1/q}T_\kappa v,\qquad
 \E(s)=c_n^{-n}\|\nabla Y_s\|_n^n=\lambda^m,\qquad
 \Xi(s)=\lambda^{m-1}\Lambda .
\end{equation}
Conversely, each root of $\E(s)=\lambda^m$ gives a solution and a coefficient by \eqref{eq:root}, since for radial functions the flux in \eqref{eq:angular} is the usual radial flux and the central flux is zero.
For an extremal, $M(s)=1+\lambda\Max_\lambda$.

We shall also use the distribution of $v^q$ along the profile. Write
\[
 T=s^q,\qquad x=v^q,\qquad \tau(x)=n\log(R/\rho(s,v)),\qquad
 \omega(x)=e^{x-\tau(x)} .
\]
Integrating $(y^n)_v=-q\rho^n g(v)$ from $v$ to $s$ gives
\begin{equation}\label{eq:mass}
 \int_x^T\omega(\eta)\dd\eta=\frac{y(s,v)^n}{R^n},\qquad
 \int_0^T\omega(x)\dd x=M(s)-1 .
\end{equation}

\subsection{The sign of the energy derivative}
We seek a criterion for the sign of $\E'(s)$ that remains valid when $R'(s)=0$. This requires distinguishing the derivative on the original interval from the derivative after rescaling to the unit ball.
Let $Z=\partial_sV_s$ at fixed $\rho$ and $W_s=\partial_sY_s$ at fixed $r$. At $\rho=R$ we take the limits of $Z$ and $Z'$ from the interior, which exist by \eqref{eq:inv}. Thus
\[
 W_s(r)=Z(Rr)+rR'(s)V_s'(Rr),\qquad W_s(1)=0.
\]

At fixed $s$ put $h=-V_s'$ and
$\mathcal L\phi=(m\rho^m h^{m-1}\phi')'+\rho^m g'(V)\phi$.
Differentiation of \eqref{eq:radial} in $s$ and in $\rho$ gives
$\mathcal LZ=0$ and $\mathcal Lh=m\rho^{m-2}h^m$, respectively. Subtracting the two equations after multiplication by $h$ and $Z$ gives
\[
 (\rho^m h^{m+1}(Z/h)')'=-\rho^{m-2}h^mZ,\qquad
 I(\rho):=\int_0^\rho r^{m-2}h^m Z\dd r=-\rho^m h^{m+1}(Z/h)' .
\]
The boundary term at zero vanishes because $h\sim(g(s)/n)^{1/m}\rho^{1/m}$, $Z=1+O_s(\rho^q)$ and $Z'=O_s(\rho^{1/m})$ as $\rho\downarrow0$ for fixed $s$.
Since $h'(R)=-h(R)/R$, differentiation of $V_s(R)=0$ and \eqref{eq:EM} yields
\begin{equation}\label{eq:Z}
 R'=\frac{Z(R)}{h(R)},\qquad
 M'=-n h(R)^m\big(Z'(R)+Z(R)/R\big)=\frac{n}{R^m} I(R).
\end{equation}
All interior zeros of $Z$ are simple. This is also true at $R$ since $g'(V)=O_s((R-\rho)^{1/m-1})$ is integrable there. If both Cauchy data vanished at $R$, uniqueness for the linear system would contradict $Z(0)=1$.

Combining \eqref{eq:EM} and \eqref{eq:Z} gives
\[
 \E'(s)=\frac{mR(s)}{n^{n-1}}I(R(s)).
\]
To control this boundary value when $\E(s)\le1$, we prove positivity of $I$ on the whole interval. We can then argue up to its first positive zero, with strict positivity to the left.

\begin{prop}\label{prop:allstat}
For each $s>0$ with $\E(s)\le1$ we have
\[
 I(\rho)=\int_0^\rho r^{m-2}h(r)^m Z(r)\dd r>0\qquad(0<\rho\le R(s)).
\]
\end{prop}

Since $I(0)=0$ and $Z(0)=1$, $I$ is positive near zero. In Sections~\ref{sec:flux}--\ref{sec:high} we show that the existence of a first positive zero forces $\E(s)>1$. We first deduce the consequences for prescribed energy.
\begin{prop}\label{prop:branch}
There is a unique $s_*>0$ with $\E(s_*)=1$. Moreover,
\[
 \{s>0:\E(s)\le1\}=(0,s_*],\qquad
 \E'(s)>0,\quad M'(s)>0\qquad (0<s\le s_*).
\]
For $0<s\le s_*$ the quotient $Z/h$ is strictly decreasing on $(0,R(s)]$, so $Z$ has at most one zero there.
For each $0<\lambda\le1$ the equation $\E(s)=\lambda^m$ has a unique positive root $s_\lambda$.
\end{prop}
\begin{proof}
Proposition~\ref{prop:allstat} and \eqref{eq:Z}, \eqref{eq:EM} give
$M'>0$, $\E'>0$ and $(Z/h)'<0$ at every height with $\E\le1$.
As $g$ is strictly increasing, integration of the flux yields $y^m>\rho^n g(v)/n$, whence $0<-y_v<q$ in the interior.
Thus $\E(s)\le s(qs/n)^m=(s^q/m)^m\to0$ as $s\downarrow0$.
Proposition~\ref{prop:compact} and \eqref{eq:root} give a root of $\E=1$. Denote the smallest one by $s_*$.
Since $\E'(s_*)>0$, the energy is greater than one immediately to its right.
A first return to one would have $\E'\le0$, a contradiction.
Hence $\E$ maps $(0,s_*]$ strictly increasingly onto $(0,1]$.
\end{proof}

By \eqref{eq:root}, $\Lambda_\lambda=\lambda^{1-m}\Xi(s_\lambda)$ is independent of $\beta$ and
$U_{\lambda,\beta}=T_{1/\kappa}U_\lambda$.
At $\lambda=0$ the symmetry proof and \eqref{eq:EL} still apply.
Divide a positive radial solution of $-\Delta_n z=\Lambda z^{1/m}$ by its central value and rescale the radius to make the coefficient one.
The centre argument of Section~\ref{sec:initial} applies to $g(v)=v^{1/m}$ and gives a single profile with central value one. Its first zero determines the radial scale, so all solutions on the unit ball are positive multiples of one another. The energy determines that multiple and testing with the solution determines the coefficient.
Together with the sign argument at the end of Section~\ref{sec:sym}, this proves the uniqueness and maximization assertions of Theorem~\ref{th:unique}.

\subsection{Counting solutions on the energy curve}\label{sec:roots}
For any $t>0$, the symmetry argument and the construction in Section~\ref{sec:initial}, applied directly to \eqref{eq:superPDE}, identify the nonnegative critical points on $\mathcal T_t$ with the profiles $Y_s$ for which $\E(s)=t$.
In particular, for $t=\lambda^m\le1$ the unique profile is $c_n\lambda^{1/q}U_\lambda$ by \eqref{eq:root} and Proposition~\ref{prop:branch}.

\begin{proof}[Counting argument for Theorem~\ref{th:super}]
Proposition~\ref{prop:branch} gives $\E(s_*)=1$, $\E'(s_*)>0$ and $\E(s)>1$ for every $s>s_*$. We use two further facts about the energy curve,
\[
 \E(s)\longrightarrow1\quad(s\to\infty),\qquad
 \E'(s)<0\quad\text{for all sufficiently large }s .
\]
Both assertions follow from the differentiated expansion in Proposition~\ref{prop:far}, proved in Section~\ref{sec:super} directly from the radial equation.
Choose $s_*<s_1<s_2$ so that $\E'>0$ on $[s_*,s_1]$ and $\E'<0$ on $[s_2,\infty)$. Then
\[
 \eta=\min_{[s_1,s_2]}\E-1>0 .
\]
For $1<t<1+\eta$ there is one root $s_-$ in $(s_*,s_1)$ and one root $s_+$ in $(s_2,\infty)$. There are no others. As $t\downarrow1$ these roots tend to $s_*$ and infinity, respectively. In particular $Y_{s_-}\to Y_{s_*}=v_*$ in $C^1(\overline B)$.

The endpoint limits also give an upper threshold $t_{\max}=\max_{s>0}\E(s)>1$ attained at a finite height. Every intermediate level $1<t<t_{\max}$ is attained on both sides of a point of maximum. Hence there are at least two solutions for $1<t<t_{\max}$, at least one for $t=t_{\max}$ and none for $t>t_{\max}$.

All zeros of $\E'$ lie in a compact subinterval of $(0,\infty)$. Since $\E$ is real analytic and nonconstant, there are finitely many such zeros, and Rolle's theorem gives a uniform bound for the number of roots.
At a regular level $t>1$ the sign of $\E-t$ changes at each root and is negative at both ends of the curve. Thus the count is even.
\end{proof}

In Section~\ref{sec:count} we identify the critical values of $\E$ with the energies at which a constrained kernel occurs and determine the index of each solution. There we choose $0<\delta_n<\eta\le t_{\max}-1$ so that the two branches have the asserted variational properties.

\section{An energy comparison up to the first zero}\label{sec:flux}
We reduce Proposition~\ref{prop:allstat} to two scalar inequalities. The interval on which we compare energies ends where the variation of the radial slope first vanishes. This may happen before the solution reaches zero. In that case the boundary term in \eqref{eq:cutbalance} improves the lower bound for the energy.

Recall that $h=-V_s'$, $y=\rho h$ and $I=-\rho^m h^{m+1}(Z/h)'$, where $Z=\partial_s V_s$ at fixed $\rho$. Assume, contrary to Proposition~\ref{prop:allstat}, that $\E\le1$ and $I$ has a zero in $(0,R]$.
Denote the first positive zero by $\rho_e$ and set
$v_e=V_s(\rho_e)$, $y_e=y(s,v_e)$.
The distinction between $\rho_e<R$ and $\rho_e=R$ enters through the endpoint term in \eqref{eq:cutbalance}.
Since $I>0$ to the left of $\rho_e$, $I'(\rho_e)\le0$, so $Z(\rho_e)\le0$.
Equality, together with $I(\rho_e)=0$, would give $Z'(\rho_e)=0$. Hence $Z(\rho_e)<0$.
As the radius increases, $v$ decreases from $s$ to zero and $y$ increases from zero to $y_b=R h(R)$. Write $T=s^q$.

\subsection{Variation of the radial flux at a fixed solution value}
Set
\begin{equation}\label{eq:defbc}
 m_0=-y_v=\frac{\rho^n g(v)}{m y^m},\quad f=\frac{m_0}q,\qquad
 b=m\rho\,\partial_s h(s,v),\qquad c=\frac1q\partial_s y(s,v).
\end{equation}
Both parameter derivatives here are taken at fixed $v$.
The flux inequality $y^m>\rho^n g(v)/n$ yields $0<f<1$ in the interior.
The inverse function rule and the expression for $I$ give
\[
 \partial_s \rho(s,v)=Z/h,\qquad
 \partial_s h(s,v)=-h(Z/h)'=\frac{I(\rho)}{\rho^m h^m}.
\]
The first zero of $I$ is therefore the first zero of the slope derivative. We shall split the interval at the zero of the derivative of $y$ and prove that this latter zero is unique. Since $y=\rho h$, we have $qc=Z+b/m$. In the variable $y$,
\[
 b>0\quad(0<y<y_e),\qquad b(y_e)=0,\qquad c(y_e)=Z(\rho_e)/q<0 .
\]
Differentiating \eqref{eq:inv} at fixed $v$ gives
\begin{equation}\label{eq:bc}
 y c_y=c-b,\qquad (y^m b)_y=m y^{m-1}c/f .
\end{equation}
Indeed, $\partial_s\log\rho=(nc-b)/(my)$ and
$\partial_s m_0=nm_0(c-b)/(my)$ give the first equation.
For the second write $\sigma=\log\rho$.
Then $b_\sigma=nc-mm_0 b$ and $y_\sigma=m_0y$.
In particular $(y^m b)_v=-ny^{m-1}c$.

Let $\ell=(\log g)'$, so that $\ell(v)=1/(mv)+qv^{1/m}$. At the centre we have
\[
 m_0=q-\ell(s)y/n+O_s(y^2),\quad b=1+O_s(y^2),\qquad
 c=1-\frac{\ell(s)}{nq}y+O_s(y^2).
\]
For the first expansion use $(y^m m_0)_y=ny^{m-1}-y^m\ell(v)$.
With $\delta=s-v$, integration of $y_\delta=m_0$ gives
$y=q\delta-q\ell(s)\delta^2/(2n)+O_s(\delta^3)$.
The remainder is smooth in $(s,\delta)$ by the centre equation and the inverse function rule in $x=\rho^q$.
Differentiate at fixed $v$ to obtain the expansion for $c$, and use \eqref{eq:bc} for $b$.

To determine the sign of $b_y$ put
\[
 J_1=\int_v^s y(s,\xi)^n\ell'(\xi)\dd\xi
    =y^m\big(q(n-m m_0)-y\ell(v)\big),\qquad D_1=-y^{m-1}b_\sigma .
\]
Indeed, integration by parts gives $J_1=-y^n\ell(v)+n\int_0^y t^m\ell(v(t))\dd t$, and the formula for $(y^m m_0)_y$ evaluates the integral.
Differentiating $b_\sigma=nc-mm_0b$ and using $c_\sigma=m_0(c-b)$ and
$m_{0,\sigma}=m_0(n-mm_0-y\ell)$ yields
\[
 (D_1)_y=m J_1 b/y^2,\qquad b_y=-D_1/(m_0 y^m).
\]
We have $D_1(0)=0$ and $D_1(y_e)=-ny_e^{m-1}c(y_e)>0$.
If $v_e=0$, the limits of $b,c$ follow from \eqref{eq:inv} and the limit of $D_1$ follows from $b_\sigma=nc-mm_0b$. In this case, as $v\downarrow0$ for fixed $s$,
\[
 m_0\simeq v^{1/m},\qquad y_b-y\simeq v^q,\qquad
 J_1\sim-\frac{y_b^n}{mv}.
\]
The comparison constants may depend on $s,n$. Indeed the first two estimates follow from \eqref{eq:defbc} and the last from the formula for $J_1$. Since $b_v=-b_\sigma/y$ is bounded near zero and $b(y_b)=0$, we have $b=O_s(v)$. Thus $J_1b$ stays bounded even though $J_1$ diverges.

Now $\ell'(v)=(qv^q-1)/(mv^2)$.
If $T\le m/n$, then $\ell'<0$ on $(0,s)$ and $J_1<0$. Thus $(D_1)_y<0$ on $(0,y_e)$, which contradicts its endpoint values.
It follows that $T>m/n$.
On the full interval $0<y<y_b$, $J_1$ first increases from zero and then decreases to $-\infty$.
Consequently on $(0,y_e)$ the function $D_1$ either increases throughout or first increases and then decreases.
The endpoint values imply $D_1>0$, hence $b_y<0$.
On $0<y<y_e$ we have $c_{yy}=-b_y/y>0$. By \eqref{eq:bc}, $c_y$ has left limit $c(y_e)/y_e<0$ at $y_e$. Thus $c$ is strictly decreasing and strictly convex up to $y_e$.
Let $y_c$ be its unique zero and $v_c$ the corresponding value of the solution.
Comparison with the tangent at zero gives
\begin{equation}\label{eq:pmin}
 p:=s^{1/m}y_c/n>\theta:=\frac{1}{1+1/(nT)} .
\end{equation}

\subsection{A moment identity at the change of sign}
We first derive two identities valid for every $s>0$, independently of the assumption on $I$. For $u=v/s$ set
\[
 P=\frac{s^{1/m}y}{n},\quad J=P+\frac{f}{u^{1/m}},\quad
 L=\log\frac{J}{J-P},\quad K=1-\frac1J .
\]
Here $f=-y_v/q$ as in \eqref{eq:defbc} and $\E(s)=\int_0^1 P(u)^m\dd u$. We use $u$ or $P$ as independent variable, as indicated by subscripts.
Since $P_u=-Tf/m$ and $P^m(J-P)=T\rho^n e^{v^q}/n^n$, we have
\begin{equation}\label{eq:J}
 (P^m J)_P=mP^{m-1} u(P)^{-1/m},\qquad
 J=\frac1{P^m}\int_0^P u(r)^{-1/m}\dd(r^m).
\end{equation}
Indeed $(\log(P^m(J-P)))_u=T(q u^{1/m}-1/P)$, so multiplying by $P^m(J-P)$, adding $(P^n)_u$ and dividing by $P_u$ gives the first identity.
At $u=0$ we define $J-P$ by continuity using $P^m(J-P)=T\rho^n e^{v^q}/n^n$. The mean lies strictly between $1$ and $u^{-1/m}$ in the interior. Thus $J$ increases with $P$ and $K$ decreases with $u$.
The identity $J_u=-T(J-P)(1-u^{1/m}J)/P$ and the logarithmic derivative of $J-P$ give
\begin{subequations}
\begin{equation}\label{eq:L}
 L_u=T(1/J-q u^{1/m}),\qquad
 L(u)=T(u-u^q)+T\int_u^1 K(\xi)\dd\xi .
\end{equation}
Here $L(1)=0$, since $P=0$ and $J=1$ at the centre. At the other endpoint $(J-P)/P=R^n/y_b^n=1/(M(s)-1)$, so $L(0)=\log M(s)$.

One consequence of \eqref{eq:J} and \eqref{eq:L} will be useful for compactness. Since $K\ge0$, we have $L\ge Tu(1-u^{1/m})$. Hence
\[
 -(\log P)_u=\frac{T u^{1/m}}{m(e^L-1)}
 \le \frac{u^{1/m-1}}{m(1-u^{1/m})}\quad(0<u<1).
\]
Integrating up to $u=2^{-m}$ and using $P(2^{-m})<J(2^{-m})<2$ gives
\begin{equation}\label{eq:slopelimit}
 \frac{s^{1/m}}n\,r|Y_s'(r)|\le P(0)
 \le 2P(2^{-m})<4
 \quad(s>0,\ 0<r\le1).
\end{equation}
\end{subequations}
Here $P(0)$ is evaluated at $u=0$ and corresponds to $r=1$.

Return to the first zero of $I$. Set $w=v_c/s$, so $P(w)=p$. We use $t=P/p$ to separate the intervals where $c$ has opposite signs. Put
\[
 t=y/y_c,\quad t_e=y_e/y_c,\quad u_e=v_e/s,\quad
 a=p w^{1/m},\quad A=T w^q,\quad d=p^n/T=a^n/A.
\]
Let $z=p/J(w)$ and $\eps=1-z=e^{-L(w)}$. By \eqref{eq:J}, $0<a<z<1$.
For $0\le t\le t_e$ put
\[
 W=p^m u,\qquad X=W^{-1/m},\qquad b_1=b(1),
\]
\[
 H(t)=\frac{t^{m-1}c(t)}{b_1},\quad F(t)=\frac{t^m b(t)}{b_1},\quad G(t)=t^m+mH(t).
\]
Here $b(1)$ is evaluated at $y=y_c$. The signed measure $\dd G$ will have mass one and first moment one in the variable $X$ on $[0,1]$. When $v_e=0$ we interpret $X(t_e)$ as the limit $+\infty$.
Equations \eqref{eq:bc} and \eqref{eq:J} now read
\begin{align}
 &W'=-m d/f,\qquad W(1)=a^m,\qquad f=\frac{\overline X-t}{X},\notag\\
 &\overline X(t):=\frac1{t^m}\int_0^t X(r)\dd(r^m)=J/p,\qquad
 \overline X(1)=1/z , \label{eq:X}\\
 &t c'=c-b,\qquad t b'=m(c/f-b),\qquad F'=mH/f ,\notag\\
 &H''-\frac{m-2}t H'+\frac{m(1/f-1)}{t^2}H=0 .\label{eq:HF}
\end{align}
The last equation follows from $c''=-b'/t$.
We have $H(0)=H(1)=0$, $H'(1)=-1$,
$F(0)=F(t_e)=0$, $F(1)=1$.
The function $F$ is increasing on $[0,1]$ and decreasing on $[1,t_e]$.
If $v_e=0$, all integrations up to $t_e$ are understood as limits. In fact $1/f=O_s((t_e-t)^{-1/n})$ by the endpoint estimates above. Hence $W'$ and $F'$ are integrable there.

\begin{lemma}\label{lem:measure}
The signed measure $\dd G$ satisfies
\begin{align}
 &\E\ge\int_0^{t_e} W\dd G,\qquad
 G(0)=0,\quad G(1)=1,\quad \int_0^1 X\dd G=1 ,\label{eq:signed}\\
 &\eps\le d/a^m .\label{eq:directn}
\end{align}
\end{lemma}
\begin{proof}
Since $F(0)=F(t_e)=0$,
\[
 \int_0^{t_e}W H'\dd t = W(t_e)H(t_e)+d\int_0^{t_e} F'\dd t = W(t_e)H(t_e).
\]
Integrating $W\dd(t^m)$ by parts, we find
\begin{equation}\label{eq:cutbalance}
 \E-\int_0^{t_e}W\dd G
 =\int_0^{u_e}(P(u)^m-P(u_e)^m)\dd u-m W(t_e)H(t_e)\ge0 .
\end{equation}
Both terms on the right are nonnegative since $P$ decreases with $u$ and $H(t_e)<0$.
Both vanish when $\rho_e=R$.

For the first moment, use $t\overline X'=m(X-\overline X)$ and \eqref{eq:HF} to obtain
\[
 \left[t^{m-1}\big(\overline X(nc-b)+t b\big)\right]'
   =m t^{m-2}X(m c-b)=m b_1 X H'.
\]
The expression in brackets vanishes at zero since $m\ge2$ and $\overline X,b,c$ are bounded there. Its value at one is $b_1(1-1/z)$. Thus $m\int_0^1XH'\dd t=1-1/z$.
Adding $\int_0^1 X\dd(t^m)=1/z$ proves the moment identity.
Finally $X'=d X^n/f$ and $H(0)=H(1)=0$ give
\[
 \frac{\eps}z=m\int_0^1 X'H\dd t=d\int_0^1 X^n\dd F
 \le\frac{d}{a^m}\int_0^1 X\dd F\le\frac{d}{a^m z}.
\]
For the last inequality integrate by parts. Since $b$ decreases, $F(t)=t^m b(t)/b(1)\ge t^m$ on $[0,1]$. Thus $\int_0^1 X\dd F\le\int_0^1 X\dd(t^m)=1/z$.
\end{proof}

\subsection{A lower bound for the energy}\label{sec:energy}
In the variable $t=y/y_c$ the interval $[0,1]$ corresponds to values between $v_c$ and $s$, and $[1,t_e]$ to values between $v_e$ and $v_c$.
On the first interval Lemma~\ref{lem:measure} allows us to subtract the tangent to $X^{-m}$ at $X=1$. Since $\dd G$ may change sign, we first estimate how far $G$ can exceed one. This gives a lower bound for the first integral with a loss proportional to the excess. On the second interval we obtain a positive term by convexity.

\begin{lemma}\label{lem:G}
For $0\le t\le1$,
\begin{equation}\label{eq:N}
 0\le G(t)\le1+N_m,\qquad
 N_m=\frac{2m}{3(m-1)^2}\left(\frac{\eps}{z}\right)^2 .
\end{equation}
When $m=2$ one also has $G(t)\le1+3\eps^2/2$.
If in addition $\eps\ge1/9$, then $G(t)\le1+5\eps^2/4$.
\end{lemma}
\begin{proof}
The lower bound follows from $H\ge0$. For the upper bound we compare $H$ with the explicit solution obtained by replacing $f$ by $1-zt$.
Since $X$ increases, $\overline X(t)\le\min\{X(t),1/z\}$.
Thus $f=(\overline X-t)/X\le1-t/\overline X\le1-zt$.
By \eqref{eq:HF},
\[
 -\left(\frac{H'}{t^{m-2}}\right)'
 \ge\frac{m z}{t^{m-1}(1-zt)}H,\qquad 0<t<1 .
\]
A positive solution of the equality is $H_*(t)=t^{m-1}(1-zt)$.
Since $H_*(1)=\eps$ and $H'(1)=-1$, the inequality $(t^{2-m}(H_*H'-H_*'H))'\le0$ implies
$(H/H_*)'\ge-\eps t^{m-2}/H_*^2$.
Integrate from $t$ to one to get
\[
 H(t)\le\eps\, t^{m-1}(1-zt)\int_t^1\frac{\dd u}{u^m(1-zu)^2}.
\]
For $0<t\le1$ set $x=(1/t-1)/\eps$ and $y=(1/u-1)/\eps$. Then
\begin{equation}\label{eq:Deltag}
 G(t)-1\le\frac{\Delta(x)}{(1+\eps x)^m},\qquad
 \Delta(x)=1-(1+\eps x)^m+
   m\eps(1+x)\int_0^x\frac{(1+\eps y)^m}{(1+y)^2}\dd y.
\end{equation}
With $\zeta=mz-1$ we have $\Delta(0)=\Delta'(0)=0$ and
\[
 \Delta''(x)=m\eps^2 (1+\eps x)^{m-2}\frac{1-\zeta x}{1+x}.
\]
If $\zeta x\le1$, including all $x$ when $\zeta\le0$, use $(1-\zeta y)/(1+y)\le1$ in the integral of $\Delta''$. This gives
\[
 \frac{G(t)-1}{m\eps^2}\le \frac{x^2}{2(1+\eps x)^2}
 \le\frac{1}{2(m-1)^2 z^2},
\]
where the last inequality follows from $(m-1)z=\zeta+\eps$.
If $\zeta x>1$, replacing $(1+\eps y)^{m-2}$ in $\int_0^x(x-y)\Delta''(y)\dd y$ by its value at $1/\zeta$ increases the integral.
It suffices to consider $\Delta(x)>0$. In that case
\[
 \frac{G(t)-1}{m\eps^2}\le\frac{(1+\zeta)h_1(x)-\zeta x^2/2}{(1+\eps/\zeta)^2},
 \qquad h_1(x)=(1+x)\log(1+x)-x .
\]

For $x>0$ put $d_1=x^2/2-h_1(x)$. We claim that $d_1\ge(\sqrt2/3)h_1^{3/2}$.
Both sides vanish at zero. For the derivatives it suffices to show
$x-\log(1+x)\ge\sqrt{h_1/2}\log(1+x)$.
Squaring the two nonnegative sides and writing $u=\log(1+x)$ reduces the claim to
\[
 2(e^u-1-u)^2-u^2[1+(u-1)e^u]\ge0 .
\]
In the power series on the left the coefficients through order five vanish. For $k\ge6$ the coefficient of $u^k/k!$ is $2^{k+1}-P(k)$ with
$P(k)=4(k+1)+k(k-1)(k-3)$.
Since $2^7-P(6)=10$ and $2P(k)-P(k+1)=k(k-3)(k-4)>0$, all these coefficients are positive.
Maximizing a cubic in $\zeta>0$ gives
\[
 \zeta^2[(1+\zeta)h_1-\zeta x^2/2]
   =\zeta^2 h_1-\zeta^3 d_1\le\frac{4 h_1^3}{27 d_1^2}\le\frac23 .
\]
Using $\zeta+\eps=(m-1)z$ proves \eqref{eq:N}.

For $m=2$ we can avoid the factor $z^{-2}$ in \eqref{eq:N}. Integration in \eqref{eq:Deltag} gives
\[
 G(t)-1\le
 \eps^2\frac{4(1-\eps)h_1(x)-(1-2\eps)x^2}{(1+\eps x)^2}.
\]
For $C=3/2$ or $5/4$ it therefore suffices to prove
\[
 4h_1(x)\le B_C(\eps,x):=\frac{C(1+\eps x)^2+(1-2\eps)x^2}{1-\eps}.
\]
On $0\le x\le3$ we have
\[
 (1-\eps)^2\partial_\eps B_C=C+2Cx-x^2+C(2\eps-\eps^2)x^2 .
\]
This expression is nondecreasing in $\eps$ and is positive for $C=3/2$, $\eps\ge0$, and for $C=5/4$, $\eps\ge1/9$, with $\eps<1$ in both cases. Indeed at the respective lower endpoints it is concave in $x$ and positive at $0$ and $3$.

First take $C=3/2$ and $\eps=0$.
Thus we need $4h_1(x)-x^2\le3/2$.
The derivative $4\log(1+x)-2x$ is first positive and then negative for $x>0$.
Its positive zero $x_*$ lies in $(1,18/7)$ since $\log2>1/2$ and $e^{9/7}>25/7$.
The maximum equals $x_*^2-2x_*<72/49<3/2$.

For the second bound we have
\[
 B_{5/4}(1/9,x)=\frac{45}{32}+\frac5{16}x+\frac{257}{288}x^2.
\]
On $[0,5/4]$ use $4h_1\le2x^2$.
On $[5/4,3]$ use $\log(1+x)<251/200+(2/7)(x-5/2)$, by the tangent at $5/2$ and $\log(7/2)<251/200$.
In each case the displayed polynomial minus the corresponding bound for $4h_1$ is concave. Its endpoint values are $45/32$ and $305/4608$ on the first interval, and $1/10+8447/806400$ and $13/1400$ on the second.

For $x\ge3$ we use $B_{3/2}\ge B_{5/4}$ and $z=1-\eps$. The arithmetic-geometric mean inequality gives
\[
 B_{5/4}=\frac{5+10x+x^2}{4z}+\frac54x^2 z-\frac{x^2+5x}{2}
 \ge B_*(x):=\frac x2\big(R(x)-x-5\big),
\]
where $R(x)=\sqrt{5x^2+50x+25}$. Since $74/5<R(3)<15$ and $\log4<111/80$,
$B_*(3)>4h_1(3)$ and $B_*'(3)>4h_1'(3)$.
Moreover, $R'>\sqrt5$ and $x/R^3$ decreases for $x\ge3$, whence
\[
 B_*''=R'-1-\frac{250x}{R^3}>
 \frac{67}{30}-1-\frac7{30}=1\ge4h_1''.
\]
This completes the two comparisons.
\end{proof}

\begin{prop}\label{prop:Ebound}
Let $\Phi_m(a)=a^m+m/a-(m+1)$. Then
\begin{equation}\label{eq:En}
 \E>1-N_m\Phi_m(a)+
 \frac{m d^2}{2a^m}
 \left(1+\frac{(m-1)d}{3a^m}\right)^{-(m-2)/(m-1)}.
\end{equation}
For $m=2$ we also have
\begin{equation}\label{eq:E3}
 \E>1-\frac32\eps^2\Phi_2(a)+\frac{d^2}{a^2}.
\end{equation}
If $m=2$ and $\eps\ge1/9$, the coefficient $3/2$ in \eqref{eq:E3} can be replaced by $5/4$.
\end{prop}
\begin{proof}
Put $Q(X)=X^{-m}+mX-(m+1)$. By \eqref{eq:signed},
$\int_0^1 W\dd G=1+\int_0^1 Q(X)\dd G$.
The function $Q$ decreases up to $X=1$ and then increases, with $Q(1)=0$ and $X(1)=1/a>1$.
Integration by parts on the decreasing part gives a nonnegative contribution since $G\ge0$.
On the increasing part $G(1)=1$ and $G\le1+N_m$ give
$\int_0^1 Q(X)\dd G\ge-N_m Q(X(1))=-N_m\Phi_m(a)$.
If $X(0)>1$, the latter argument on the full interval leaves an additional nonnegative term.

On $1<t<t_e$ we have $H<0$ and $(H'/t^{m-2})'>0$ by \eqref{eq:HF}.
With $h_2(t)=(t^{m-1}-1)/(m-1)$ this gives $H>-h_2$ since $H'(1)=-1$. Thus
\[
 G-1>\Psi(h_2),\qquad
 \Psi(x)=(1+(m-1)x)^{m/(m-1)}-1-mx.
\]
To keep the endpoint term when $v_e>0$, return to $x=u/w$ and put
\[
 t(x)=P(wx)/p,\qquad \widehat t(x)=\min\{t(x),t_e\},\qquad 0\le x\le1.
\]
Since $W=a^m x$, for each continuous $\varphi$ on $[1,t_e]$ we have
\[
 a^m\int_0^1\varphi(\widehat t(x))\dd x
 =W(t_e)\varphi(t_e)+md\int_1^{t_e}\frac{\varphi(t)}{f(t)}\dd t .
\]
Apply this formula first to $-H$. Since $F'=mH/f$, $F(1)=1$ and $F(t_e)=0$,
\[
 a^m\int_0^1 h_2(\widehat t(x))\dd x
 >-a^m\int_0^1 H(\widehat t(x))\dd x
 =d-W(t_e)H(t_e)\ge d .
\]
Apply the same formula to $G-1$ and integrate by parts. As $\Psi$ is increasing and convex for $x\ge0$, Jensen's inequality gives
\begin{equation}\label{eq:out}
 \int_1^{t_e} W\dd G
 =a^m\int_0^1\big[G(\widehat t(x))-1\big]\dd x
 >a^m\Psi(d/a^m).
\end{equation}
Finally, $\Psi(0)=\Psi'(0)=0$ and
$\Psi''(x)=m(1+(m-1)x)^{-(m-2)/(m-1)}$ is convex.
Consequently
$\Psi(x)=x^2\int_0^1(1-v)\Psi''(vx)\dd v\ge(x^2/2)\Psi''(x/3)$.
Combining this with \eqref{eq:out} and \eqref{eq:signed} proves \eqref{eq:En}. For $m=2$ apply the last two estimates of Lemma~\ref{lem:G}.
\end{proof}

The preceding argument also gives a bound for the original profile on the whole outer interval. Since $h_2$ is increasing,
\begin{equation}\label{eq:uncut}
 \int_0^1 h_2(t(x))\dd x\ge\int_0^1 h_2(\widehat t(x))\dd x>\frac d{a^m},
 \qquad t(x)=P(wx)/p .
\end{equation}
In particular we may use $P_u=-Tf/m$ down to $u=0$, even when $v_e>0$.

It remains to show that the contribution from $1<t<t_e$ compensates for the possible loss on $0<t<1$. For $n=3$ we use the improved estimate on $G$ in Lemma~\ref{lem:G}. For $n\ge4$ we retain the dimension dependence in \eqref{eq:En}.
Recall that $w=v_c/s$, $p=P(w)$, $a=pw^{1/m}$, $d=p^n/T$ and $\eps=e^{-L(w)}=1-z$.
By \eqref{eq:E3} and \eqref{eq:En}, it suffices to prove
\begin{align}
 e^{L(w)}&\ge\frac a d\sqrt{C\Phi_2(a)}
   &&(m=2),\label{eq:targetthree}\\
 e^{L(w)}-1&\ge\frac{2\sqrt{a^m\Phi_m(a)}}{\sqrt3(m-1)d}
 \left(1+\frac{(m-1)d}{3a^m}\right)^{\frac{m-2}{2(m-1)}}
   &&(m\ge3),\label{eq:targethigher}
\end{align}
where $C=3/2$ for $\eps<1/9$ and $C=5/4$ otherwise.
Indeed $\eps/z=1/(e^{L(w)}-1)$, and the strict inequalities in \eqref{eq:E3} and \eqref{eq:En} then give $\E(s)>1$. We first derive bounds common to the two cases.

\subsection{Averages near the centre}\label{sec:averages}
Recall that $u=v/s$, $T=s^q$, $P=s^{1/m}y/n$, $K=1-1/J$ and $A=Tw^q$.
Put $S=T/m$, $\theta=(1+1/(nT))^{-1}$ and $D=S/\theta$.
In view of \eqref{eq:L} we need a lower bound for $T\int_u^1K(v)\dd v$ near the centre.
Let $x=D(1-u)$ and $P_\infty(x)=1-e^{-x}$. For an integer $j\ge1$ define
\[
 M_j(x)=P_\infty(x)^{-j}\int_0^x t\dd(P_\infty(t)^j),\qquad
 I_j=\int_0^\infty(H_j-M_j(x))\dd x,\quad H_j^{(2)}=\sum_{l=1}^j l^{-2}.
\]
Here $H_j=\sum_{k=1}^j1/k$. We set $M_j(0)=0$ by continuity.
When $Tu^q\ge m/n$ and $1\le j\le m$ we claim that
\begin{equation}\label{eq:centeraverage}
 \begin{aligned}
 P(u)&\ge\theta P_\infty(x),\qquad
 K(u)\ge B_j(u)+\frac{m-1}{2}B_j(u)^2,\qquad B_j(u)=\frac{M_j(x)}{m D},\\
 T\int_u^1 K(v)\dd v&\ge T\int_u^1 B_j(v)\dd v>
 \theta\left[H_j(1-u)-\frac{I_j}{D}\right].
 \end{aligned}
\end{equation}
Indeed, integrating $(y^m m_0)_y=ny^{m-1}-y^m\ell$ gives
\[
 f=1-P\overline l(P),\quad
 \overline l(P)=\frac{n}{P^n}\int_0^P r^{n-1}l(r)\dd r,\qquad
 l=u^{1/m}+\frac{1}{nTu}.
\]
On the interval under consideration $l$ is nonincreasing in $P$, starting at $1/\theta$.
It follows that $P_x+P=\theta+(1-\theta\overline l)P$ is nondecreasing.
By the integrating factor formula, $P(x)/P_\infty(x)$ is the average of $P_x+P$ over $[0,x]$ with weight $e^t$.
Thus this ratio is nondecreasing and at least $\theta$, its limit at zero. For $x>0$ and $0\le t\le x$,
\[
   \frac{P(t)^m}{P(x)^m}\le\frac{P_\infty(t)^m}{P_\infty(x)^m}\le\frac{P_\infty(t)^j}{P_\infty(x)^j}.
\]
Here $P$ is viewed as a function of $x$. Under the probability measure $\dd(P^m)/P(x)^m$ on $[0,x]$, the mean of the coordinate is at least $M_j(x)$ by integration of this distributional comparison.
In \eqref{eq:J} we are averaging $(1-t/D)^{-1/m}$ against this measure. Jensen's inequality therefore gives $1/J\le(1-M_j(x)/D)^{1/m}$.
Use $1-(1-y)^{1/m}\ge y/m+(m-1)y^2/(2m^2)$ for $0\le y\le1$ and then integrate. This proves \eqref{eq:centeraverage}, with strictness in the last bound since the omitted integral of $H_j-M_j$ is positive. At $x=0$ the bounds follow directly from $P(1)=K(1)=M_j(0)=0$ and $I_j>0$.

Substituting $P_\infty(t)=a P_\infty(x)$ and expanding $-\log(1-aP_\infty(x))$ in positive powers gives
\begin{align*}
 M_j(x)&=\sum_{k\ge1}\frac{j P_\infty(x)^k}{k(k+j)},\qquad M_j(\infty)=H_j,\\
 I_j&=\sum_{k\ge1}\frac{jH_k}{k(k+j)}
 =\sum_{k\ge1}\frac1{k^2}+\frac{H_{j-1}^2+H_{j-1}^{(2)}}2.
\end{align*}
Here $H_0=H_0^{(2)}=0$.
For the integral use $\int_0^\infty(1-P_\infty^k)\dd x=H_k$, obtained by setting $z=P_\infty(x)$ and expanding $(1-z^k)/(1-z)$.
Expanding $H_k$ and interchanging positive sums gives $I_1=\sum_{k\ge1}k^{-2}$ and
$I_{j+1}-I_j=\sum_{k\ge1}H_k/((k+j)(k+j+1))=H_j/j$.
We use $\sum k^{-2}<5/3$, bounding the terms from $k=3$ on by $(k-1/2)^{-1}-(k+1/2)^{-1}$.
We also have
\begin{equation}\label{eq:clip}
 0\le H_j-M_j(x)\le j(x+1)e^{-x},
\end{equation}
since $M_j(x)$ is the conditional mean for $P_\infty^j$ on $[0,x]$ and the loss is at most the first moment of the tail, whose density is bounded by $je^{-t}$.

\begin{lemma}\label{lem:Mg}
For $j=2,3,4$ put
\[
 \psi_j(X)=\frac{jX}{2(j+1)}-\frac{jX^2}{12(2j+1)}.
\]
If $0\le X\le x$ and $x>0$, then $x^{-1}\int_0^x M_j(t)\dd t\ge \psi_j(X)$.
\end{lemma}
\begin{proof}
The average of the increasing function $M_j$ increases with $x$, so it suffices to consider $x=X>0$.
With $b=1-e^{-t}$ we have $M_j(t)=\int_0^1-\log(1-zb)\dd(z^j)$.
Thus $M_j(0)=0$, $M_j'(0)=j/(j+1)$ and
\begin{align*}
 -M_j''(t)&=j(1-b)\int_0^1\frac{z^j(1-z)}{(1-bz)^2}\dd z\\
 &=j(1-b)\sum_{i\ge0}\frac{(i+1)b^i}{(i+j+1)(i+j+2)}
 \le\frac{j}{2(2j+1)}.
\end{align*}
The last step follows from
$(i+j+1)(i+j+2)-2(2j+1)(i+1)=(i-j)(i-j+1)\ge0$.
Integrate twice and take the mean.
\end{proof}

\subsection{Bounds for the flux and the outer integral}
To improve $p>\theta$ to $p>1$ we derive a bound valid in all dimensions. We choose the constants in Sections~\ref{sec:compare} and \ref{sec:high}.
Here $b,c$ are the derivatives at fixed $v$ in \eqref{eq:defbc}. In the variable $P=s^{1/m}y/n$, \eqref{eq:bc} gives $Pc_P=c-b$, $c(0)=b(0)=1$, $c_P(0)=-1/\theta$ and $c(p)=0$.
Integration of $((c-1)/P)'=(1-b)/P^2$ yields
\begin{equation}\label{eq:pidentity}
 \frac1\theta-\frac1p=\int_0^p\frac{1-b(P)}{P^2}\dd P.
\end{equation}
Suppose that, on $0\le P\le A_0<p$,
\begin{equation}\label{eq:bass}
 u^{-(1-1/m)}-\frac{1}{qTu^2}\ge L_*>0,\qquad
 f(P)\le1-\gamma P,\qquad 0<\gamma A_0<1 .
\end{equation}
Choose $0<L_0\le 2m L_* /(m+2)$ such that
\[
 \frac{L_0 A_0^2}{2T}\frac{8/15}{1-\gamma A_0}\le\frac1{15}.
\]
To estimate the right hand side of \eqref{eq:pidentity}, recall from Section~\ref{sec:flux} that
$(D_1)_y=m J_1 b/y^2$, $b_y=-D_1/(q f y^m)$ and $J_1=\int_v^s y^n\ell'\dd v$.
Writing $y=k_0 P$ with $k_0=n/s^{1/m}$, we get
\[
 -\frac{b_P}{b}\ge
 \frac{m k_0^2}{q^2 P^m f(P)}
 \int_0^P\frac{\dd z}{z^2}\int_0^z
 \frac{t^n\ell'(v(t))}{f(t)}\dd t\qquad(0<P\le A_0).
\]
Indeed $v(t)$ is the solution value at $P=t$, $b(z)\ge b(P)>0$ for $z\le P$, and
\[
 \ell'(v)=\frac{q}{m s^{1-1/m}}
 \left(u^{-(1-1/m)}-\frac{1}{qT u^2}\right)>0 .
\]
Expand the two factors $(1-\gamma P)^{-1}$ and $(1-\gamma t)^{-1}$ from \eqref{eq:bass} in geometric series. The integral of $t^{n+i}$ against $\dd t\,\dd z/z^2$ over $0<t<z<P$ equals $P^{n+i}/((n+i)(n+i+1))$. Since
\[
 \sum_{i=0}^j\frac{n(n+1)}{(n+i)(n+i+1)}
 =\frac{(n+1)(j+1)}{n+j+1}\ge\frac{4(j+1)}{j+4},
\]
and $k_0^2/(q s^{1-1/m} n(n+1))=m/((m+2)T)$, we obtain
\begin{equation}\label{eq:Kprime}
 -\frac{b_P}b\ge \frac{mL_*}{(m+2)T}P\sum_{j\ge0}
 \frac{(n+1)(j+1)}{n+j+1}(\gamma P)^j
 \ge K_0'(P):=\frac{L_0}{2T}P\sum_{j\ge0}\frac{4(j+1)}{j+4}(\gamma P)^j ,
\end{equation}
where $K_0(0)=0$.
To integrate \eqref{eq:Kprime} we use $4(j+1)/((j+4)(j+2))\le8/15$, equivalently $(2j-1)(j-1)\ge0$ for integers $j\ge0$. Thus
\[
 K_0(A_0)\le\frac{L_0 A_0^2}{2T}\frac{8/15}{1-\gamma A_0}\le\frac1{15}.
\]
Since $b$ decreases from one and $1-e^{-x}\ge x-x^2/2$ for $x\ge0$,
$1-b(P)\ge(29/30)K_0(\min(P,A_0))$ on $[0,p]$.
Substitution into \eqref{eq:pidentity} and a change in the order of integration give
\begin{equation}\label{eq:pimprove}
 \frac1\theta-\frac1p
 \ge\frac{29 L_0 A_0}{60 T}
 \sum_{j\ge0}\frac4{j+4}(\gamma A_0)^j
 \left(1-\frac{A_0}{p}\frac{j+1}{j+2}\right).
\end{equation}

We finally use the first zero to bound the mass in terms of $A=v_c^q$. On $(v_e,v_c)$, \eqref{eq:bc} gives
\[
 (c/y)_v=m_0 b/y^2>0,\qquad (y^m b)_v=-ny^m(c/y).
\]
Let $\eta=-c(v_e)/y_e>0$. Since $c(v_c)=b(v_e)=0$,
\[
 \eta=\int_{v_e}^{v_c}\frac{m_0 b}{y^2}\dd v,\qquad
 y(v)^m b(v)< n\eta\int_{v_e}^v y(t)^m\dd t\quad(v_e<v\le v_c).
\]
Substitution followed by integration in the opposite order, using $(y^{-n})_v=nm_0/y^{m+2}$, gives
\[
 1<\int_{v_e}^{v_c}\frac{y^n-y_c^n}{y_c^n y}\dd v
 \le\int_0^{v_c}\frac{y^n-y_c^n}{y_c^n y}\dd v .
\]
Recall from \eqref{eq:mass} that $x=v^q$, $\omega=e^{x-\tau}$ and $\int_x^T\omega=y^n/R^n$. Since $\tau_v=n/y$, interchanging the order of integration gives
\begin{equation}\label{eq:Lc}
 1<\frac{\int_0^{v_c}y^m\dd v}{y_c^n}-\int_0^{v_c}\frac{\dd v}{y}
 =\frac{\int_0^A \tau(x)\omega(x)\dd x}{n\int_A^T\omega(x)\dd x}.
\end{equation}
Now $v=Y_s(e^{-\tau/n})$ vanishes at $\tau=0$ and the $n$th power of the $L^n(0,\infty)$ norm of its derivative is $\E(s)\le1$. Hence $x=v^q\le\tau(x)$ by H\"older's inequality.
Adding $\int_0^A\omega\dd x$ to the bound for $\int_A^T\omega\dd x$ in \eqref{eq:Lc} and using the decrease of $(1+t/n)e^{-t}$ gives
\begin{equation}\label{eq:mubound}
 M(s)-1<\int_0^A (1+\tau/n)\omega\dd x \le A+A^2/(2n).
\end{equation}

We record the elementary bounds for the logarithms used in the comparisons. For $1\le v\le2$ set $u=(v-1)/(v+1)$ and
\[
 P_0(u)=2u\left(1+\frac{u^2}3+\frac{u^4}5+\frac{u^6}7+\frac{u^8}9\right),
 \qquad Q_0(u)=P_0(u)+\frac{2u^{11}}{11(1-u^2)} .
\]
Integrating the finite geometric expansion of $2/(1-t^2)$ and its remainder from zero to $u$ gives $P_0(u)\le\log v\le Q_0(u)$.
In particular $6931/10000<P_0(1/3)<\log2<Q_0(1/3)<6932/10000$.
For $2^k\le a\le2^{k+1}$ with $k\ge0$, take $u=(a-2^k)/(a+2^k)$. Then
\[
 \frac{6931k}{10000}+P_0(u)\ \le\ \log a\
 \le\ \frac{6932k}{10000}+Q_0(u).
\]
For reference, substitution gives
\begin{align*}
 \log(44/9)&\le2(6932/10000)+Q_0(1/10)<8/5,\\
 \log30&\le4(6932/10000)+Q_0(7/23)<341/100,\\
 \log(101/4)&\le4(6932/10000)+Q_0(37/165)<81/25,\\
 \log12&\le3(6932/10000)+Q_0(1/5)<5/2,\\
 \log(25/2)&\ge3(6931/10000)+P_0(9/41)>5/2,\\
 \log(2205/128)&\le4(6932/10000)+Q_0(157/4253)<20/7,\\
 \log(133/25)&\le2(6932/10000)+Q_0(33/233)<17/10,\\
 \log(96/35)&\ge6931/10000+P_0(13/83)>1,\\
 \log28&\le4(6932/10000)+Q_0(3/11)<10/3,\\
 \log(7/2)&\le6932/10000+Q_0(3/11)<251/200,\\
 \log(133/40)&\ge6931/10000+P_0(53/213)>6/5.
\end{align*}
For the exponential bounds we use
$\sum_{j=0}^k x^j/j!<e^x$ for $x>0$, bounding the remainder from above by
$x^{k+1}/((k+1)!(1-x/(k+2)))$ when $x<k+2$.

\section{Proof of the comparison in dimension three}\label{sec:compare}
Suppose $n=3$, $\E(s)\le1$ and $I$ has a first positive zero. Then $m=2$ and $T=s^q>2/3$. We shall prove \eqref{eq:targetthree}.
With $w=v_c/s$, $p=P(w)$ and $d=p^3/T$, put
\[
 a=p\sqrt w,\qquad r=d/a^2=p/(Tw),\qquad
 \nu_3=T/p^3=1/(ra^2).
\]
If $a\ge5/7$, \eqref{eq:directn} gives $d^2/a^2\ge a^2\eps^2$.
Since $\Phi_2$ decreases on $(0,1)$ and $(5/7)^2>(3/2)\Phi_2(5/7)$, \eqref{eq:E3} yields $\E>1$.
We may therefore suppose $0<a<5/7$.
The estimates $T>11/2$ and $p>1$ will allow us to bound $A=v_c^q=\nu_3 a^3$ from below when $T>12$ and to restrict the range of $a$ when $T\le12$. Recall that $D=(T+1/3)/2$, $\theta=T/(2D)$ and $\eps=e^{-L(w)}$.
The logarithmic bounds used below are given at the end of Section~\ref{sec:flux}.

\subsection{Bounds for the central value and the flux}
For $x=u/w\in[0,1]$ recall $t=t(x)=P(wx)/p$ from \eqref{eq:uncut}.
From \eqref{eq:X} and $J\le u^{-1/2}$,
\[
 -t_x=\frac{f}{2r}\le\frac{1-a t\sqrt x}{2r},\qquad t(1)=1.
\]
Since $h_2=t-1$ in \eqref{eq:uncut},
$r<\int_0^1(t-1)\dd x=\int_0^1x(-t_x)\dd x$.
Using $t\ge1$ first gives
\begin{equation}\label{eq:nu}
 r^2<\frac14-\frac a5,\qquad
 \nu_3>\nu_0(a):=\frac{2}{a^2\sqrt{1-4a/5}} .
\end{equation}
The function $\nu_0$ is decreasing on $(0,5/7]$.

\begin{lemma}\label{lem:nu3}
If $0<a<5/7$, then $\nu_3=T/p^3>33/5$ and $T>11/2$.
\end{lemma}
\begin{proof}
Retain the factor $t$ in the differential inequality. The integrating factor for $t-1$ gives
\[
 2r(t(x)-1)\le \int_x^1 (1-a\sqrt v)
  \exp\left(-\frac a{3r}(v^{3/2}-x^{3/2})\right)\dd v.
\]
Integrate over $[0,1]$ and interchange the integrals.
Bound $e^{-z}$ by $1-z+z^2/2$ for $z\ge0$ and use
$\int_0^1(1-u^{3/2})\dd u=3/5$ and $\int_0^1(1-u^{3/2})^2\dd u=9/20$. We get
\[
 2r^2<F_a(r):=\frac12-\frac{2a}5-\frac a{5r}\left(\frac27-\frac a4\right)
     +\frac{a^2}{40r^2}\left(\frac15-\frac{2a}{11}\right).
\]
If $\nu_3\le33/5$, then $r\ge r_0=5/(33a^2)>1/4$.
As $a(2/7-a/4)\le4/49$, we have $F_a'(r)\le4/(245r^2)<4r$ for $r\ge1/4$.
Thus $2r_0^2<F_a(r_0)$.
But $a^4r_0^2$ is constant and
\[
 \frac{\dd}{\dd a}\big[a^4 F_a(r_0)\big]
 =2a^3(1-a)\left(1-\frac{33}{25}a^3+\frac{1089}{1000}a^6\right)>0 .
\]
At $a=5/7$, $r_0=49/165$ and $4/5<a/(3r_0)=275/343<5/6$, so
\[
 F_a(r_0)<\frac3{14}-\frac9{175}+\frac5{32}\frac{27}{385}
 <\frac7{40}<2(49/165)^2.
\]
This is a contradiction. Finally $T/\theta^3>\nu_3$ by \eqref{eq:pmin}. The left hand side increases for $T>2/3$ and $(11/2)(35/33)^3<33/5$, proving $T>11/2$.
\end{proof}

\begin{lemma}\label{lem:p3}
For $0<a<5/7$ we have $p=P(w)>1$.
\end{lemma}
\begin{proof}
We apply \eqref{eq:pimprove} with $A_0=3/4$, $L_*=L_0=7/8$ and $\gamma=5/6$.
By Lemma~\ref{lem:nu3}, $T>11/2$ and $p>\theta>33/35$. Hence
\[
 \frac{L_0 A_0^2}{2T}\frac{8/15}{1-\gamma A_0}<\frac7{110}<\frac1{15}.
\]
It remains to verify \eqref{eq:bass}. Here $D>35/12$.
At $u=9/20$ we have $Tu^{3/2}>2/3$ and $\theta(1-e^{-11D/20})>3/4$ since $\log(44/9)<8/5<77/48$.
By \eqref{eq:centeraverage}, $P\le A_0$ implies $u\ge9/20$.
The derivative with respect to $u$ of the left hand side of the first inequality in \eqref{eq:bass} has the sign of $8/(3T)-u^{3/2}$.
Since the derivative changes sign at most once, from positive to negative, the minimum is at an endpoint. Use
$1-4/33>7/8$ and $\sqrt{20/9}-(4/33)(20/9)^2>7/8$.
For the second inequality recall $f=1-P\overline l$.
Since $1/(1+\sqrt{9/20})<3/5$ and $P\ge\theta(1-e^{-D(1-u)})$,
\[
 l\ge1+\frac1{3T}-\frac35(1-u),\qquad
 1-u(P)\le-D^{-1}\log(1-P/\theta),\qquad A_0/\theta<4/5.
\]
The average of $-\log(1-t/\theta)$ under $\dd(t^3)/P^3$ on $[0,P]$ is at most
\[
 \int_0^1 -\log(1-4z/5)\dd(z^3)
 =\frac{25}{16}+\frac58+\frac13-\frac{61}{64}\log5<1 ,
\]
where the last inequality uses $\log5>8/5$.
Thus $\overline l\ge1+1/(3T)-3/(5D)>1-13/(15T)>5/6$.

Keep the first five terms of \eqref{eq:pimprove}, multiply by $T$ and write $1/p=1-(1-1/p)$. We obtain
\[
 \frac13+T(1-1/p)\ge C_1+C_2(1-1/p),
\]
where
\[
 C_1=\frac{203}{640}\sum_{j=0}^4\frac4{j+4}\left(\frac58\right)^j
             \left(1-\frac34\frac{j+1}{j+2}\right),
 \quad 0<C_2\le\frac{203}{640}\sum_{j\ge0}(5/8)^j<1.
\]
Bounding the five summands from below gives
\[
 C_1>\frac{203}{640}\left(\frac58+\frac14+\frac19+\frac1{18}+\frac1{36}\right)
   =\frac{203}{640}\frac{77}{72}>\frac13 .
\]
Since $T>C_2$, we have $1-1/p>0$.
\end{proof}

\begin{lemma}\label{lem:a3}
If $T>12$, then $A>3/2$. If $T\le12$, then $a>1/2$.
\end{lemma}
\begin{proof}
Both assertions will follow from the estimate $A>3/2$ for $T>10$ and $w\le u_0:=1/4$. We improve the lower bound for $\log M$ by using the part of the solution with $u\le w$.
From $r<\int_0^1(t-1)\dd x$ and $-t_x\le1/(2r)$ we get
\[
 \int_0^1 (1-t^{-2})\dd x>3r/4 .
\]
Indeed, if $t(0)\le2$, multiply $(t+1)/t^2\ge3/4$ by $t-1$.
If $t(0)>2$, then $t(x)\ge2-x/(2r)$ for $0\le x\le2r<1$ by \eqref{eq:nu}. This part of the integral is at least $2r\int_1^2(1-z^{-2})\dd z=r$.
Since $p>1$,
\[
 T\int_0^w\left(1-\frac{p^2}{P(u)^2}\right)\dd u
 =\frac p r\int_0^1(1-t^{-2})\dd x>\frac34.
\]
Recall that $K=1-1/J$. Split the mean in \eqref{eq:J} at $P=p$. On the outer part $\sqrt u\le\sqrt w$. Bounding the harmonic mean of the two partial means by the arithmetic mean gives, for $0\le u\le w$,
\[
 \frac1{J(u)}\le\frac{p^2}{P(u)^2 J(w)}+
       \left(1-\frac{p^2}{P(u)^2}\right)\sqrt w.
\]
Using $1/J(w)\le 1/J(u_0)$, $\sqrt w\le1/2<1/J(u_0)$, and $K\ge K(u_0)$ on $[w,u_0]$, we obtain
\[
 \log M>T\int_{u_0}^1 K(u)\dd u+(Tu_0-3/4)K(u_0)+3/8.
\]
Now $T u_0^{3/2}>2/3$, $D>5$ and $D(1-u_0)>15/4$.
Take $j=2$ in \eqref{eq:centeraverage}, with $H_2=3/2$ and $I_2<8/3$.
Integration by parts gives $3/2-M_2(x)=(2x-1)/(e^x-1)+x/(e^x-1)^2$.
Since $e^{15/4}>40$ and $M_2$ is increasing, $M_2(D(1-u_0))>5/4$. Therefore
\begin{align*}
 \log M&>\theta\left(\frac32-\frac1{16}-\frac8{3D}-\frac{15}{16T}\right)+\frac38\\
 &>\frac{30}{31}\left(\frac32-\frac1{16}-\frac8{15}-\frac3{32}\right)+\frac38>\frac{11}{10}.
\end{align*}
By $e^{11/10}>23/8=1+3/2+(3/2)^2/6$ and \eqref{eq:mubound}, $A>3/2$.

If $T>12$ and $w>1/4$, then $A=Tw^{3/2}>3/2$ directly.
If $T\le12$ and $a\le1/2$, \eqref{eq:nu} and $p>1$ imply
$T>\nu_3>\nu_0(1/2)>10$ and $w=(a/p)^2<1/4$. The first part of the proof gives $A>3/2$, contradicting $A=\nu_3 a^3<12/8$.
\end{proof}

\subsection{The comparison for large central values}
The target in \eqref{eq:targetthree} contains two competing factors, $1/d=\nu_3$ and $a\sqrt{\Phi_2(a)}$. We combine their dependence on $a$ before estimating the integral in \eqref{eq:L}. The resulting bound will also be used for $T\le12$. Put
\[
 Y=1-a^2,\qquad \tau=\nu_3 a^2(1-a),\qquad
 \mathcal R(t)=t-1-\log t\quad(t>0).
\]
By Lemma~\ref{lem:p3}, $1-w>Y$ and $Tw(1-\sqrt w)=\nu_3 a^2(p-a)>\tau$.
Since $a^2\Phi_2(a)=a(1-a)^2(a+2)$, \eqref{eq:L} gives, for $C>0$,
\begin{equation}\label{eq:ratio3}
 \log\frac{e^{L(w)}}{\nu_3\sqrt{C a^2\Phi_2(a)}}
 >1+T\int_w^1 K(u)\dd u-\frac12\log\frac{C(a+2)}{a^3}+\mathcal R(\tau).
\end{equation}
Here $\mathcal R\ge0$ and $\mathcal R(t)\ge(t-1)^2/(2t)$ for $t\ge1$, by integration of $\mathcal R'$.

Suppose $T>12$. We prove \eqref{eq:targetthree} with $C=3/2$.
By Lemma~\ref{lem:a3}, $\tau=A(1-a)/a>3(1-a)/(2a)=:\tau_0(a)$.
Since $D>37/6$, $\theta>36/37$ and $3Y/2-16/37>0$, \eqref{eq:centeraverage} yields
\[
 T\int_w^1 K(u)\dd u\ge B(a):=\frac{54}{37}Y-\frac{576}{1369}.
\]
It thus suffices to show $R(a)+\mathcal R(\tau)>0$, where
\[
 R(a)=1+B(a)-\frac12\log\frac{3(a+2)}{2a^3}.
\]
The function $aR'(a)=3/2-a/(2(a+2))-108a^2/37$ is decreasing, so $R$ takes its minimum on any compact subinterval at an endpoint.
We have
\[
 R(1/2)>-7/200,\qquad R(8/15)>0,\qquad R(5/7)>0 .
\]
Indeed the corresponding values of $B$ exceed $67/100,31/50,1/4$ respectively.
The arguments of the logarithms are $30,12825/512,2793/250$.
Use $\log30<341/100$, $\log(101/4)<81/25$ and $\log12<5/2$.

For $a\ge8/15$ use $\mathcal R(\tau)\ge0$.
For $1/2\le a\le8/15$ we have $\tau>\tau_0(a)\ge21/16$, so
$\mathcal R(\tau)>\mathcal R(21/16)\ge25/672>7/200$.
Finally, on $0<a\le1/2$ set
\[
 D_1(a)=a\frac{\dd}{\dd a}\big[R(a)+\mathcal R(\tau_0(a))\big]
 =\frac32-\frac{a}{2(a+2)}-\frac{108a^2}{37}-\frac3{2a}+\frac1{1-a}.
\]
Then $D_1'(a)=-1/(a+2)^2-216a/37+3/(2a^2)+1/(1-a)^2>6-1/4-108/37>0$.
Thus $D_1(a)\le D_1(1/2)=2/5-27/37<0$.
It follows that $R(a)+\mathcal R(\tau_0(a))$ decreases on this interval and is bounded below by its positive value at $1/2$.
Since $\tau>\tau_0(a)\ge3/2$ for $0<a\le1/2$, the monotonicity of $\mathcal R$ on $[1,\infty)$ completes the proof for $T>12$.

\subsection{The range \texorpdfstring{$T\le12$}{T at most 12}}\label{sec:3}
We return to $T=s^q\le12$. By Lemmas~\ref{lem:nu3}--\ref{lem:a3} and \eqref{eq:nu},
\[
 \frac12<a<\frac57,\qquad \nu_0(a)<\nu_3=T/p^3<T\le12,\qquad A=a/r>1.
\]
We use the bound for short intervals in Lemma~\ref{lem:Mg}. Here $\psi_2(X)=X/3-X^2/30$.
On $1/2<a<5/7$, $a^2\Phi_2(a)$ decreases and is at most $5/16$.
If $\eps<1/9$, then $e^{L(w)}>9>12\sqrt{(3/2)(5/16)}$ and $\nu_3=T/p^3<12$. Thus \eqref{eq:E3} already implies $\E>1$.
If $\eps\ge1/9$, by Proposition~\ref{prop:Ebound} it remains to show
\begin{equation}\label{eq:aim3}
 e^{L(w)}>\nu_3\sqrt{(5/4)a^2\Phi_2(a)}.
\end{equation}

With $Y=1-a^2$ and $\tau=\nu_3 a^2(1-a)$ as in \eqref{eq:ratio3}, set
\begin{align*}
 X&=Y\left(\frac{6(1+a)}{7a^2}+\frac16\right),\qquad
 B_\rho(a)=\rho Y\psi_2(X),\\
 R_\rho(a)&=1+B_\rho(a)-\frac12\log\frac{5(a+2)}{4a^3}.
\end{align*}
By $p>1$, \eqref{eq:nu} and $w=a^2/p^2$,
\[
 D(1-w)>X,\qquad
 \tau>\frac{12}{7}Y .
\]
Here we used $(1-4a/5)^{-1/2}>(6/7)(1+a)$, which follows from the tangent at $a=1/2$.
Moreover $0<X\le X(1/2)=223/56<4$ and $A=a/r>1$.
By \eqref{eq:centeraverage} and Lemma~\ref{lem:Mg},
\[
 T\int_w^1 B_2(u)\dd u\ge \theta(1-w)\psi_2(X)\ge B_\rho(a)
 \quad(0<\rho\le\theta).
\]
The Cauchy--Schwarz inequality applied to the quadratic term in \eqref{eq:centeraverage}, together with $T\le12$, gives
$T\int_w^1 K(u)\dd u\ge B_\rho+B_\rho^2/24$.
By \eqref{eq:ratio3}, the logarithm of the ratio in \eqref{eq:aim3} is strictly greater than
\begin{equation}\label{eq:Rrho}
 R_\rho(a)+\mathcal R(\tau)+B_\rho(a)^2/24 .
\end{equation}

We now fix $\rho$ separately on each of the intervals $[1/2,4/7]$ and $[4/7,5/7]$. On the latter $R_\rho$ alone suffices. On the former we retain both positive corrections in \eqref{eq:Rrho}.
For fixed $\rho$ the function $B_\rho$ decreases and
\[
 -a B_\rho'(a)
 =\rho\left[2a^2 \psi_2(X)+
 \left(2X-Y^2\left(\frac6{7a}+\frac13\right)\right)\psi_2'(X)\right].
\]
Dropping the negative term and maximizing the resulting quadratic in $X$ yields
\begin{equation}\label{eq:BR}
 2a^2 \psi_2(X)+2X \psi_2'(X)
 \le\frac{100(1+a^2)^2}{60(2+a^2)} .
\end{equation}

For $4/7\le a\le5/7$ take $\rho=17/18<\theta$ since $T>\nu_3>33/5$.
For $a\le2/3$ the right hand side of \eqref{eq:BR} times $17/18$ is less than $11/8$.
For $a\ge2/3$ we have $X\le X(2/3)<2$ and hence
$2a^2\psi_2(X)+2X\psi_2'(X)\le(50/49)(8/15)+5/6$.
These bounds imply $-a B_\rho'(a)<3/2-a/(2(a+2))$ on the respective intervals, that is, $R_\rho'>0$.
Since $X(4/7)>20/7$,
$B_\rho(4/7)>(17/18)(33/49)(100/147)>3/7$.
Now $\log(2205/128)<20/7$ gives $R_\rho(4/7)>0$.

For $1/2\le a\le4/7$ we have $T>\nu_0(4/7)>8$ and take $\rho=24/25$.
Here $Y^2(6/(7a)+1/3)\ge(33/49)^2(11/6)>4/5$ and $\psi_2'(X)>1/15$.
Using \eqref{eq:BR} at $a=4/7$ gives
\[
 aR_\rho'(a)\ge \frac32-\frac19-
 \frac{24}{25}\left(\frac{100(65/49)^2}{60(114/49)}-\frac4{75}\right)>\frac4{21}.
\]
Furthermore $\tau>\tau_1(a):=12Y/7>1$. We have
\[
 -a\frac{\dd}{\dd a}\mathcal R(\tau_1(a))=2a^2(12/7-1/Y)\le4/21,
\]
since the function $x\mapsto 2x(12/7-1/(1-x))$ decreases for $1/4\le x<1$. It follows that $R_\rho(a)+\mathcal R(\tau_1(a))$ increases. We use
\[
 B_\rho(1/2)=(18/25)\psi_2(223/56)>23/40,\qquad B_\rho(4/7)>2/5 .
\]
Since $\tau_1(1/2)=9/7$ and $\mathcal R(9/7)\ge2/63$, the expression in \eqref{eq:Rrho} exceeds
\[
 1+\frac{23}{40}-\log5+\frac{2}{63}+\frac1{150}>0 ,
\]
where $\log5<161/100$. Thus \eqref{eq:aim3} gives \eqref{eq:targetthree} in the remaining case. By \eqref{eq:E3} we obtain $\E(s)>1$, a contradiction. This proves Proposition~\ref{prop:allstat} for $n=3$.

\section{Proof of the comparison in higher dimensions}\label{sec:high}
Let $m=n-1\ge3$ and assume that $I$ has a positive zero and $\E\le1$. We retain the notation of Section~\ref{sec:averages}, in particular $\theta=(1+1/(nT))^{-1}$ and $D=S/\theta$.
Recall that $S=T/m$, $w=v_c/s$, $p=P(w)$ and $d=p^n/T$. Put
\[
 a=p w^{1/m},\qquad \xi=a^m,\qquad
 r=\frac{d}{\xi}=\frac{p}{Tw},
\]
\[
 D_0=mr,\qquad \nu=\frac{S}{p^n}=\frac{1}{D_0\xi},\qquad
 \chi=\frac{m-1}{m}.
\]
By \eqref{eq:directn}, $\eps=e^{-L(w)}\le r$.
In this notation \eqref{eq:targethigher} reads
\begin{equation}\label{eq:goal}
 e^{L(w)}-1\ge C(\xi,D_0)\nu,\quad
 C(\xi,D_0)=\frac{2m\sqrt{\xi\Phi_m(a)}}{\sqrt3(m-1)}
       \left(1+\frac{\chi D_0}{3}\right)^{\frac{m-2}{2(m-1)}} .
\end{equation}
In particular, \eqref{eq:goal} follows if
\begin{equation}\label{eq:direct4}
 \frac{2}{\sqrt3(m-1)}\sqrt{\frac{\Phi_m(a)}{\xi}}
 \left(1+\frac{\chi D_0}{3}\right)^{\frac{m-2}{2(m-1)}}
 \le\max\{a,1-r\},
\end{equation}
since $r(e^{L(w)}-1)\ge1-\eps>a$ and $1-\eps\ge1-r$.

\subsection{Lower bounds for the central value and the flux}\label{sec:outerbounds}
Our first aim is to bound $S$ from below and improve $p>\theta$ to $p>1$. These bounds allow us to replace $\nu$ by $S$ in upper estimates and to use $w<\xi$ in lower estimates.
On the outer interval, with $x=u/w$ and $t=t(x)=P(wx)/p$, we have
\begin{align*}
 -t_x&=f/D_0\le (1-a x^{1/m})/D_0,\\
 t(x)-1&\le\frac{1-x-(a/q)(1-x^q)}{D_0}
 \le\frac{(1-a/q)(1-x)}{D_0}\qquad(0\le x\le1).
\end{align*}
Write
\[
 H=m(1-a/q)<1-\log\xi,\qquad
 J_0(v)=\frac{e^v-1-v}{v}=\int_0^1(e^{vx}-1)\dd x \quad(v>0).
\]
The bound for $H$ follows from $m(1-a)\le-m\log a$ and $a/q<1$.
Equation \eqref{eq:uncut} gives $\int_0^1(t^{m-1}-1)\dd x>(m-1)r$.
Use $t^{m-1}\le e^{(m-1)(t-1)}$ to get
\begin{equation}\label{eq:out4}
 \chi D_0<J_0(\chi H/D_0),\qquad
 D_0<J_0(H/D_0).
\end{equation}
For the second inequality we used convexity of $J_0$ and $J_0(0)=0$ by continuity.

\begin{lemma}\label{lem:Sp}
We have $S>2$ and $p>1$.
\end{lemma}
\begin{proof}
On the inner interval $0\le t\le1$ we have $f\le1-tW^{1/m}\le1-at$.
Thus $S(1-w)=p\int_0^1 f^{-1}\dd t$ gives
\[
 S>\frac{p}{1-\xi/p^m}\frac{-\log(1-a)}{a}.
\]
The minimum of the first factor is $q n^{1/m}a$, attained at $p^m=n\xi$.
Suppose $S\le2$. We claim that $\xi<1/4$.
If $\xi\ge1/4$, then, with the increasing function $g_0(a)=-\log(1-a)/a$,
$S>q(n/4)^{1/m}g_0(4^{-1/m})$.
For $m=3$ use $4^{-1/3}>5/8$ and $g_0(5/8)>3/2$.
For $4\le m\le6$ use $4^{-1/m}>7/10$, $g_0(7/10)>12/7$ and $q\ge7/6$.
For $m\ge7$ use $4^{-1/m}>4/5$ and $g_0(4/5)>2$.
Each case contradicts $S\le2$.

As $S>p>\theta$, we have $S>1-1/(mn)$. In this range
$\theta^n/S=(1+1/(mnS))^{-n}/S$ decreases.
For $S\le2$ it follows that $D_0=p^n/(S\xi)>5/(12\xi)>5/3$ since
$(1+1/(2mn))^{-n}>1-1/(2m)\ge5/6$.
Then $H/D_0<(12/5)\xi(1-\log\xi)<3/2$ and $J_0(3/2)<5/3$, contrary to \eqref{eq:out4}. Thus $S>2$.

For the second assertion we use \eqref{eq:pimprove} with $A_0=3/5$, $\gamma=3/4$, $L_*=5/6$ and $L_0=1$.
At $u=1/2$, $Tu^q>m/n$ and $P\ge\theta(1-e^{-D/2})>(24/25)(1-e^{-1})>3/5$.
Hence $u\ge1/2$ on $0\le P\le3/5$. On this interval $f\le1-(3/4)P$ and
\[
 \ell'(v)=\frac{q}{m s^{1-1/m}}
 \left(u^{-(1-1/m)}-\frac1{qT u^2}\right)
 \ge \frac{q}{m s^{1-1/m}}\frac56.
\]
The minimum in parentheses is attained at an endpoint, since its derivative changes sign at most once from positive to negative. Use $T>6$ and $2^{2/3}-4/6>5/6$.
Thus \eqref{eq:bass} holds. Since $m\ge3$ and $T>6$,
\[
 \frac{2m L_*}{m+2}\ge1,\qquad
 \frac{L_0 A_0^2}{2T}\frac{8/15}{1-\gamma A_0}<\frac1{15}.
\]
As $A_0/p<5/8$, the first three terms in the sum in \eqref{eq:pimprove} exceed
\[
 \frac{11}{16}+\frac{21}{100}+\frac{27}{200}\frac{17}{32}>\frac9{10}.
\]
Thus $T(1/\theta-1/p)>(29/60)(3/5)(9/10)>1/4\ge1/n$ and $p>1$.
\end{proof}

\subsection{Bounds for the central value and the comparison coefficient}
To treat large central values in Section~\ref{sec:hlarge} we need a lower bound for $A=Tw^q$ and an upper bound for $S=T/m$. Consider the ranges
\begin{equation}\label{eq:bigh}
 S>28/5\quad(m=3),\qquad S>24/5\quad(m\ge4).
\end{equation}
The complementary ranges will be treated in Section~\ref{sec:4}.

\begin{lemma}\label{lem:cutn}
Under \eqref{eq:bigh} we have $A>7/4$.
\end{lemma}
\begin{proof}
Let $u_0=T^{-m/n}$. In both ranges $T>16$ and $m/n\ge3/4$, so $u_0<1/8$ and $x_0=D(1-u_0)>4$.
Use \eqref{eq:centeraverage} on $[u_0,1]$ and $K\ge K(u_0)$ on $[0,u_0]$.
Since $(x_0+1)e^{-x_0}<5/54$, \eqref{eq:clip} gives
\[
 \log M>\theta\left(H_j-I_j/S-5j u_0/54\right).
\]
For $m=3$ take $j=3$. Since $I_3<41/12$,
\[
 \log M>\frac{49}{50}\left(\frac{11}6-\frac{41}{12}\frac5{28}-\frac{15}{432}\right)>\frac{23}{20}.
\]
For $m\ge4$ we have $u_0\le(5/96)^{4/5}<1/10$.
Taking $j=4$ and using $I_4<145/36$ gives
\[
 \log M>\frac{49}{50}\left(\frac{25}{12}-\frac{145}{36}\frac5{24}-\frac{20}{540}\right)>\frac{23}{20}.
\]
Now $e^{23/20}>1+7/4+49/128$ and \eqref{eq:mubound} imply $A>7/4$.
\end{proof}

\begin{lemma}\label{lem:heightn}
For $m\ge3$ every solution of \eqref{eq:radial} with $\E(s)\le1$ satisfies $S<6(H_m+2)$.
\end{lemma}
\begin{proof}
Suppose $S\ge6(H_m+2)\ge23$. Split the integral at $b_0=1/3$ and write
$P_*=P(b_0)$, $J_*=J(b_0)$, $h_*=J_*-P_*>0$ and
$D_*=(b_0^{-1}\int_0^{b_0}P^m\dd u)^{1/m}$.
By \eqref{eq:J} and Jensen's inequality,
\[
 b_0P_*^m+\int_{b_0}^1P^m\dd u
 =\int_0^{P_*} u\dd(P^m)\ \ge\ (P_*/J_*)^m.
\]
Consequently
\begin{equation}\label{eq:tailsur}
 \int_0^{b_0}(P^m-P_*^m)\dd u
 \le1-(P_*/J_*)^m\le m h_*/J_*.
\end{equation}
By \eqref{eq:centeraverage} and $\int_0^\infty(1-P_\infty^m)\dd x=H_m$,
$\int_{b_0}^1P^m\dd u\ge\theta^m(1-b_0-H_m/D)$. It follows that
\[
 D_*^m\le 1+\frac{H_m+1/n}{S b_0}<\frac32,\qquad
 P_*^m\ge\theta^m(1-e^{-2D/3})^m>\frac{49}{50}.
\]
For the first bound use $1-\theta^m\le1/(nS)$.
For the second use $\theta^m\ge1-1/T$,
$m e^{-2D/3}\le e^{H_m-4(H_m+2)}<1/1000$ and $T\ge69$.

Integrate the left hand side of \eqref{eq:tailsur} by parts and use
$(\log(P^m(J-P)))_u=T(q u^{1/m}-1/P)$. The result is
\[
  T P_*^m h_*\int_0^{b_0}\frac{u^q}{P(u)}
  \exp\left(T\left[u^q-b_0^q+\int_u^{b_0}\frac{\dd v}{P(v)}\right]\right)\dd u .
\]
As $P$ is decreasing in $u$, the average of $P^m$ on $[u,b_0]$ is at most $D_*^m$.
The inner integral is therefore at least $(b_0-u)/D_*$.
The averages of $\log P$ and $\log(u/b_0)$ on $[0,b_0]$ are at most $\log D_*$ and equal to $-1$, respectively.
Applying Jensen's inequality to the exponential of the logarithm of the full integrand, we deduce from \eqref{eq:tailsur} that
\begin{equation}\label{eq:tailJ}
 1\ge\frac{S J_* P_*^m b_0^{q+1}}{D_*}
 \exp\left[-q+T\left(\frac{b_0}{2D_*}-\frac{q b_0^q}{q+1}\right)\right].
\end{equation}
The prefactor exceeds $S/16$ since $J_*>1$, $D_*<7/6$ and $b_0^{q+1}\ge3^{-7/3}>1/13$.
Also $D_*^{-1}\ge1-(H_m+1/n)/(mSb_0)$ and
\[
 1-\frac{2q}{1+q}3^{-1/m}\ge\frac7{12m}.
\]
To see the latter inequality put $x=1/m\le1/3$.
Integration of $(1+t)^{-1}\le1-3t/4$ on $[x/2,x]$ yields
$\log((1+x)/(1+x/2))\le x/2-9x^2/32$.
Use $\log3>13/12$ and
$-\log(1-7x/12)\le7x/12+(7x/12)^2/(2(1-7x/12))\le7x/12+9x^2/32$.
Thus the exponent in \eqref{eq:tailJ} is at least
\[
 -\frac43+\frac{7S}{72}-\frac{H_m+1/n}{2}
 \ \ge\ \frac{H_m}{12}-\frac7{24}\ \ge\ -\frac5{36}.
\]
The right hand side of \eqref{eq:tailJ} exceeds $(23/16)(1-5/36)>1$, a contradiction.
\end{proof}

We next bound the coefficient $C(\xi,D_0)$ in \eqref{eq:goal}.
\begin{lemma}\label{lem:R}
Under the assumptions of Section~\ref{sec:high},
\[
 C(\xi,D_0)<1\quad(m=3),\qquad
 C(\xi,D_0)<9/10\quad(m\ge4).
\]
If $\xi\ge1/2$, then \eqref{eq:direct4} holds.
\end{lemma}
\begin{proof}
Let $C_m=\max_{0<a<1}a^m\Phi_m(a)$.
On putting $y=-m\log a$, the function to be maximized becomes
$e^{-y}[e^{-y}-1+m(e^{y/m}-1)]$.
For fixed $y>0$ the last term in brackets decreases with $m$ by convexity of the exponential. Thus $C_m$ is nonincreasing.
An interior maximum satisfies $2a^{m+1}=(m+1)a-(m-1)$ and has value $(m+1)a^{m-1}(1-a)/2$.
The difference of the two sides of the equation is strictly convex, positive at zero and zero at one.
It is negative at $a=11/20$ for $m=3$ and at $a=13/20$ for $m=4$.
Using the increase of $a^{m-1}(1-a)$ up to $(m-1)/m$ gives
\[
 C_3<11/40,\qquad C_m\le C_4<1/4\quad(m\ge4).
\]

Suppose first that $D_0<2$. For $m=3$ we have $C<\sqrt{33/40}\,(13/9)^{1/4}<1$.
For $m\ge4$ the tangent inequality for the concave power in \eqref{eq:goal} gives
\begin{equation}\label{eq:Cconc}
 C(\xi,D_0)\le\frac1{\sqrt3}
 \left[\frac{m}{m-1}+\frac{m-2}{6(m-1)}D_0\right]
 <\frac{14}{9\sqrt3}<\frac9{10}.
\end{equation}
Indeed, after replacing $D_0$ by two the expression in brackets is decreasing for $m\ge4$.

If $D_0\ge2$ and $m=3$, then $H/D_0<3/2$, contradicting \eqref{eq:out4} since $J_0(3/2)<3/2$.
If $m=4$, then $\chi H/D_0<3/2$ and $J_0(3/2)<3/2\le\chi D_0$, again impossible.
Hence $m\ge5$. Put $y=-\log\xi$.
Since $J_0(7/4)<15/8$, \eqref{eq:out4} implies
\[
 D_0<4H/7<4(1+y)/7,\qquad y>5/2 .
\]
The comparison of exponential secants above gives
$\Phi_m(a)\le\phi(y):=e^{-y}-6+5e^{y/5}$. Thus
\[
 C^2\le\frac{25}{12}\left(1+\frac{4(1+y)}{21}\right)e^{-y}\phi(y).
\]
As $e^{1/2}>8/5$, we have $\phi(y)\ge(5-6e^{-y/5})e^{y/5}>(5/4)e^{y/5}$.
Hence the logarithmic derivative of the right hand side is less than $4/(25+4y)-1+4/5<0$.
At $y=5/2$, use $e^{5/2}>12$ and $e^{1/2}<5/3$ to get $C^2<(25/12)(5/3)(1/12)(29/12)<81/100$.

If $\xi\ge1/2$, the preceding argument gives $D_0<2$.
Also $a\ge2^{-1/3}>3/4$ and
$\Phi_m(a)\le-1/2+3(2^{1/3}-1)<1/3$.
The left hand side of \eqref{eq:direct4} is therefore less than $\sqrt{10/27}<3/4$.
\end{proof}

\subsection{Large central values}\label{sec:hlarge}
Assume \eqref{eq:bigh}.
By Lemmas~\ref{lem:cutn}, \ref{lem:heightn}, \ref{lem:Sp} and \ref{lem:R} it suffices to consider
\begin{equation}\label{eq:highrange}
 h=H_m,\qquad S<6(h+2),\qquad T w^{1+1/m}>a_0:=7/4,\qquad
 w<\xi<1/2 .
\end{equation}
In particular $\nu<S$.
In view of \eqref{eq:goal}, we need to compare $L(w)$ with $\log(1+S)$ if $m=3$ and with $\log(1+9S/10)$ if $m\ge4$.

Set $V_m(w)=m(1-w^{1/m})$. Then \eqref{eq:L} gives
$L(w)=S w V_m(w)+T\int_w^1 K(u)\dd u$.
In this subsection write $H_*=\min(h,S)$.
For every $1\le j\le m$, \eqref{eq:centeraverage} implies
\begin{align}
 L(w)&\ge S w V_m(w)+H_j(1-w)-\frac{I_j+H_j/(nm)}S\notag\\
 &\ge S w V_m(w)+H_j(1-w)-\frac{H_j^2+5}{2S}
                          +\frac{H_j}{(j+1)S}.\label{eq:transform}
\end{align}
For the last step use
$I_j=H_j^2/2+\sum_{k\ge1}k^{-2}+H_j^{(2)}/2-H_j/j$ and $j(j+1)\le mn$.
For $h\le S$ take $j=m$. For $h>S$ choose $j$ so that $H_j\le S<H_{j+1}$. In the latter case $\Delta=S-H_j$ satisfies $0\le\Delta<1/(j+1)$, so $\Delta^2/2\le H_j/(j+1)$ and
$H_j(1-w)-H_j^2/(2S)=S(1/2-w)+w\Delta-\Delta^2/(2S)$.
In either case
\begin{equation}\label{eq:lowerG}
 L(w)\ge S w V_m(w)+H_*(1-w)-\frac{H_*^2+5}{2S}.
\end{equation}
Both lower bounds in \eqref{eq:transform} and the bound in \eqref{eq:lowerG} are concave in $w$.
Set $w_0=(a_0/(mS))^{m/n}$. We have $w>w_0$ and
$S w_0 V_m(w_0)=a_0[(mS/a_0)^{1/n}-1]$.

\begin{lemma}\label{lem:Llarge}
Under \eqref{eq:highrange} and \eqref{eq:bigh} we have $L(w)>\log(1+S)$ if $m=3$ and $L(w)>\log(1+9S/10)$ if $m\ge4$.
\end{lemma}
\begin{proof}
Suppose first that $m=3$. Use the first lower bound in \eqref{eq:transform} with $j=3$, replacing $I_3+H_3/12$ by $43/12$.
At $w=1/2$ this bound exceeds
\[
   \frac{309}{1000}S+\frac{11}{12}-\frac{43}{12S}
\]
because $2^{-1/3}<397/500$. At $S=28/5$ the displayed expression exceeds $2>\log(33/5)$, and its derivative is greater than $1/S>(\log(1+S))'$ thereafter.
At $w=w_0$ the corresponding bound is
\[
 g(S)=h-\frac{43}{12S}
   +a_0\left[\left(1-\frac{h}{3S}\right)(3S/a_0)^{1/4}-1\right].
\]
At $S=28/5$ we have $(3S/a_0)^{1/4}>7/4$, so $g(S)>2$.
Furthermore,
\[
 S g'(S)>\frac{43}{12S}+\frac7{16}(3S/a_0)^{1/4}>1.
\]
For $28/5\le S\le10$ bound the two terms below at $S=10$ and $28/5$, respectively. For $10\le S\le6(h+2)=23$ use $S=23$ and $10$. Concavity in $w$ concludes this case.

Let $m\ge4$. For $1/4\le w\le1/2$ take $j=3$ in \eqref{eq:transform}, with
$I_3+H_3/(nm)<211/60$.
For fixed $w$, $V_m(w)$ is increasing in $m$ by concavity of $1-e^{-x}$.
At $w=1/4$ and $w=1/2$ the respective bounds exceed
\[
 \frac{29}{100} S+\frac{11}{8}-\frac{211}{60S},
 \qquad \frac{19}{60} S+\frac{11}{12}-\frac{211}{60S}.
\]
Here $1-1/\sqrt2>29/100$ and $2(1-2^{-1/4})>19/60$.
At $S=24/5$ both expressions exceed $17/10>\log(133/25)$ and their derivatives exceed $1/S$ thereafter.

For $w\le1/4$ use \eqref{eq:lowerG}. At $w=1/4$ the right hand side is concave in $25/12\le H_*\le S$.
Taking $H_*=25/12$ and $H_*=S$ gives the two lower bounds
\[
  \frac{29}{100}S+\frac{25}{16}-\frac{(25/12)^2+5}{2S},
  \qquad \frac{54}{100}S-\frac{5}{2S}.
\]
Both exceed $17/10$ at $S=24/5$, and again the derivatives exceed $1/S$. It remains to treat $w=w_0$.

If $h\ge S$, use $w_0\le1/4$ and $V_m(w_0)\ge4(1-1/\sqrt2)>1$ in \eqref{eq:lowerG}.
This gives at least $S/2-5/(2S)$, which exceeds $17/10$ at $S=24/5$ and has derivative greater than $1/S$ thereafter.

If $h\le S$, the right hand side of \eqref{eq:lowerG} at $w=w_0$ is
\begin{equation}\label{eq:Bmove}
 g_m(S)=h-\frac{h^2+5}{2S}
    +a_0\left[\left(1-\frac h{mS}\right)(mS/a_0)^{1/n}-1\right].
\end{equation}
Writing $\sigma=\log S$, we have
\[
 \frac{\dd^2 g_m}{\dd \sigma^2}
 \le -\frac{h^2+5}{2S}+\frac{a_0}{n^2}(mS/a_0)^{1/n}<0.
\]
Indeed $S\le6(h+2)$ and $h\ge2$ give a lower bound $3/16$ for the absolute value of the first term.
As $h\le m$, $(mS/a_0)^{1/n}\le(24m(m+2)/7)^{1/(m+1)}<5/2$.
The latter inequality holds at $m=4$ and the ratio $(m+1)(m+3)/(m(m+2))$ is less than $5/2$ thereafter.
Thus the positive term is at most $7/40$ and the second derivative is at most $-1/80$.
Since $\log(1+9e^{\sigma}/10)$ is convex, it suffices to compare the functions at $S=\max(24/5,h)$ and $S=6(h+2)$.

To check the endpoints we first express the bounds in terms of $h=H_m$. By strict convexity of $1/x$ the trapezoidal sum on each interval exceeds the integral. Thus $H_m-\log m-1/(2m)$ increases, while $H_m-\log m$ decreases.
Compare the former with its value at $m=1$ and the latter with its value at $m=4$.
Using $\log4>83/60$ and $e^x\ge1+x$ gives
\[
 \log m+\frac12+\frac1{2m}<h<\log m+\frac7{10},\qquad
 m+1<D(h):=e^{h-1/2}+\frac12.
\]
Set
\[
 Z=\log\left[\left(1-\frac h{mS}\right)(mS/a_0)^{1/n}\right],\qquad
 n Z\ge\log m+\log(S/a_0)-\frac{(m+1)h}{mS-h}.
\]
For both endpoints we use
\begin{equation}\label{eq:tangent}
 g_m(S)=h-\frac{h^2+5}{2S}+\frac74(e^Z-1)
 \ \ge\ h-\frac{h^2+5}{2S}+\frac73 Z-\frac7{72}\qquad (Z\ge0).
\end{equation}
Indeed $e^Z-1\ge Z+Z^2/2$ for $Z\ge0$ and we take the tangent to the quadratic at $1/3$.

To bound $Z$ define
\[
 Y_1(h)=\frac{7h+3}{10D(h)},\qquad Y_2(h)=\frac{h+5/3}{D(h)} .
\]
Both functions are convex for $h\ge25/12$.
In fact $k=1-1/(2D(h))>9/10$ because $e^{19/12}>9/2$.
For either numerator $P$,
\[
 (P/D)'=\frac{P'-kP}{D},\qquad
 (P/D)''=\frac{k}{D}\big[(2k-1)P-2P'\big]>0 .
\]
For the first numerator use $(4/5)(211/120)>7/5$ and for the second use $(4/5)(15/4)>2$.

At the left endpoint we have either $S=h$ or $S=24/5$. If $S=h\ge24/5$, then $nZ\ge\log4+\log(96/35)-5/3>0$. Hence $g_m(S)>S/2-5/(2S)$, which suffices by the comparison above.

Take $S=24/5$ and $h\le S$.
We have $\log(S/a_0)=\log(96/35)>1$ and $(m+1)/(mS-h)\le300/1027<3/10$.
The quotient has its maximum at $m=4$, since substituting $H_{m+1}=H_m+1/(m+1)$ and clearing denominators reduces strict decrease to $S+h-1>0$.
Hence $Z>Y_1(h)$.
For $7/2\le h\le S$ even the first two terms $h-(h^2+5)/(2S)$ exceed $17/10>\log(133/25)$, by evaluation at $7/2$.

For $25/12\le h\le7/2$ use $7<e^2<15/2$ and the derivative above to obtain
\[
 Y_1(5/2)>41/160,\qquad -1/5<Y_1'(5/2)<-1/7 .
\]
In \eqref{eq:tangent} replace $Z$ by the tangent to $Y_1$ at $5/2$.
The resulting function is concave in $h$.
At the two endpoints the first two terms exceed $11/10$ and $17/10$, respectively. Thus the two lower bounds are
\[
 \frac{11}{10}+\frac73\left(\frac{41}{160}+\frac5{84}\right)-\frac7{72},
 \qquad
 \frac{17}{10}+\frac73\left(\frac{41}{160}-\frac15\right)-\frac7{72}.
\]
Both exceed $17/10$.

At the right endpoint $S=6(h+2)$ we have $S/a_0\ge14$, $\log14>13/5$ and $(m+1)h/(mS-h)\le5/23$.
Thus $Z>Y_2(h)$. Moreover,
\[
 h-\frac{h^2+5}{2S}=\frac{11h}{12}+\frac16-\frac{3}{4(h+2)}
 \ge\frac{11h}{12}-\frac1{48}.
\]
Since $12<e^{5/2}<25/2$, we have $Y_2(3)>14/39$ and $-3/10<Y_2'(3)<-4/15$.
Take the tangents to $Y_2(h)$ and $\log((27h+59)/5)$ at $h=3$.
By \eqref{eq:tangent} and $\log28<10/3$,
\begin{align*}
 g_m(6(h+2))-\log\frac{27h+59}5
 &>\frac{131}{48}+\frac{98}{117}-\frac7{72}-\frac{10}3\\
 &\quad+\left(\frac{11}{12}-\frac{27}{140}+\frac73 Y_2'(3)\right)(h-3).
\end{align*}
The constant term exceeds $1/8$, the coefficient of $h-3$ lies between zero and $1/9$, and $h-3>-1$. This proves strict positivity at the right endpoint. Concavity first in $\log S$ and then in $w$ completes the proof.
\end{proof}

By Lemmas~\ref{lem:R} and \ref{lem:Llarge}, \eqref{eq:goal} holds throughout \eqref{eq:bigh}.
Hence \eqref{eq:En} implies $\E>1$, a contradiction.

\subsection{A concave lower bound for the remaining range}\label{sec:4}
Recall $H=m(1-a/q)$. It remains to consider
\begin{equation}\label{eq:smallS}
 S\le28/5\quad(m=3),\qquad S\le24/5\quad(m\ge4).
\end{equation}
Lemma~\ref{lem:Sp} gives $S>2$ and $p>1$.
In each of the cases below we first check $A=a/r>m/n$ so that \eqref{eq:centeraverage} applies.
We shall use Lemma~\ref{lem:Mg} with
\[
 \psi_3(x)=3x/8-x^2/28,\qquad \psi_4(x)=2x/5-x^2/27 .
\]

Put $V_l(\xi)=l(1-\xi^{1/l})$, which increases with $l$.
Since $p>1$, $S>\nu$, $w<\xi$ and $Tw(1-w^{1/m})=(p-a)/r>\nu\xi V_m(\xi)$.
Take $X=\nu(1-\xi)<D(1-w)$. For $1\le l\le m$, $j\in\{3,4\}$ with $j\le m$, and $0<\rho\le\theta$, if $\psi_j(X)\ge0$ we obtain
\begin{equation}\label{eq:Lf}
 L(w)>\mathcal L(\xi,\nu):=\nu \xi V_l(\xi)+\rho(1-\xi)\psi_j(\nu(1-\xi)).
\end{equation}
We keep $l,j,\rho$ fixed on each interval. Writing $\psi_j(x)=cx-ex^2$ gives
\begin{align*}
 \frac{\partial_{\xi\xi}\mathcal L}{\nu}
 &=-(1+1/l)\xi^{1/l-1}+\rho\{2c-6e\nu(1-\xi)\}<0,\\
 \partial_\nu\mathcal L&=\xi V_l(\xi)+\rho(1-\xi)^2\psi_j'(\nu(1-\xi)).
\end{align*}
On each interval $[x_-,x_+]$ we choose $v=\nu_*\le\nu$ and $C_*\ge C(\xi,D_0)$.
First fix $v$ and compare $\mathcal L(x_\pm,v)$ with $\log(1+C_*v)$. Concavity in $\xi$ gives the comparison throughout the interval. Next fix the actual value of $\xi$ and compare the derivatives of $\mathcal L(\xi,t)$ and $\log(1+C_*t)$ for $v\le t\le\nu$. Only the explicit lower bound is varied in this last step. The parameters of the solution remain fixed.
For $b^l>x$ and $b>0$ we use the rational lower bound
\[
 \mathcal L(x,v)>\mathcal L_b(x,v)
 =v\big[lx(1-b)+\rho(1-x)^2\{c-ev(1-x)\}\big].
\]
In the tables below $b_\pm$ correspond to $x_\pm$. We give the differences
$\Delta_\pm=\mathcal L_{b_\pm}(x_\pm,v)-d_*$.
For $d_*=i/k$ in lowest terms, the last column of each table of differences gives
\[
 N=6!\,k^6\left(\sum_{h=0}^6\frac{d_*^h}{h!}-1-C_*v\right).
\]
Thus $N>0$ gives $\log(1+C_*v)<d_*$.
We shall also use $\Phi_m'(a)=m(a^{m-1}-a^{-2})<0$ for $0<a<1$.

We first treat dimension four. Here $D_0=3r$ and $h_2(t)=t-1+(t-1)^2/2$.
Use the first bound for $t-1$ in Section~\ref{sec:outerbounds} for the linear term and the second bound for the quadratic term in \eqref{eq:uncut}. Integration gives
\begin{equation}\label{eq:r4}
 3r^2<\frac12-\frac{3a}{7}+\frac{(1-3a/4)^2}{18r}.
\end{equation}
If $a\le1/2$, then $\nu\le28/5$ gives $r\ge10/21$, whereas $3(10/21)^2>1/2+21/180$.
If $a>1/2$ and $\xi\le1/6$, then $r\ge5/14$, whereas $3(5/14)^2>2/7+(5/8)^2(14/90)$.
Hence $\xi>1/6$ and $a>11/20$.

Move the right hand side of \eqref{eq:r4} to the left and denote the difference by $F(a,r)$. It is increasing in each variable for $0<a<1$, $r>0$. Since $a=\xi^{1/3}>a_*$, the following values give $r<r_*$.
\[
\begin{array}{c|c|c|c}
 \text{range of }\xi&a_*&r_*&F(a_*,r_*)\\ \hline
 \xi>1/6&11/20&1/3&3097/268800\\
 \xi\ge1/5&29/50&13/40&71273/6552000\\
 \xi\ge1/4&5/8&5/16&859/80640\\
 \xi\ge1/3&69/100&13/45&206659/157248000
\end{array}
\]
In particular $A=a/r>1$.
If $\xi\ge23/60$, then $a>29/40$, $\Phi_3(a)\le23/60-1+33/29$ and
\[
 \sqrt{\frac{23/60-1+33/29}{3(23/60)}}\ \frac{21}{20}
 <\frac{32}{45}<1-r .
\]
Since $(1+2r/3)^{1/4}<21/20$, this proves \eqref{eq:direct4}.

The remaining intervals for $m=3$ admit the following bounds.
\begin{equation}\label{eq:tab4}
\begin{array}{c|c|c|c|c}
 \text{range of }\xi&\nu_*&C_*&d_*&1+C_*\nu_*\\ \hline
 [1/6,1/4]&41/10&24/25&8/5&617/125\\
 {[1/4,1/3]}&16/5&23/25&11/8&493/125\\
 {[1/3,23/60]}&3&43/50&32/25&179/50
\end{array}
\end{equation}
In the first row $r<1/3$ gives $\nu>5$ if $\xi\le1/5$, and $r<13/40$ gives $\nu>160/39$ otherwise.
In the second row $3r\xi<5/16$ and in the third $3r\xi<3(13/45)(23/60)=299/900<1/3$.
Use $\nu=1/(3r\xi)$.

For the first row, $a^3\Phi_3(a)<11/40$ from the proof of Lemma~\ref{lem:R} gives $C\le\sqrt{33/40}(11/9)^{1/4}<24/25$.
For $a>11/20$ the function $a^3\Phi_3(a)$ decreases. Its derivative has the sign of $2a^4-4a+2$, a strictly convex function negative at $11/20$ and zero at one.
Using $4^{-1/3}>22/35$ in the second row and $3^{-1/3}>9/13$ in the third yields, respectively,
\[
 C<\sqrt{\tfrac34(39/22-3/4)}\ \frac{21}{20}<\frac{23}{25},
 \qquad C<\sqrt{2/3}\ \frac{21}{20}<\frac{43}{50}.
\]

In \eqref{eq:Lf} take $l=j=3$ and $\rho=36/37$ since $S>\nu\ge3$.
We have $\psi_3'>0$ at $\nu(1-\xi)<14/3$.
Substitution at the endpoints of \eqref{eq:tab4} gives, in the same order,
\[
\begin{array}{cc|cc|c}
 b_-&b_+&\Delta_-&\Delta_+&N\\ \hline
 5/9&19/30&4447/372960&203121/1657600&117184\\
 19/30&25/36&603/51800&7583/466200&41807377/25\\
 25/36&8/11&2369/77700&2353/616000&2692081624
\end{array}
\]
By concavity this proves $\mathcal L(\xi,\nu_*)>d_*>\log(1+C_*\nu_*)$.
Also $\partial_\nu\mathcal L\ge \xi V_3(\xi)$.
Using the same endpoint bounds and concavity, the latter quantity is at least $2/9,11/40,11/36$ in the three rows, respectively.
These bounds exceed $1/(1+\nu_*)$ by $4/153$, $31/840$ and $1/18$, respectively, and $C_* /(1+C_*t)\le 1/(1+\nu_*)$ for $t\ge\nu_*$.
Thus $\mathcal L(\xi,\nu)>\log(1+C_*\nu)$ throughout \eqref{eq:tab4}, as required in \eqref{eq:goal}.

It remains to consider $m\ge4$. We claim that
\begin{equation}\label{eq:smallD0}
 D_0<15/8,\qquad \xi>1/9.
\end{equation}
For the bounds on $J_0$ below, summing a geometric majorant for the terms of $e^t$ starting at $t^5/5!$ gives
\[
 J_0(t)<\frac{t(360+60t+10t^2+t^3)}{120(6-t)}\qquad(0<t<6).
\]
Suppose $D_0\ge15/8$. If $\xi\ge1/9$, then $H/D_0<(8/15)(1+\log9)<7/4$.
If $\xi\le1/9$, use $\nu<24/5$ to get $H/D_0<(24/5)\xi(1-\log\xi)\le(8/15)(1+\log9)$.
Both cases contradict \eqref{eq:out4} since $J_0(7/4)<15/8$.
Thus $D_0<15/8$ and $\xi=1/(D_0\nu)>1/9$.
In particular $A=ma/D_0>4(1/9)^{1/4}(8/15)>1$.

For $m=4$, $H=4(1-4a/5)<54/25$.
If $D_0\ge3/2$, the second inequality in \eqref{eq:out4} gives $D_0<J_0(36/25)<3/2$.
Thus $D_0<3/2$, $\xi>5/36$ and $a>61/100$.
If $D_0\ge4/3$, then $\chi H/D_0<7/6$, contrary to $J_0(7/6)<1\le\chi D_0$ and \eqref{eq:out4}.
Hence $\xi>5/32$, $a>5/8$ and $H<2$.
If $D_0\ge5/4$ then likewise $J_0(\chi H/D_0)<J_0(6/5)<15/16\le\chi D_0$. This proves
\begin{equation}\label{eq:D0four}
 D_0<5/4,\qquad \xi>1/6\qquad(m=4).
\end{equation}
If $m=4$ and $\xi\ge3/10$, then $a>8/11$ and $\Phi_m(a)<-7/10+3/2=4/5$.
As $(1+\chi D_0/3)^{1/3}<(21/16)^{1/3}<9/8$ and
$(2/(3\sqrt3))\sqrt{8/3}(9/8)<8/11$, we obtain \eqref{eq:direct4}.

If $m\ge5$ and $\xi\ge1/4$, then $a>3/4$ and
$m(4^{1/m}-1)\le5(4^{1/5}-1)<5/3$ gives $\Phi_m(a)<11/12$.
By \eqref{eq:smallD0} the left hand side of \eqref{eq:direct4} is at most
$(1/(2\sqrt3))\sqrt{11/3}\sqrt{13/8}<3/4$.
Furthermore, if $m\ge5$ and $\xi\ge1/6$, then $H<1+\log6<14/5$.
If $D_0\ge5/3$, then $D_0<J_0(42/25)<5/3$, a contradiction.

On the remaining intervals the first inequality in \eqref{eq:Cconc} gives
$C(\xi,D_0)<43/50=:C_*$.
Indeed, for $m=4$ use \eqref{eq:D0four} to obtain the bound $53/(36\sqrt3)$.
For $m\ge5$ the expression in brackets decreases with $m$ and at $m=5$ and $D_0=15/8$ equals $95/64$.

Take $j=4$ and $\rho=49/50$ in \eqref{eq:Lf}.
The table gives $l$ and a lower bound $\nu_*$ following from \eqref{eq:D0four}, \eqref{eq:smallD0} and the preceding bound for $D_0$.
In every row $mnS>mn\nu_*\ge160/3$, so $\theta>\rho$.
\[
\begin{array}{c|c|c|c|c|c}
 m&\text{range of }\xi&l&\nu_*&d_*&1+C_*\nu_*\\ \hline
 4&[1/6,3/10]&4&8/3&6/5&247/75\\
 \ge5&[1/9,1/6]&5&16/5&4/3&469/125\\
 \ge5&[1/6,1/4]&5&12/5&9/8&383/125
\end{array}
\]
The corresponding differences are
\[
\begin{array}{cc|cc|c}
 b_-&b_+&\Delta_-&\Delta_+&N\\ \hline
 16/25&3/4&2716/164025&17984/759375&291936\\
 13/20&7/10&233504/12301875&2236/18225&523456/25\\
 7/10&19/25&119/16200&9/250&74042937/25
\end{array}
\]
By concavity, $\mathcal L(\xi,\nu_*)>d_*>\log(1+C_*\nu_*)$.
In all three rows $X=\nu(1-\xi)<64/15$ and
\[
 \rho(1-\xi)^2 \psi_4'(X)>
 \frac{49}{50}\left(\frac7{10}\right)^2
 \left(\frac25-\frac{128}{405}\right)=\frac1{25}+\frac{317}{1012500}.
\]
The endpoint values above and concavity of $\xi V_l(\xi)$ give lower bounds $6/25,7/36,1/4$, respectively.
Adding $1/25$ and subtracting $C_* /(1+C_*\nu_*)$ gives $233/12350$, $2209/422100$ and $357/38300$, respectively.
Thus $\mathcal L(\xi,\nu)>\log(1+C_*\nu)$.
This proves \eqref{eq:goal} in the remaining cases.

\begin{proof}[Conclusion of the proof of Proposition~\ref{prop:allstat}]
For $n\ge4$, \eqref{eq:goal} gives \eqref{eq:targethigher}. Hence \eqref{eq:En} yields $\E(s)>1$, contrary to the assumption in Section~\ref{sec:flux}. Together with the case $n=3$ proved in Section~\ref{sec:compare}, this excludes a zero of $I$ in $(0,R]$ whenever $\E(s)\le1$.
\end{proof}

\section{The multiplier and the optimal value}\label{sec:turn}
The energy is strictly increasing on $(0,s_*]$ by Proposition~\ref{prop:branch}. We now show that the multiplier has a single maximum on this same interval. The turn determines both the number of solutions at fixed coefficient under the energy bound and the change of convexity of the optimal value.
\subsection{The turning point of the multiplier}\label{sec:pair}
Recall that $\Xi(s)=R(s)^n$, $Y_s(r)=V_s(Rr)$, $W_s=\partial_sY_s$ and $M(s)=\mathcal J(Y_s)$. For $0<s\le s_*$, existence and Proposition~\ref{prop:branch} imply that $Y_s$ maximizes $\mathcal J$ at energy $\|\nabla Y_s\|_n^n$.
For radial variations define
\[
 \mathfrak l_s(\phi)=\int_B g(Y_s)\phi\dd x,\qquad
 \mathcal Q_s(\phi,\psi)=\int_B m|Y_s'|^{n-2}\partial_r\phi\,\partial_r\psi\dd x
       -\Xi\int_B g'(Y_s)\phi\psi\dd x .
\]
For radial Lipschitz functions $\phi$ vanishing at $r=1$, $\mathcal Q_s(\phi,\phi)\ge0$ if $\mathfrak l_s(\phi)=0$.
Indeed, multiply $Y_s+t\phi$ by the positive factor preserving its energy.
The derivative of the factor at zero vanishes by tangency. Along this curve $v\mapsto\|\nabla v\|_n^n/n-\Xi |B|\mathcal J(v)/q$ has a minimum at zero. Its first variation vanishes by the equation and its second derivative is $\mathcal Q_s(\phi,\phi)$.
The differentiation is legitimate since $Y_s$ vanishes to first order at the boundary and $|\phi|\le C_\phi Y_s$.
For any $s>0$, differentiating the equation and the integral gives, with $W=W_s$,
\begin{equation}\label{eq:pair}
 \mathcal Q_s(W,\cdot)=\Xi'\mathfrak l_s,\qquad M'=q\mathfrak l_s(W)/|B|.
\end{equation}
For $0<s\le s_*$, Proposition~\ref{prop:branch} and \eqref{eq:pair} give $\mathfrak l_s(W_s)>0$,
$\mathcal Q_s(W_s,W_s)=\Xi'\mathfrak l_s(W_s)$ and $W_s$ is orthogonal to the tangent space with respect to $\mathcal Q_s$.
At a turn we compare $Y_s$ with a positive solution of the linearized equation. The quotient of the two solutions also occurs in Picone's identity, used for semilinear problems in \cite[Lemma 2.1, Eq.~(2.1)]{K}. For the $n$-Laplacian we must in addition estimate a cubic term in the radial derivative of $W_s$.

\begin{prop}\label{prop:turn}
There is a unique $s_0\in(0,s_*)$ such that $\Xi'(s_0)=0$.
We have $\Xi'>0$ on $(0,s_0)$, $\Xi''(s_0)<0$ and $\Xi'<0$ on $(s_0,s_*]$.
\end{prop}
\begin{proof}
We first determine the signs of $\Xi'$ near zero and at $s_*$. Write $Y=Y_s$ and set
\[
 H(v)=\frac{v g'(v)}{g(v)}=\frac1m+qv^q,\qquad
 H(v)-m=q\big(v^q-(m-1)\big).
\]
Test the equation for $Y$ with $\phi^2/Y$ and complete the square to get
\begin{align*}
 \mathcal Q_s(\phi,\phi)
 &=m\int_B |Y'|^{m-1}(\phi'-\phi Y'/Y)^2\dd x\\
 &\quad+\Xi\int_B\frac{g(Y)}Y(m-H(Y))\phi^2\dd x .
\end{align*}
This test is admissible for the radial variations above, since both $\phi/Y$ and the derivative of $\phi^2/Y$ are bounded.
For $s^q<m-1$, setting $\phi=W_s$ gives $\Xi'>0$.

At $s=s_*$ we have $\E=1$, so H\"older's inequality gives $\tau(x)\ge x$ and $0\le\omega\le1$ in \eqref{eq:mass}.
By \eqref{eq:mass} and Proposition~\ref{prop:compact} we have $\mu:=\int_0^T\omega\dd x=M(s_*)-1=\Max_1>e^{H_m}>3m/2$, using $H_m>\log m+1/2$ from the trapezoidal bound for $1/x$.
To compute $\mathcal Q_s(Y,Y)$, let $x=Y(e^{-\tau/n})^q$ and $\Omega(\tau)=e^{x-\tau}$. Thus $\omega(x)=\Omega(\tau)$ and $\omega\dd x=(\Omega+\Omega')\dd\tau$. Integration by parts, using $x(0)=0$ and $x(\infty)=T$, gives
\[
 \int_0^\infty x^j\Omega\dd\tau
 =\int_0^T(x^j+jx^{j-1})\omega\dd x\qquad (j=1,2).
\]
For $\phi=Y$ the square above vanishes, so that $-\mathcal Q_s(Y,Y)/(q\Xi|B|)$ equals $\int_0^\infty(x^2-(m-1)x)\Omega\dd\tau$. Writing $P_2(x)=x^2+(3-m)x-(m-1)$, we find
\begin{align*}
 \frac{-\mathcal Q_s(Y,Y)}{q\Xi|B|}
 &=\int_0^T P_2(x)\omega(x)\dd x\ge\int_0^\mu P_2(x)\dd x\\
 &=\mu\left(\frac{\mu^2}3+\frac{3-m}2\mu-(m-1)\right)>0 .
\end{align*}
Indeed, $P_2(x)-P_2(\mu)=(x-\mu)(x+\mu+3-m)$ has the sign of $x-\mu$.
Multiply by $\omega-\mathbf1_{[0,\mu]}$ and integrate. The last inequality follows from $\mu/3>m/2$.
Decomposing $Y$ into a tangent vector and a multiple of $W_s$, we obtain $\Xi'(s_*)<0$ from orthogonality and nonnegativity on the tangent space.

It remains to prove $\Xi''(s)<0$ whenever $0<s<s_*$ and $\Xi'(s)=0$. Fix such an $s$. Then $W=W_s=Z(R\,\cdot)$ with $Z(R)=0$.
By Proposition~\ref{prop:branch}, $Z/(-V_s')$ decreases strictly, whence $W>0$ on $[0,1)$.
The linearized equation gives $W'<0$ on $(0,1]$.
Use the notation
\[
 a=-Y',\quad b=-W',\quad \eta=W/Y,\quad k=b/a,\quad P=m r^m a^{m-1}.
\]
The centre expansions and the simple boundary zeros imply that $\eta,k$ are bounded.
The two radial equations give
\begin{equation}\label{eq:hwr}
 (P Y^2 \eta')'=-\Xi r^m g(Y)W\big(H(Y)-m\big),\qquad
 \int_B g(Y)W\big(H(Y)-m\big)\dd x=0 .
\end{equation}
The integral vanishes since $P(YW'-Y'W)$ is zero at both ends.
Since $g(Y)W>0$ in the interior and $H(Y)-m$ is strictly decreasing, the zero integral forces exactly one change of sign. The integral of $r^m g(Y)W(H(Y)-m)$ from zero to any $r\in(0,1)$ is therefore positive. The first identity gives $\eta'<0$. In particular $H(Y)\eta^2$ decreases with the radius.

Use the fixed function $W$ as a test in \eqref{eq:pair} at nearby heights and take a difference quotient.
Since $\mathcal Q_s(\cdot,W)=0$ for radial variations, we get
\begin{equation}\label{eq:turnd}
 \Xi''(s)\mathfrak l_s(W)=m(m-1)\int_B a^{m-2}b^3\dd x
 -\Xi\int_B g''(Y)W^3\dd x .
\end{equation}
More precisely, at height $\sigma$ the quotient on the side of the bilinear forms is
$(\mathcal Q_\sigma-\mathcal Q_s)(W_\sigma,W)/(\sigma-s)$.
We have $W_\sigma\to W$ in $C^1[0,1]$. Near the boundary $Y_\sigma(r)\simeq1-r$ and $|W_\sigma|\le C(1-r)$ uniformly for $\sigma$ near $s$, with constants depending on $s,n$.
Since $|g''(v)|\le C v^{q-3}$ near zero, the difference quotient of the potential coefficient times $W_\sigma W$ is bounded by $C(1-r)^q$.
The difference quotient of the gradient coefficient is bounded.
Hence dominated convergence and $\mathfrak l_\sigma(W)\to\mathfrak l_s(W)$ give \eqref{eq:turnd}.

To bound the cubic term let $D=r^m a^m$.
Then $D'=\Xi r^m g(Y)$ and $(Dk)'=\Xi r^m g'(Y)W/m$.
Using $(Dk^2)'=2k(Dk)'-k^2D'$ and integrating by parts gives
\begin{align*}
 \int_B a^{m-2}b^3\dd x
 &=|\cS|\int_0^1 W(Dk^2)'\dd r\\
 &=\Xi\int_B g(Y)W\left(2k\frac{H(Y)\eta}{m}-k^2\right)\dd x\\
 &\le\Xi\int_B g(Y)W\frac{H(Y)^2\eta^2}{m^2}\dd x .
\end{align*}
Since $v^2g''(v)/g(v)=H(v)^2-H(v)+q^2v^q$, we find
\[
 \Xi''(s)\mathfrak l_s(W)
 \le-\Xi\int_B g(Y)W
 \left[\frac{H(Y)\eta^2}{m}\big(H(Y)-m\big)+q^2 Y^q \eta^2\right]\dd x<0 .
\]
For the first term in brackets subtract the value of $H(Y)\eta^2/m$ at the change of sign, using the zero integral in \eqref{eq:hwr}. The resulting integrand is nonnegative, while the second term gives strict positivity.
Thus at every stationary point $\Xi'$ changes from positive to negative. Its continuity and the endpoint signs give exactly one such point.
\end{proof}

The sign change of $\Xi'$ determines the curvature of the optimal value as a function of the energy. For $0\le t\le1$ set
\[
 \mathcal S(t)=\sup_{\|\nabla u\|_n^n\le t,\,u\in W^{1,n}_0(B)}
 \frac1{|B|}\int_Be^{\alpha_n|u|^q}\dd x
 =1+\lambda\Max_\lambda,\qquad \lambda=t^{1/m}.
\]

\begin{cor}\label{th:turn}
The function $\mathcal S$ has a unique inflection point $t_0=\E(s_0)$ in $(0,1)$. Its second derivative is negative on $(0,t_0)$, zero at $t_0$ and positive on $(t_0,1)$.
\end{cor}
\begin{proof}
For $0<t\le1$ choose $s\le s_*$ with $\E(s)=t$.
Equations \eqref{eq:root} and \eqref{eq:EM} give
\begin{equation}\label{eq:curve}
 \mathcal S(t)=M(s),\qquad
 \mathcal S'(t)=\frac{n^n}{m\Xi(s)},\qquad
 \mathcal S''(t)=-\frac{n^n\Xi'(s)}{m\Xi(s)^2\E'(s)} .
\end{equation}
The derivatives at one are taken from the left. Now apply Propositions~\ref{prop:branch} and \ref{prop:turn}.
\end{proof}

\subsection{Dependence on the exponent down to zero}\label{sec:normalize}
To obtain estimates uniform down to $\lambda=0$ we return to the unit gradient norm in Theorem~\ref{th:unique} and take $\beta=0$. Define
\[
 v_\lambda=c_n U_\lambda,\quad
 G_\lambda(t)=\frac1q E_\lambda(|t|^q),\quad
 g_\lambda(t)=G_\lambda'(t)=|t|^{q-2}t e^{\lambda|t|^q},\quad g_\lambda(0)=0 .
\]
The equation and its test with $v_\lambda$ give
\begin{equation}\label{eq:Vlambda}
 -\Delta_n v_\lambda=\Lambda_\lambda g_\lambda(v_\lambda),\qquad
 \Lambda_\lambda\int_B v_\lambda^q e^{\lambda v_\lambda^q}\dd x=c_n^n .
\end{equation}
We claim that $(v_\lambda,\Lambda_\lambda)$ depends continuously on $\lambda\in[0,1]$ in $C^1(\overline B)\times\R$.
Let $\lambda_j\to\lambda$. Proposition~\ref{prop:compact} and uniqueness give $v_{\lambda_j}\to v_\lambda$ in $W^{1,n}_0(B)$, since every subsequence has a further subsequence with this limit.
The exponential bounds of Section~\ref{sec:transform} give convergence of $g_{\lambda_j}(v_{\lambda_j})$ in every finite $L^p(B)$ and of the integrals in \eqref{eq:Vlambda}. In particular $\Lambda_{\lambda_j}\to\Lambda_\lambda>0$.
Writing $a_\lambda=-v_\lambda'$ we have
\begin{equation}\label{eq:radialflux}
 a_\lambda(r)^m=\Lambda_\lambda r^{-m}\int_0^r t^m g_\lambda(v_\lambda(t))\dd t .
\end{equation}
For $p>n$, H\"older's inequality bounds the right hand side with $g_\lambda(v_\lambda)$ replaced by any radial $f$ by $C_{n,p}\Lambda_\lambda r^{1-n/p}\|f\|_p$ in absolute value.
Applying this bound to differences gives uniform convergence of the derivatives. The boundary condition gives the claim.

The derivative of the optimal value has a simple expression, including at the endpoints. For $0\le\lambda\le1$,
\begin{equation}\label{eq:derlambda}
 \frac{\dd}{\dd\lambda}(1+\lambda\Max_\lambda)
 =\frac1{|B|}\int_B v_\lambda^q e^{\lambda v_\lambda^q}\dd x
 =\frac{n^n}{\Lambda_\lambda}.
\end{equation}
Indeed, for $\lambda<\mu$ the difference quotient lies between the averages of
$(e^{\mu v^q}-e^{\lambda v^q})/(\mu-\lambda)$ at $v=v_\lambda$ and $v=v_\mu$, by maximality. Continuity gives the derivative, one-sided at the endpoints, and \eqref{eq:Vlambda} gives the last equality.
For any interior point $\lambda$ of a chord, the strictly convex function
$\mu\mapsto |B|^{-1}\int_B e^{\mu v_\lambda^q}\dd x$ lies below $1+\mu\Max_\mu$ with equality at $\lambda$.
This proves strict convexity of $1+\lambda\Max_\lambda$ and hence strict decrease of $\Lambda_\lambda$.

For $\gamma=(n-2)/(n-1)=2-q$ we shall use the uniform estimates
\begin{equation}\label{eq:weights}
 a_\lambda^{n-2}\simeq r^\gamma,\qquad v_\lambda(r)\simeq 1-r,\qquad
 g_\lambda'(v_\lambda)\simeq(1-r)^{-\gamma}
 \quad(0<r<1,\ 0\le\lambda\le1).
\end{equation}
All three ratios extend to positive continuous functions on the closed square. Indeed, by \eqref{eq:radialflux},
$a_\lambda(r)^m/r=\Lambda_\lambda\int_0^1t^m g_\lambda(v_\lambda(tr))\dd t$.
For the other two ratios use $v_\lambda(r)=\int_r^1a_\lambda(t)\dd t$ and
$g_\lambda'(v)=v^{q-2}e^{\lambda v^q}(q-1+q\lambda v^q)$ for $v>0$.

Although $\Lambda_\lambda$ decreases, the coefficient $\lambda^{m-1}\Lambda_\lambda$ of the equation with fixed exponent has a turning point. This gives the following count.

\begin{cor}\label{cor:multiplicity}
Let $0\le\beta<1$, $\kappa=1-\beta$. Consider
\begin{equation}\label{eq:pure}
 \begin{cases}
 -\Delta_n v=\mu\kappa^2|x|^{-n\beta}v^{1/m}e^{\kappa v^q}&\text{in }B,\\
 v\in W^{1,n}_0(B),\quad v\ge0,\quad 0<\|\nabla v\|_n^n\le c_n^n .
 \end{cases}
\end{equation}
For each $0<t\le1$ there is exactly one pair $(v,\mu)$ with $\|\nabla v\|_n^n=c_n^n t$.
For a prescribed $\mu>0$ let $\mu_c=\Xi(s_*)$ and $\mu_0=\Xi(s_0)$.
Then $0<\mu_c<\mu_0$ and the number of solutions of \eqref{eq:pure} is
\[
 \begin{cases}
 1,&0<\mu<\mu_c\ \text{or}\ \mu=\mu_0,\\
 2,&\mu_c\le\mu<\mu_0,\\
 0,&\mu>\mu_0.
 \end{cases}
\]
\end{cor}
\begin{proof}
Let $\lambda=t^{1/m}$. Then $\lambda^{-1/q}v$ satisfies \eqref{eq:mainPDE} with $\Lambda=\mu\lambda^{1-m}$.
By Proposition~\ref{prop:branch} and \eqref{eq:root} all the pairs are given by
\[
 v=c_n\lambda^{1/q}U_{\lambda,\beta},\qquad
 \mu=\lambda^{m-1}\Lambda_\lambda=\Xi(s_\lambda),\qquad 0<\lambda\le1 .
\]
As $m>1$, $\mu\to0$ as $\lambda\downarrow0$.
Now use Proposition~\ref{prop:turn} and strict increase of $s_\lambda$.
\end{proof}

\section{Constrained nondegeneracy and stability}\label{sec:uniform}
The positivity of the energy derivative is used twice here. It makes the radial kernel at the turning point transverse to the constraint, and it allows us to test a constrained null vector against the derivative of the radial solution. We first prove coercivity on the tangent space. We then compare the deficit with the error in the tangent plane inequality for the Dirichlet energy.
\subsection{The space of variations}\label{sec:var}
We first treat the unweighted problem. Recall that $v_\lambda=c_n U_\lambda$, $a_\lambda=-v_\lambda'$ and $\gamma=(n-2)/(n-1)$. By \eqref{eq:weights} the spaces of variations at all $v_\lambda$ agree, with equivalent norms. Let $\HH$ be the completion of $C_c^\infty(B)$ under
$\|\phi\|_\HH^2=\int_B r^\gamma|\nabla\phi|^2\dd x$.
Define
\[
 \begin{aligned}
 \ell_\lambda(\phi)&=\int_B g_\lambda(v_\lambda)\phi\dd x,\\
 D_\lambda(\phi,\psi)&=\int_B a_\lambda^{n-2}
 [\nabla\phi\cdot\nabla\psi+(n-2)\partial_r\phi\,\partial_r\psi]\dd x,\\
 Q_\lambda(\phi,\psi)&=D_\lambda(\phi,\psi)
 -\Lambda_\lambda\int_B g_\lambda'(v_\lambda)\phi\psi\dd x .
 \end{aligned}
\]
We verify that this form agrees with the second derivative on $W^{1,n}_0(B)$, despite the singularity at the boundary. Write $w=v_\lambda$. For $h\to0$ in $W^{1,n}_0(B)$ consider
\[
 d_h=\frac{g_\lambda(w+h)-g_\lambda(w)}{h},
 \qquad d_h=g_\lambda'(w)\ \text{where }h=0 .
\]
On $|h|\le w/2$ the mean value theorem gives $|d_h|\le C w^{-\gamma}$.
For $w/2<|h|\le1$ use the H\"older continuity of $g_\lambda$ of order $q-1$ on bounded intervals to obtain $|d_h|\le C|h|^{-\gamma}\le C' w^{-\gamma}$.
On $|h|>1$ we have $|d_h|\le C e^{C |h|^q}$. Hence, by Section~\ref{sec:transform} and \eqref{eq:weights}, $d_h\to g_\lambda'(w)$ in $L^p(B)$ for $1<p<1/\gamma$, by convergence in measure and boundedness at a slightly larger exponent. Pairing the difference with $h\psi$ and using $W^{1,n}_0(B)\hookrightarrow L^{2p/(p-1)}(B)$ gives a remainder $o(\|\nabla h\|_n)\|\nabla\psi\|_n$ in the first variation of the potential. The same proof applies to each $Y_s$ with $g_1$ since $Y_s(r)\simeq 1-r$ for fixed $s>0$.

By H\"older's inequality $W^{1,n}_0(B)$ embeds continuously in $\HH$.
In view of \eqref{eq:Vlambda}, the closure of the tangent space at $v_\lambda$ is $\ker\ell_\lambda$, as we now detail.

For $\phi\in C_c^\infty(B)$, Cauchy--Schwarz along rays gives
\[
 |\phi(r\omega)|^2\le
 \int_r^1 s^{m+\gamma}|\partial_s\phi(s\omega)|^2\dd s
 \int_r^1 s^{-m-\gamma}\dd s .
\]
The second factor multiplied by $r^m(1-r)^{-\gamma}$ is $O(r^{1-\gamma})$ at zero and $O((1-r)^{1-\gamma})$ at one.
Thus on bounded subsets of $\HH$ the weighted $L^2$ integrals over the two ends tend uniformly to zero as the ends shrink.
Local compactness in $L^2$ on closed annuli and a diagonal argument give the compact embedding
\begin{equation}\label{eq:compact}
 \HH\ \hookrightarrow\ L^2(B,(1-r)^{-\gamma}\dd x).
\end{equation}
The representatives on annuli and their gradients are given by the local $W^{1,2}$ limits of Cauchy sequences. Near the boundary $r^\gamma$ is bounded below, so the trace vanishes at $r=1$.
This proves continuity of $\ell_\lambda$ and $Q_\lambda$ by \eqref{eq:weights}.
Given $\psi_0\in C_c^\infty(B)$ with $\ell_\lambda(\psi_0)=1$, subtract $\ell_\lambda(\phi_j)\psi_0$ from any smooth approximating sequence $\phi_j$ for a tangent vector. This gives the required tangent approximations.

For smooth compactly supported $\phi$ with $\ell_\lambda(\phi)=0$ consider
$z(t)=c_n(v_\lambda+t\phi)/\|\nabla(v_\lambda+t\phi)\|_n$.
By \eqref{eq:Vlambda}, $\int_B|\nabla v_\lambda|^{n-2}\nabla v_\lambda\cdot\nabla\phi\dd x=\Lambda_\lambda\ell_\lambda(\phi)=0$, whence $\dot z(0)=\phi$.
The functional $v\mapsto\|\nabla v\|_n^n/n-\Lambda_\lambda\int_B G_\lambda(v)\dd x$ is stationary at $v_\lambda$ and has a minimum along this curve at zero. Thus $Q_\lambda(\phi,\phi)\ge0$. Outside the support of $\phi$, differentiation involves only multiples of $v_\lambda$ and $v_\lambda^2g_\lambda'(v_\lambda)$ is integrable.
By density, the form is nonnegative on $\ker\ell_\lambda$.

\subsection{Uniform coercivity on the tangent space}\label{sec:nondeg}
\begin{prop}\label{prop:unifq}
There is a number $b_n>0$ such that for all $0\le\lambda\le1$ and $\phi\in\HH$ with $\ell_\lambda(\phi)=0$,
\[
 Q_\lambda(\phi,\phi)\ge b_n\int_B a_\lambda^{n-2}|\nabla\phi|^2\dd x.
\]
\end{prop}
\begin{proof}
First fix $\lambda$ and let $\phi$ be tangent with $Q_\lambda(\phi,\phi)=0$.
Decompose $\phi=\bar\phi+\phi^\perp$ by spherical averaging. This averaging is continuous in $\HH$, the two components are orthogonal for $Q_\lambda$, and $\ell_\lambda(\phi^\perp)=0$.
Consequently both components have zero quadratic form.

To exclude the component of zero spherical mean put $a=a_\lambda$ and $P=mr^m a^{n-2}$.
For $v\in C^\infty_c(B)$ of zero spherical mean use
$\int_{\cS}|\nabla_{\cS}v|^2\dd\omega\ge m\int_{\cS}v^2\dd\omega$
at each radius, since $m$ is the first positive eigenvalue on the unit sphere.
Differentiation of the radial equation yields
\[
 -(P a')'+m r^{m-2}a^{n-2}a-\Lambda_\lambda r^m g_\lambda'(v_\lambda)a=0,\qquad a>0\quad(0<r\le1).
\]
Multiply by $v^2/a$ and integrate by parts along rays to get
\begin{equation}\label{eq:ground}
 Q_\lambda(v,v)\ge
 \int_{\cS}\int_0^1 P a^2
         \left|\partial_r\left(\frac{v}{a}\right)\right|^2\dd r\dd\omega .
\end{equation}
The central boundary term vanishes since $a'/a=O(1/r)$, $P=O(r^{m+\gamma})$ and $v=O(r)$.
For a general element of $\HH$ of zero spherical mean, approximate by compactly supported smooth functions and subtract their spherical means.
Restrict the right hand side to a closed annulus before passing to the limit, then exhaust the punctured ball.
Taking $v=\phi^\perp$ gives $v/a$ constant on almost every ray. Since $a(1)>0$ and the trace is zero, $v=0$.

Now let $\phi$ denote the radial component.
Nonnegativity on the tangent space gives $Q_\lambda(\phi,\cdot)=d\ell_\lambda$ for a scalar $d$, by polarization on that space.
For $\lambda>0$ and $s=s_\lambda$ the radial forms satisfy
\[
 Q_\lambda=\lambda^{-(n-2)/q}\mathcal Q_s,\qquad
 \ell_\lambda=\lambda^{-(q-1)/q}\mathfrak l_s ,
\]
where $\mathfrak l_s(\phi)=\int_B g(Y_s)\phi\dd x$ and $\mathcal Q_s$ is the radial form in Section~\ref{sec:pair}.
Since $W_s\in W^{1,n}_0(B)\subset\HH$, the identity \eqref{eq:pair} extends to the radial subspace of $\HH$.
Testing with $W_s$ gives $\mathcal Q_s(\phi,W_s)=\Xi'\mathfrak l_s(\phi)=0$.
As $\mathfrak l_s(W_s)>0$, we have $d=0$.

Both $z(r)=Z(Rr)$ and $\phi$ solve on $(0,1)$ the equation
\[
 -(P z')'=\Lambda_\lambda r^m g_\lambda'(v_\lambda)z,\qquad
 P=m r^m a_\lambda^{n-2}.
\]
The weak equation gives classical solutions on compact subintervals. The following argument applies at any fixed positive height, with constants allowed to depend on that height.
Near zero, $z=1+O(r^q)$, $z'=O(r^{1/m})$ and $Pz^2(\phi/z)'$ is constant.
On a sufficiently short interval $(0,r_0)$,
\[
 \int_0^{r_0}Pz^2|(\phi/z)'|^2\dd r
 \le C\int_0^{r_0}(P|\phi'|^2+r^m\phi^2)\dd r<\infty .
\]
Since $P\simeq r^{m+\gamma}$, a nonzero constant would make the left hand side infinite. Thus $\phi$ is a multiple of $z$ near zero and hence on $(0,1)$ by interior uniqueness.
If $Z(R)\ne0$, the trace makes the multiple zero.
If $Z(R)=0$, then $R'=0$ and $z=W_s$. Now tangency and $\mathfrak l_s(W_s)>0$ give the same conclusion.

For $\lambda=0$ test \eqref{eq:Vlambda} with $\phi^2/v_0$ for smooth compactly supported variations to get
\begin{align*}
 &D_0(\phi,\phi)-m\Lambda_0\int_B v_0^{q-2}\phi^2\dd x\\
 &\qquad=\int_B a_0^{n-2}
 \left[m\left|\phi_r-\frac{v_0'}{v_0}\phi\right|^2+
             r^{-2}|\nabla_{\cS}\phi|^2\right]\dd x\ge0 .
\end{align*}
Here $D_0$ denotes $D_\lambda$ at zero. Density and $q-1<m$ give $Q_0\ge(1-(q-1)/m)D_0$.

If the uniform bound failed, we could take $\lambda_j\to\lambda$ and $\|\phi_j\|_\HH=1$ with $\ell_{\lambda_j}(\phi_j)=0$ and $Q_{\lambda_j}(\phi_j,\phi_j)\to0$.
Pass to a weakly convergent subsequence.
By uniform convergence of the ratios in \eqref{eq:weights}, \eqref{eq:compact} and weak lower semicontinuity of the gradient term, the limit is tangent with nonpositive quadratic form, and hence vanishes.
Then the potential term tends to zero, contradicting the uniform positive lower bound on $D_{\lambda_j}(\phi_j,\phi_j)$.
\end{proof}

\begin{cor}\label{cor:index}
Let $t_0=\E(s_0)$ be as in Corollary~\ref{th:turn}. On the full space $\HH$ the index of $Q_\lambda$ is zero for $0\le\lambda^m\le t_0$ and one for $t_0<\lambda^m\le1$.
The kernel is nontrivial only at $\lambda^m=t_0$, where it is spanned by $W_{s_0}$.
\end{cor}
\begin{proof}
At $\lambda=0$ the square identity in the proof of Proposition~\ref{prop:unifq} gives strict positivity.
For $\lambda>0$ and $s=s_\lambda$ write $\HH=\ker\ell_\lambda\oplus\R W_s$.
This is a $Q_\lambda$-orthogonal decomposition since $W_s$ is radial and \eqref{eq:pair} applies to spherical averages.
The sign on the line is determined by $\mathcal Q_s(W_s,W_s)=\Xi'\mathfrak l_s(W_s)$. Apply Propositions~\ref{prop:unifq} and \ref{prop:turn}.
\end{proof}

\subsection{From the second variation to the deficit}\label{sec:local}
For $A,H\in\R^n$ put
\[
 b(A,H)=\frac{|A+H|^n-|A|^n}{n}-|A|^{n-2}A\cdot H .
\]
Then
\begin{equation}\label{eq:breg}
 b(A,H)\simeq |A|^{n-2}|H|^2+|H|^n .
\end{equation}
If $|H|\le|A|/2$, integrate the second derivative on the segment where $|A+tH|\simeq|A|$.
Otherwise normalize by homogeneity to $|H|=1$ and use strict convexity on the compact set $|A|\le2$, $|H|=1$.
Recall that $\D_{\lambda,\beta}(u)=1-|L_{\lambda,\beta}(u)|$, where $L_{\lambda,\beta}$ is the linear functional defined before Theorem~\ref{th:full}. For $u\in\A$ and $\sigma=\pm1$,
\begin{align}
 1-\sigma L_{\lambda,\beta}(u)
 &=\frac{1-\|\nabla u\|_n^n}n+
 \int_B b\big(\sigma\nabla U_{\lambda,\beta},\nabla u-\sigma\nabla U_{\lambda,\beta}\big)\dd x,
 \label{eq:idD}
\end{align}
since $\|\nabla U_{\lambda,\beta}\|_n^n=1$.
Taking the smaller of the two values proves the second comparison in \eqref{eq:global}.

The next estimate serves both for the deficit and for the strict local maximum in Theorem~\ref{th:super}~\textup{(ii)}. For the latter application the reference solution may have energy above the critical level. Accordingly, the hypothesis on the reference solutions is weak convergence to a maximizer. Recall $G_\lambda(t)=E_\lambda(|t|^q)/q$ and $g_\lambda=G_\lambda'$. For $w\in L^\infty(B)$ and $h\in W^{1,n}_0(B)$ put
\[
 P_{\lambda,w}(h)=\int_B[G_\lambda(w+h)-G_\lambda(w)-g_\lambda(w)h]\dd x .
\]

\begin{lemma}\label{lem:local}
Let $\lambda_j\in[0,1]$ tend to $\lambda$ and let $w_j\in W^{1,n}_0(B)$ be nonzero nonnegative weak solutions of
\[
 -\Delta_n w_j=\Lambda_j g_{\lambda_j}(w_j)\quad\text{in }B,\qquad
 w_j\rightharpoonup v_\lambda\quad\text{in }W^{1,n}_0(B).
\]
Then $w_j\to v_\lambda$ in $C^1(\overline B)$ and $\Lambda_j\to\Lambda_\lambda$.
If $0\ne h_j\in W^{1,n}_0(B)$, $\|\nabla h_j\|_n\to0$ and
$\|\nabla(w_j+h_j)\|_n\le\|\nabla w_j\|_n$, then
\begin{equation}\label{eq:local}
 \delta_j^2:=-\Lambda_j\int_B g_{\lambda_j}(w_j)h_j\dd x>0,\qquad
 \limsup_{j\to\infty}\frac{\Lambda_j P_{\lambda_j,w_j}(h_j)}{\delta_j^2}<1 .
\end{equation}
\end{lemma}
\begin{proof}
We first use the nonzero weak limit to exclude concentration of $w_j$. This will give control of the coefficients in the quadratic forms. We then normalize the variations by $\delta_j$ to obtain a tangent vector at the limit.
The sequence is bounded in $W^{1,n}_0(B)$ and converges to $v_\lambda$ in every finite $L^p(B)$, $p\ge1$. Testing with $w_j$ gives
\[
 0<\Lambda_j=\frac{\|\nabla w_j\|_n^n}
 {\int_B w_j^q e^{\lambda_j w_j^q}\dd x}
 \le\frac{\|\nabla w_j\|_n^n}{\|w_j\|_q^q}\le C .
\]
The bound here may depend on the sequence.
By Sections~\ref{sec:sym} and \ref{sec:initial} the solutions are radial with finite central values.

If $\lambda>0$, then $\lambda_j>0$ for large $j$. The rescaling in \eqref{eq:root}, without prescribing the energy, gives
$\lambda_j^{1/q}w_j=Y_{s_j}$ with $s_j=\lambda_j^{1/q}w_j(0)$.
If $s_j\to\infty$ along a subsequence, \eqref{eq:slopelimit} and the zero boundary values give $w_j\to0$ uniformly on every annulus $r_0\le r\le1$, $r_0>0$. This contradicts $v_\lambda>0$ in $B$. Thus the $w_j$ are uniformly bounded.
If $\lambda=0$, for each fixed $p>1$ we have $2p\lambda_j\|\nabla w_j\|_n^q\le\alpha_n$ for large $j$. The critical inequality and H\"older's inequality then bound $g_{\lambda_j}(w_j)$ in $L^p(B)$.
In both cases convergence in measure and the bounds with larger exponents give
$g_{\lambda_j}(w_j)\to g_\lambda(v_\lambda)$ in every finite $L^p(B)$.

On any subsequence with $\Lambda_j$ convergent, the flux estimate following \eqref{eq:radialflux} with $p>n$ gives uniform convergence of $(-w_j')^m$, hence of $w_j'$ and $w_j$.
The limit is $v_\lambda$ by weak convergence, and testing again gives $\lim\Lambda_j=\Lambda_\lambda$ by \eqref{eq:Vlambda}. This proves both convergences for the whole sequence.

Testing the equation with $h_j$ gives
\begin{equation}\label{eq:delta}
 \delta_j^2=
 \frac{\|\nabla w_j\|_n^n-\|\nabla(w_j+h_j)\|_n^n}{n}
 +\int_B b(\nabla w_j,\nabla h_j)\dd x .
\end{equation}
The first term is nonnegative and the second is positive by \eqref{eq:breg}.
Put $a_j=-w_j'$. The proof of \eqref{eq:weights} by integration of the flux gives
\[
 \frac{a_j^{n-2}}{r^\gamma}\longrightarrow\frac{a_\lambda^{n-2}}{r^\gamma},\qquad
 \frac{w_j}{1-r}\longrightarrow\frac{v_\lambda}{1-r}
\]
uniformly on $[0,1]$ after continuous extension. Both limits are strictly positive.
By \eqref{eq:weights}, \eqref{eq:breg} and \eqref{eq:delta}, for all sufficiently large $j$ we have
$\|h_j\|_\HH^2+\|\nabla h_j\|_n^n\le C_n\delta_j^2$.
The starting index may depend on the sequence. Also $\delta_j\to0$ by H\"older's inequality.

If \eqref{eq:local} fails, choose a subsequence on which the quotient tends to its upper limit, possibly infinite. On a further subsequence $h_j/\delta_j\rightharpoonup\phi$ in $\HH$ and $h_j\to0$ almost everywhere. We keep this subsequence throughout the proof.
By \eqref{eq:compact} and $\int_B g_{\lambda_j}(w_j)h_j/\delta_j\dd x=-\delta_j/\Lambda_j$, the limit satisfies $\ell_\lambda(\phi)=0$.
To use Proposition~\ref{prop:unifq} we need an expansion of the potential and a lower bound for the gradient term. We claim that
\begin{equation}\label{eq:two}
 \begin{aligned}
 \frac{P_{\lambda_j,w_j}(h_j)}{\delta_j^2}&\longrightarrow
 \frac12\int_B g_\lambda'(v_\lambda)\phi^2\dd x,\\
 \liminf_j\frac{\int_B b(\nabla w_j,\nabla h_j)\dd x}{\delta_j^2}
 &\ge\tfrac12 D_\lambda(\phi,\phi).
 \end{aligned}
\end{equation}
Write $\varpi(r)=(1-r)^{-\gamma}$. By \eqref{eq:compact}, $h_j/\delta_j\to\phi$ strongly in $L^2(B,\varpi\dd x)$.
We use this convergence near the boundary, where $g_\lambda'(v_\lambda)$ is unbounded.

Let $0<v\le 1+\sup_\lambda\|v_\lambda\|_\infty$ and $0<|h|\le1$. Then
\begin{equation}\label{eq:ratio}
 0\le \frac{G_\lambda(v+h)-G_\lambda(v)-g_\lambda(v)h}{h^2}\le C_n v^{q-2}.
\end{equation}
If $|h|\le v/2$, use $g_\lambda'(v+t h)\le C_n v^{q-2}$ on the segment.
If $|h|>v/2$, uniform H\"older continuity of $g_\lambda$ of order $q-1$ on bounded intervals gives the upper bound $C_n |h|^{q-2}\le C_n' v^{q-2}$.
This continuity follows from that of $t\mapsto |t|^{q-2}t$ and the uniform Lipschitz bound on the exponential factor on such intervals.
Define the quotient at $h=0$ to be $g_\lambda'(v)/2$.
Take $v=w_j$, $h=h_j$ and $\lambda=\lambda_j$ in this quotient, multiply by $\mathbf1_{\{|h_j|\le1\}}$ and divide by $\varpi$.
By uniform convergence of $w_j/(1-r)$ the result is uniformly bounded and converges a.e. to $g_\lambda'(v_\lambda)/(2\varpi)$.
Since $\varpi(h_j/\delta_j)^2\to \varpi\phi^2$ in $L^1$, this gives the limit on the indicated region.

On $|h_j|>1$ the integrand in $P_{\lambda_j,w_j}$ is at most $C_n|h_j|^{2n}e^{C_n|h_j|^q}$ by $E_{\lambda_j}(t)\le te^t$ for $t\ge0$.
Put $t_j=\|\nabla h_j\|_n\to0$. We have $t_j>0$ since $\delta_j>0$, and $2C_n t_j^q\le\alpha_n$ for large $j$.
The critical inequality for $h_j/t_j$ yields
\[
 \int_B|h_j|^{2n}e^{C_n |h_j|^q}\dd x
 \le \|h_j\|_{4n}^{2n}\left(\int_B e^{2C_n|h_j|^q}\dd x\right)^{1/2}
 \le C_n' t_j^{2n}=O(\delta_j^4).
\]
Here $\|h_j\|_{4n}\le C_n t_j$ follows from the same inequality.

For the gradient term we use convexity at a fixed smooth variation. Set
\[
 B_j(\psi)=\delta_j^{-2}\int_B b(\nabla w_j,\delta_j\nabla\psi)\dd x .
\]
For $\psi\in C_c^\infty(B\setminus\{0\})$ we have
\[
 B_j(h_j/\delta_j)\ge B_j(\psi)+B_j'(\psi)[h_j/\delta_j-\psi] .
\]
The Hessian of $\xi\mapsto|\xi|^n/n$ at $\nabla w_j+t\delta_j\nabla\psi$ converges uniformly to its value at $\nabla v_\lambda$ for $0\le t\le1$. Integrating in $t$ gives $B_j(\psi)\to D_\lambda(\psi,\psi)/2$.
In the derivative the vector multiplying $\nabla(h_j/\delta_j-\psi)$ is the average of these Hessians applied to $\nabla\psi$. It vanishes off the support of $\psi$. On this support $r^\gamma$ is bounded below, so we can use weak $L^2$ convergence of $\nabla h_j/\delta_j$. Hence
\[
 \liminf_j B_j(h_j/\delta_j)\ge D_\lambda(\psi,\phi)-\tfrac12 D_\lambda(\psi,\psi).
\]
Approximate $\phi$ in $\HH$ by such $\psi$, using the cutoff in Section~\ref{sec:transform} and the continuous embedding of $W^{1,n}_0(B)$ in $\HH$. This proves \eqref{eq:two}.

Combining \eqref{eq:delta}, \eqref{eq:two} and the assumption on the quotient gives
\[
 \tfrac12 D_\lambda(\phi,\phi)\le1\le
 \tfrac{\Lambda_\lambda}2\int_B g_\lambda'(v_\lambda)\phi^2\dd x .
\]
Thus $\phi\ne0$ and $Q_\lambda(\phi,\phi)\le0$, contradicting Proposition~\ref{prop:unifq}.
\end{proof}

\begin{proof}[Proof of \eqref{eq:global} for $\beta=0$]
For each $u\in\A$ choose the sign so that $L_{\lambda,0}(u)\ge0$. For $h=c_nu-v_\lambda$ the equation for $v_\lambda$ gives
\begin{align}
 -\Lambda_\lambda\ell_\lambda(h)&=c_n^n\D_{\lambda,0}(u),\notag\\
 \frac{|B|}q(\Max_\lambda-\F_{\lambda,0}(u))
 &=\frac{c_n^n}{\Lambda_\lambda}\D_{\lambda,0}(u)-P_{\lambda,v_\lambda}(h).
 \label{eq:fullID}
\end{align}
Since $P_{\lambda,v_\lambda}\ge0$ by convexity and $\Lambda_\lambda$ is bounded away from zero, the upper bound follows.
When $\D_{\lambda,0}=0$, \eqref{eq:idD} gives $u=\pm U_\lambda$.

If no uniform lower bound existed, there would be $\lambda_j\to\lambda\in[0,1]$ and $u_j\in\A$ with $\D_{\lambda_j,0}(u_j)>0$ and
$(\Max_{\lambda_j}-\F_{\lambda_j,0}(u_j))/\D_{\lambda_j,0}(u_j)\to0$.
In particular the deficits tend to zero.
By Proposition~\ref{prop:compact} a subsequence converges strongly in $W^{1,n}_0(B)$ to one of $\pm U_\lambda$.
Since $U_{\lambda_j}\to U_\lambda$ in $C^1(\overline B)$ by Section~\ref{sec:normalize}, the sign condition $L_{\lambda_j,0}(u_j)\ge0$ selects $U_\lambda$.

Apply Lemma~\ref{lem:local} with $w_j=v_{\lambda_j}$ and $h_j=c_nu_j-w_j$. Then $\delta_j^2=c_n^n\D_{\lambda_j,0}(u_j)$, and \eqref{eq:fullID} implies that the quotient in \eqref{eq:local} tends to one. This contradiction gives the lower bound.
\end{proof}

\subsection{The singular weight and the optimal upper bound}
Let $T_\kappa$ be the transformation of Section~\ref{sec:transform}. We have $T_\kappa U_{\lambda,\beta}=U_\lambda$ and $\|\nabla U_{\lambda,\beta}\|_n^n=1$ by radial invariance of the energy.
Apply the energy identity in \eqref{eq:transformb} to $U_{\lambda,\beta}+t u$ and differentiate at $t=0$.
The angular gradient of $U_{\lambda,\beta}$ vanishes, so that
\begin{equation}\label{eq:invariant}
 L_{\lambda,0}(T_\kappa u)=L_{\lambda,\beta}(u),\qquad \D_{\lambda,0}(T_\kappa u)=\D_{\lambda,\beta}(u).
\end{equation}
Applying the first comparison of \eqref{eq:global} to $T_\kappa u$ gives the same comparison for $u$ with unchanged constants.
Use \eqref{eq:idD} for the second one.

\begin{proof}[Completion of the proof of Theorem~\ref{th:unique}]
Let $v=c_n U_{\lambda,\beta}$ and use the norm $\|\cdot\|_v$ defined before Theorem~\ref{th:unique}. At $\beta=0$ the space is $\HH$ by \eqref{eq:weights} and the cutoff in Section~\ref{sec:transform}.
For the potential we have
\[
 \frac{\kappa}{q}\int_B |x|^{-n\beta} E_\lambda(\kappa|v|^q)\dd x
           =\int_B G_\lambda(T_\kappa v)\dd x .
\]
For $\phi\in C^\infty_c(B\setminus\{0\})$ put $\mathcal A_v(\phi)=\int_B |\nabla v|^{n-2}r^{-2}|\nabla_{\cS}\phi|^2\dd x$.
Differentiating the energy identity twice gives
\begin{align*}
 Q_{\lambda,\beta}(\phi,\phi)&= Q_\lambda(T_\kappa\phi,T_\kappa\phi)+(1-\kappa^2)\mathcal A_v(\phi),\\
 \|\phi\|_v^2&=\int_B a_\lambda^{n-2}|\nabla(T_\kappa\phi)|^2\dd x+(1-\kappa^2)\mathcal A_v(\phi).
\end{align*}
For the second identity one can also use $a_\lambda(r^\kappa)=\kappa^{-1/n}r^{1-\kappa}|v'(r)|$.
Since $\mathcal A_v(\phi)\le\|\phi\|_v^2$, we have
\[
 \kappa^2\|\phi\|_v^2\le
 \int_B a_\lambda^{n-2}|\nabla(T_\kappa\phi)|^2\dd x\le\|\phi\|_v^2 .
\]
On $C_c^\infty(B\setminus\{0\})$ the inverse is $T_{1/\kappa}$. Thus for each fixed $\kappa>0$ the map is an isomorphism between the completions, and both identities extend by continuity. The functional $L_{\lambda,\beta}$ is continuous by the Cauchy--Schwarz inequality and unit energy.
By \eqref{eq:invariant}, $L_{\lambda,\beta}(\phi)=0$ implies $\ell_\lambda(T_\kappa\phi)=0$.
Keeping the angular term in both identities, we obtain from Proposition~\ref{prop:unifq}
\[
 Q_{\lambda,\beta}(\phi,\phi)\ge\min(1,b_n)\|\phi\|_v^2 .
\]
This proves the last assertion of Theorem~\ref{th:unique}.
\end{proof}

\begin{cor}\label{cor:sharp}
For $0\le\lambda\le1$ and $0\le\beta<1$,
\begin{equation}\label{eq:bestupper}
 \sup_{\substack{u\in\A\\\D_{\lambda,\beta}(u)>0}}
 \frac{\Max_\lambda-\F_{\lambda,\beta}(u)}{\D_{\lambda,\beta}(u)}
 =\frac{q n^n}{\Lambda_\lambda}
 =q\frac{\dd}{\dd\lambda}(1+\lambda\Max_\lambda),
\end{equation}
where the derivatives at the endpoints are one-sided. The supremum is unchanged if one restricts to radial functions with $\|\nabla u\|_n=1$. It is not attained in either class.
\end{cor}

\begin{proof}[Proof of Corollary~\ref{cor:sharp} and completion of the proof of Theorem~\ref{th:full}]
Fix $\lambda,\beta$. By \eqref{eq:fullID}, \eqref{eq:transformb} and \eqref{eq:invariant} the quotient is at most $q c_n^n/(|B|\Lambda_\lambda)=q n^n/\Lambda_\lambda$. The inequality is strict whenever $\D_{\lambda,\beta}(u)>0$, since $G_\lambda$ is strictly convex and $T_\kappa u$ differs from both $U_\lambda$ and $-U_\lambda$. The last equality in \eqref{eq:bestupper} follows from \eqref{eq:derlambda}.

To prove sharpness of both the upper bound and the power in Theorem~\ref{th:full}, choose a nonzero radial $\psi\in C_c^\infty(B)$ and extend it by zero. Put
\[
 f_t(x)=t\psi(x/t^2),\qquad
 u_t=\frac{U_\lambda+f_t}{\|\nabla(U_\lambda+f_t)\|_n}\qquad(0<t<1).
\]
We have $\|\nabla f_t\|_n=t\|\nabla\psi\|_n$ and $\|\nabla f_t\|_1=t^{2n-1}\|\nabla\psi\|_1$.
Since $\nabla U_\lambda$ is bounded, $L_{\lambda,0}(f_t)=O(t^{2n-1})$. The inequality
$\big||A+H|^n-|A|^n\big|\le C_n(|A|^{n-1}|H|+|H|^n)$ gives $\|\nabla(U_\lambda+f_t)\|_n=1+O(t^n)$.
Consequently, as $t\downarrow0$,
\[
 \min_{\sigma=\pm1}\|\nabla(u_t-\sigma U_\lambda)\|_n
 \sim t\|\nabla\psi\|_n,\qquad
 \D_{\lambda,0}(u_t)=1-\frac{1+O(t^{2n-1})}{1+O(t^n)}=O(t^n).
\]
By \eqref{eq:breg} and \eqref{eq:idD} we also have $\D_{\lambda,0}(u_t)\ge c t^n$ for small $t$, with $c>0$ depending on $n,\psi$.
Also $\|\nabla f_t\|_2^2=t^{2n-2}\|\nabla\psi\|_2^2$. Since $\nabla U_\lambda$ is bounded and the normalizing factor is $1+O(t^n)$, the weighted quadratic term in \eqref{eq:global} for $u_t-U_\lambda$ is $O(t^{2n-2}+t^{2n})=o(t^n)$.
Put $h_t=c_n u_t-v_\lambda$. Then $|h_t|\le C(t^n v_\lambda+t\mathbf1_{\{|x|<t^2\}})$, so \eqref{eq:ratio} gives
\[
 P_{\lambda,v_\lambda}(h_t)
 \le C\int_B v_\lambda^{q-2} h_t^2\dd x
 \le C'\left(t^{2n}\|v_\lambda\|_q^q+t^{2+2n}\right)=o(t^n).
\]
Here $v_\lambda$ is bounded away from zero on $|x|\le1/2$.
By \eqref{eq:fullID} the quotient at $u_t$ tends to $qn^n/\Lambda_\lambda$.
The deficit is $O(t^n)$, which rules out every smaller positive power in the lower bound in Theorem~\ref{th:full}.
Applying $T_{1/\kappa}$ preserves the deficit, the denominator in \eqref{eq:bestupper} and both radial gradient distances.
\end{proof}

\section{The concentrating branch and the constrained index}\label{sec:super}
Recall that $\mathcal T_t$ is the sphere $\|\nabla v\|_n^n=c_n^nt$ and $\mathcal J(v)=|B|^{-1}\int_B e^{|v|^q}\dd x$. For each $t>0$ the nonnegative critical points of $\mathcal J$ on $\mathcal T_t$ are precisely the functions $Y_s$ with $\E(s)=t$.
Indeed the variation at a fixed function and the symmetry argument of Section~\ref{sec:shoot} hold for every positive energy.
For $t=\lambda^m>1$ take $w_a(\tau)=a^{-1/n}\min\{\tau,a\}$ in \eqref{eq:rad}. It has unit energy and
$\int_a^\infty e^{\lambda w_a^q-\tau}\dd\tau=e^{(\lambda-1)a}$, proving unboundedness.

We now prove the large-height estimates used in Section~\ref{sec:roots}. Strict decrease of the energy gives uniqueness of the concentrating solution at each energy just above one. The number of zeros of the linearized solution determines its index.

\subsection{Energy and coefficient at large central values}
Recall $A_n=e^{-H_m}\Gamma(q+1)$. Write $\eps=s^{-q}$ and $b=\OO(\eps^\gamma)$ if
$|b|+\eps|\dd b/\dd\eps|\le C_n\eps^\gamma$ for all sufficiently small $\eps>0$.

\begin{prop}\label{prop:far}
As $s\to\infty$,
\begin{align}
 \E(s)&=1+A_n\eps^q+\OO(\eps^{q+1/m}),\label{eq:ecr}\\
 M(s)&=1+e^{H_m}+q\Gamma(q+1)\eps^{1/m}+\OO(\eps^{2/m}),\label{eq:mcr}\\
 \Xi(s)&=n^n\eps\left(e^{-H_m}+\OO(\eps^{1/m})\right).\label{eq:xi}
\end{align}
In particular,
\[
 s\E'(s)=-q^2A_n\eps^q+O_n(\eps^{q+1/m}).
\]
For all sufficiently large $s$ we have $\E'<0$, $M'<0$ and $\Xi'<0$. At these heights $Z=\partial_s V_s$ has exactly one zero in $(0,R)$ and $Z(R)<0$.
\end{prop}

The distinction between the powers $1/m$ and $m$ in front of the exponential can be seen already in the first correction to the energy. We carry out the expansion for both powers. The second occurs in \cite[Open problem 4, Eq.~(67)]{MM}.

\begin{cor}\label{cor:MM}
Let $n\ge3$ and let $v_j\in W^{1,n}_0(B)$ be nonzero nonnegative weak solutions of
$-\Delta_n v_j=\mu_j v_j^{n-1}e^{v_j^q}$ with $\mu_j>0$.
Then each $v_j$ is radial with a finite central value $s_j=v_j(0)=\|v_j\|_\infty$. If $s_j\to\infty$, then
\[
 c_n^{-n}\|\nabla v_j\|_n^n=1-(n-1)(n-2)s_j^{-q}+O_n(s_j^{-2q}).
\]
\end{cor}

It is useful to see how much of the energy expansion follows from the first-zero estimates of Adimurthi, Karthik and Giacomoni \cite[Theorems 2.2 and 2.3, pp.~7747--7748]{AKG}.
For this comparison write $g(v)=v^d e^{v^q}$ with $d=1/m$ or $d=m$ and use $V_s,R,\Xi,Y_s,\E$ for the corresponding radial family.
Put $\tau_b=n\log(n/R)=n\log n-\log\Xi$ and $a(s)=|Y_s'(1)|/n$.
In the variable $\rho=n e^{-\tau/n}$, $a(s)$ is the derivative at the first zero.
For $\mathfrak g(v)=\log g(v)$, (1.4) of \cite{AKG} holds with $\alpha=\min(1,d)$ and $\beta=d$. Also (H1) follows by differentiating $d\log v$, and
$\mathfrak g-(m/n)s\mathfrak g'=d\log s-d/q$ gives (H2).
Since $\mathfrak g'-ms\mathfrak g''=nd/s$, the expression in (H3) tends to zero.
Consider the following bounds, obtained by substituting $\mathfrak g$ in the statements of (2.10), (2.11) and (2.14) of \cite{AKG}. As $s\to\infty$,
\[
 a(s)^n=s^{-q}(1+O(s^{-1/m})),\qquad
 \tau_b=(d+1)\log s+H_n-d/q+o(1),\qquad
 \tau_b'=d/s+O(s^{-1}(\log s)^4).
\]
Here $m\log((m/n)\mathfrak g')=\log s+o(1)$ and $ms\mathfrak g''/\mathfrak g'\to1$.
We use the remainder in (2.10) for this comparison. Section~\ref{sec:centre} and the estimates that follow it give all three bounds independently. For $d=1/m$ we shall compare the first correction to the slope with the remainder in \cite[Eq.~(3.48)]{AKG}.

These estimates imply $\E(s)\to1$ for both powers. Indeed, $r|Y_s'(r)|$ increases, so that changing variables from $r$ to $Y_s(r)$ gives $\E\le s a(s)^m$.
If $\E\le1-\eta$ along a sequence tending to infinity for some $0<\eta<1$, Proposition~\ref{prop:compact} bounds $g(Y_s)$ in $L^p(B)$ for some $p>1$. The radial equation then gives $|Y_s'(r)|^m\le C\Xi r^{1-n/p}$. Integration contradicts $Y_s(0)=s$ since $\Xi\to0$ and $(1-n/p)/m>-1$.

For $F(v)=\int_0^v g(w)\dd w$ put $D(s)=q|B|^{-1}\int_B F(Y_s)\dd x$.
Integration of $((r|Y_s'|)^n)'=-q\Xi r^n(F(Y_s))'$ in $r$ and differentiation of the energy in $s$ give
\[
 a^n=\Xi D/n^n,\qquad \E'=m\Xi D'/n^n=m\big((a^n)'+a^n\tau_b'\big).
\]
Consequently
\[
 \E(s)-1=m a(s)^n-m\int_s^\infty a(\xi)^n\tau_b'(\xi)\dd\xi
 =\frac{m(1-md)}n s^{-q}+o(s^{-q}).
\]
In fact the error in replacing $a(\xi)^n$ by $\xi^{-q}$ in the integral is $O(s^{-q-1/m}(\log s)^4)$. Writing $b(\xi)=\tau_b(\xi)-(d+1)\log\xi$, we have $b(\xi)\to H_n-d/q$. Integration by parts gives
\[
 \int_s^\infty \xi^{-q} b'(\xi)\dd\xi
 =-s^{-q}b(s)+q\int_s^\infty\xi^{-q-1}b(\xi)\dd\xi=o(s^{-q}).
\]

Thus for $d=m$ the first-zero estimates already yield the coefficient in Corollary~\ref{cor:MM} with a weaker remainder.
For $d=1/m$ this term vanishes. In this case \eqref{eq:xi} also gives $\tau_b'=(q+O(\eps^{1/m}))/s$, whose sign is left open by the error bound in (2.14) of \cite{AKG}.
The next two subsections give a direct proof of both expansions. We estimate the derivatives in each of the two regions before matching them.

\subsection{The expansion near the centre}\label{sec:centre}
In the proofs of Proposition~\ref{prop:far} and Corollary~\ref{cor:MM} we replace $g(v)$ in \eqref{eq:radial} by $v^d e^{v^q}$, where $d=1/m$ or $d=m$. We suppress the dependence on $d$ in $V_s,R,\Xi,\E$.

For $d=m$ we justify this parametrization for weak solutions. In fact, for any of the solutions $v$ in Corollary~\ref{cor:MM}, $f(v)=\mu v^m e^{v^q}$ belongs to every finite $L^p(B)$ by Section~\ref{sec:transform}. The proof in Section~\ref{sec:sym} with $\kappa=1$ uses only that $f$ is continuous, $f(0)=0$, $f(t)>0$ for $t>0$ and $f(v)$ has this integrability. It gives radial symmetry and monotonicity.
For $w(\tau)=v(e^{-\tau/n})$ the flux $|w'|^{n-2}w'$ decreases to zero since $w'\in L^n(0,\infty)$. Thus $w'\ge0$ and H\"older's inequality on the tail gives $w=o(\tau^{1/q})$. Since $-(|w'|^{n-2}w')'=(\mu/n^n)w^m e^{w^q-\tau}=O(e^{-\tau/2})$, integration gives $w'=O(e^{-\tau/(2m)})$, so $s=w(\infty)=\|v\|_\infty$ is finite and gives the continuous extension to the centre. The argument in Section~\ref{sec:initial} gives uniqueness and differentiability in the parameter.
Scaling the radial equation thus gives $v=V_s(R\,\cdot)$ with $\mu=R^n$.

Write
\[
 \eps=s^{-q},\qquad h_d=H_n-d/q=H_m+(1-md)/n.
\]
The constants in the $\OO$ estimates can be chosen uniformly for both values of $d$. We use $\Gamma(a)=\int_0^\infty t^{a-1}e^{-t}\dd t$ for $a>0$.
The term of order $\eps$ in the energy from the central region is proportional to $1-md$. When $d=1/m$ it vanishes. We then need the contribution from the region where $v$ is small.

Use $v=V_s(\rho)$ as independent variable and set
\[
 y=\rho(-V_s'),\quad u=v/s,\quad T=s^q=1/\eps,\quad
 P=s^{1/m}y/n,\qquad f=\frac{\rho^n v^d e^{v^q}}{n y^m}.
\]
The integrated equation gives $0<f<1$ in the interior and $f\to1$ as $\rho\downarrow0$.
Since $y_v=-q f$ and $\rho_v=-\rho/y$, we have
\begin{equation}\label{eq:odeP}
 \begin{gathered}
 P_u=-Tf/m,\qquad \E=\int_0^1 P^m\dd u,\\
 \farB=P^m f u^{-d}=\frac{s^{1+d}}{n^n}\rho^n e^{v^q},\qquad
 (\log\farB)_u=T(q u^{1/m}-1/P).
 \end{gathered}
\end{equation}
We define $\farB$ at $u=0$ by continuity using the expression involving $\rho^n$.
Fix $b=1/2$. In $b\le u\le1$ use the coordinate and endpoint
\[
 x=\frac{1-u}{m\eps},\qquad X=\frac{1-b}{m\eps}.
\]
Regard $P,f,\farB$ as functions of $x$ and write $P_c=P(X)$, $\farB_c=\farB(X)$.
We split the energy into the two terms
\[
 \E=\left[P_c^m+\int_b^1(P^m-P_c^m)\dd u\right]+\int_0^b(P^m-P_c^m)\dd u .
\]
We estimate the bracket first. In the $x$ variable $P_x=f$. Let
\[
 l(x)=u^{1/m}+\frac{d\eps}{qu},\qquad
 \bar l(x)=P(x)^{-n}\int_0^x l(t)\dd(P(t)^n).
\]
By \eqref{eq:odeP},
\begin{equation}\label{eq:farf}
 f=1-P\bar l,\qquad
 (\log f)_x=m\bar l-nl,\qquad
 \bar l=l-\int_0^x l'(t)\left(\frac{P(t)}{P(x)}\right)^n\dd t .
\end{equation}
Indeed $\log f=\log\farB+d\log u-m\log P$ yields $(\log f)_x=m(1-f)/P-nl$.
Differentiate $P^m f$ in $x$ and integrate to obtain the first formula. The last follows by integration by parts.
At zero we use continuous extensions.

\begin{lemma}\label{lem:central}
There exist $c,C>0$ such that for all sufficiently small $\eps>0$ and $0\le x\le X$,
\[
 e^{-Cx}\le f(x)\le e^{-cx},\qquad
 |\partial_\eps\log f(x)|\le C(x+x^2),\qquad
 |\partial_\eps P(x)|\le C P(x).
\]
The partial derivatives are taken at fixed $x$. At the moving endpoint we have
\begin{align}
 P_c&=1+h_d\eps+\OO(\eps^2),\label{eq:Pc}\\
 P_c^m+\int_b^1(P^m-P_c^m)\dd u
 &=1+\frac{m(1-md)}n\eps+\OO(\eps^2).\label{eq:inneren}
\end{align}
\end{lemma}
\begin{proof}
The binomial expansion gives $(1+1/m)^m>2$ for $m\ge2$, i.e. $n b^{1/m}>m$.
Since $b^{1/m}\le l,\bar l\le1+C\eps$, \eqref{eq:farf} gives
$-C\le(\log f)_x\le m(1+C\eps)-n b^{1/m}<-c$.
Since $P_x=f$ and $P(0)=0$, $P(x)\simeq\min\{x,1\}$ uniformly for $0\le x\le X$ and all sufficiently small $\eps>0$.

For a fixed small $\eps>0$ put $D=\sup_{0<x\le X}|\partial_\eps\log P(x)|$.
This is finite. At a positive central value the expansion of \eqref{eq:radial} is smooth in $\rho^q$ and the parameter, and $P=x+O_\eps(x^2)$ with a differentiable expansion.
Indeed $V_s$ as a function of $\rho^q$ has nonzero derivative at zero. Inverting this function expresses $\rho^q$ and then $y$ smoothly in $(s,x)$.
As $u=1-m\eps x\ge b$,
\[
 |\partial_\eps l|\le C(1+x),\quad |l'|\le C\eps,\quad
 |\partial_\eps l'|\le C .
\]
Differentiate the last equality of \eqref{eq:farf} and use $P(t)\le P(x)$ for $t\le x$. Then
\[
 |\partial_\eps\bar l(x)|\le C(1+x)+C\eps xD,\qquad
 |\partial_\eps\log f(x)|\le C(x+x^2)(1+\eps D),
\]
where the second bound uses $f(0)=1$.
Now $P=\int_0^x f$ yields
\[
 |\partial_\eps\log P(x)|
 \le C(1+\eps D)\,\frac{\int_0^x(t+t^2)e^{-ct}\dd t}{P(x)}
 \le C'(1+\eps D).
\]
Taking the supremum and absorbing $C'\eps D$ gives the asserted estimates.
In particular $P_c'=O(1)$ since $X'f(X)$ is smaller than every positive power of $\eps$.
All derivatives at moving endpoints below include the derivative of the endpoint.

As $l=1+O(\eps(1+x))$, \eqref{eq:farf} gives $\log f=-x+O(\eps(x+x^2))$.
The mean value theorem and the two exponential upper bounds give
\[
 |f-e^{-x}|\le C\eps(x+x^2)e^{-cx},\qquad
 |P-(1-e^{-x})|\le C\eps .
\]
For $j=m,n$ put $L_j=\int_0^X x\dd(P^j)$. We obtain
\begin{equation}\label{eq:moments}
 L_j=H_j+\OO(\eps),\qquad P_c=1+\OO(\eps).
\end{equation}
In fact for $P_\infty(x)=1-e^{-x}$ the limiting moment is $\int_0^\infty(1-P_\infty^j)\dd x=H_j$ as in Section~\ref{sec:averages}.
The derivative of the density $jxP^{j-1}f$ is bounded by $C(1+x)^3e^{-cx}$ and the endpoint term is exponentially small, so the derivative of the moment is bounded.
Replacing $x$ by any fixed nonnegative integral power of $x$ also gives a bounded integral with bounded derivative.

Taylor's formula on $[0,X]$ gives
\[
 l=1+\eps(d/q-x)+R_l,\qquad
 |R_l|+\eps|\partial_\eps R_l|\le C\eps^2(x+x^2).
\]
Inserting this in $\bar l(X)$ and using \eqref{eq:moments} yields
$\bar l(X)=1+(d/q-H_n)\eps+\OO(\eps^2)$.
To differentiate the integral of $R_l$ against $\dd(P^n)$ use the moment bounds just proved and the exponential bound on $f(X)$.
Now $P_c=(1-f(X))/\bar l(X)$ gives \eqref{eq:Pc}.
Finally the left hand side of \eqref{eq:inneren} equals $P_c^m-m\eps L_m$ by integration by parts, and $m(h_d-H_m)=m(1-md)/n$.
\end{proof}

\subsection{Matching at a fixed fraction of the central value}
Recall that $u=v/s$, $\eps=s^{-q}$ and $b=1/2$. For $0\le u\le b$ write
\[
 z=u/\eps=s^{1/m}v,\quad L=b/\eps,\qquad p(z)=P(\eps z),\qquad B_0(z)=\farB(\eps z).
\]
On the right $P,\farB$ are evaluated in the variable $u$, so $p(L)=P_c$ and $B_0(L)=\farB_c$.
Integrating \eqref{eq:odeP} gives
\begin{align}
 p(z)^n-P_c^n&=q\eps^d\int_z^L t^d B_0(t)\dd t=:U(z),\label{eq:diffp}\\
 \log B_0(z)&=b_\eps+\eps^{1/m}z^q-z/P_c
       +\int_z^L\left(\frac1{p(t)}-\frac1{P_c}\right)\dd t,\label{eq:logb}\\
 b_\eps&=\log\farB_c-\frac{b^q-b}{\eps}
                      +\frac b\eps\left(\frac1{P_c}-1\right).\label{eq:constant}
\end{align}
The upper limits in \eqref{eq:diffp} and \eqref{eq:logb} correspond to the same value $v=bs$.
We first estimate $b_\eps$ in \eqref{eq:constant} and its derivative. We shall then use the sign of $U$ to control the last term of \eqref{eq:logb}.

\begin{lemma}\label{lem:match}
We have $b_\eps=-h_d+\OO(\eps)$.
\end{lemma}
\begin{proof}
In the central variable $x$ let
\[
 D(x)=\log\farB(x)-\frac{u^q-u}{\eps}.
\]
Then $D_x=m(1/P-1)$ by \eqref{eq:odeP}. Integrating on $[1,X]$ and using $mX=(1-b)/\eps$ gives
\begin{equation}\label{eq:match}
 b_\eps=D(1)+m\int_1^X(1/P-1/P_c)\dd x
                 +(\eps^{-1}-m)(1/P_c-1).
\end{equation}
At $x=1$ the quotient $((1-m\eps)^q-(1-m\eps))/\eps$ extends analytically to $\eps=0$ with value $-1$. Lemma~\ref{lem:central} gives $P(1)=1-e^{-1}+\OO(\eps)$ and $\log f(1)=-1+\OO(\eps)$. Thus $\log\farB=m\log P+\log f-d\log u$ gives $D(1)=m\log P_\infty(1)+\OO(\eps)$, where $P_\infty(x)=1-e^{-x}$.
For $1\le x\le X$ write $P_c-P(x)=\int_x^X f(t)\dd t$. Then
\[
 |P_c-P(x)|+|\partial_\eps(P_c-P(x))|
 \le C(1+x)^2 e^{-c'x}
\]
for some $c'>0$. The term $|X'|f(X)$ from the moving endpoint satisfies this bound as well.
Since $P,P_c$ are bounded below by a positive constant, the same estimate holds for $1/P-1/P_c$.
This difference vanishes at the upper limit, so the integral in \eqref{eq:match} and its derivative are bounded.
By dominated convergence its limit is
$\int_1^\infty(P_\infty^{-1}-1)\dd x=-\log P_\infty(1)$.
Thus the sum of the first two terms is $\OO(\eps)$.
Use \eqref{eq:Pc} in the last term to conclude.
\end{proof}

\begin{lemma}\label{lem:outer}
There are $c,C>0$ such that for $0\le z\le L$,
\begin{align}
 0<B_0(z)&\le C e^{-cz},\qquad
 |B_0(z)-e^{-h_d-z}|+\eps|\partial_\eps B_0(z)|
 \le C\eps^{1/m}e^{-cz},\label{eq:boundsB}\\
 |U(z)|+\eps|\partial_\eps U(z)|&\le C\eps^d e^{-cz}.
 \label{eq:boundsU}
\end{align}
Here the partial derivatives are taken at fixed $z$. We also have
\begin{equation}\label{eq:blogder}
 \eps\left|\partial_\eps\left(\log B_0(z)-\eps^{1/m}z^q\right)\right|
 \le C(\eps^{1/m}+\eps z).
\end{equation}
\end{lemma}
\begin{proof}
We first estimate the two integrals in \eqref{eq:diffp} and \eqref{eq:logb} at fixed $\eps$. We then estimate their derivatives at fixed $z$, keeping the contribution of the moving upper limit $L=b/\eps$. We may decrease the exponential decay rate in successive estimates.
Since $U\ge0$, the integral in \eqref{eq:logb} is nonpositive.
Also $1/P_c-b^{1/m}$ is bounded below by a positive constant.
The bound $\eps^{1/m}z^q\le b^{1/m}z$ gives $B_0\le Ce^{-cz}$.
By \eqref{eq:diffp}, $0\le U\le C\eps^d e^{-cz}$, and hence $0\le P_c^{-1}-p^{-1}\le C\eps^d e^{-cz}$.
It follows that
\[
 |\log B_0(z)+h_d+z|\le C\big(\eps(1+z)+\eps^{1/m}z^q+\eps^d e^{-cz}\big).
\]
Exponentiation and the mean value theorem, with the exponential bounds on both functions, give the estimate for the difference in \eqref{eq:boundsB}.

Write a dot for $\eps\partial_\eps$ and let $D_*=\|\dot U\|_{L^1(0,L)}$.
For each fixed $\eps>0$ this is finite by continuous differentiability up to $z=0$ in the inverse equation and \eqref{eq:odeP}.
Since $p^{-1}-P_c^{-1}=(P_c^n+U)^{-1/n}-P_c^{-1}$, we have $|\eps\partial_\eps(p^{-1}-P_c^{-1})|\le C(|\dot U|+\eps U)$ by \eqref{eq:Pc}.
The moving endpoint contributes zero to the derivative of the last integral in \eqref{eq:logb}.
By Lemma~\ref{lem:match},
\begin{align*}
 \left|\frac{\dot B_0}{B_0}-\frac{\eps^{1/m}z^q}{m}\right|
 &\le C\big(\eps(1+z)+D_*\big),\\
 |\dot B_0(z)|&\le C e^{-cz}(\eps^{1/m}+D_*).
\end{align*}
Differentiating \eqref{eq:diffp} gives the endpoint term $-q\eps^d L^{d+1}B_0(L)$, bounded in absolute value by $C\eps^d e^{-c'z}$ on the entire interval.
Thus
\[
 |\dot U(z)|\le C\eps^d e^{-c'z}(1+D_*),\qquad D_*\le C'\eps^d(1+D_*).
\]
For small $\eps$ the last inequality gives $D_*\le 2C'\eps^d$. Substitution proves the derivative bounds in \eqref{eq:boundsU}, \eqref{eq:boundsB} and \eqref{eq:blogder}, since $d\ge1/m$.
\end{proof}

We can now recover the first-zero estimates and the energy correction from the same expansion. At the first zero $v=z=0$ and $\rho=R$.
For $d=1/m$ and $d=m$ we have $a=s^{-1/m}p(0)$ and $\Xi=n^n s^{-1-d}B_0(0)$ by \eqref{eq:odeP}. At this fixed endpoint, \eqref{eq:Pc}, \eqref{eq:diffp}, \eqref{eq:boundsB} and \eqref{eq:boundsU} give
\[
 p(0)^n=P_c^n+U(0)=1+\OO(\eps^{1/m}),\qquad
 B_0(0)=e^{-h_d}+\OO(\eps^{1/m}).
\]
Since $B_0(0)$ stays bounded away from zero, taking its logarithm preserves the error estimate, including the bound on the derivative. Hence, as $s\to\infty$,
\[
 a^n=\eps\big(1+\OO(\eps^{1/m})\big),\qquad
 \tau_b=(1+d)\log s-\log B_0(0)=(1+d)\log s+h_d+\OO(\eps^{1/m}).
\]
Using $s\,\dd\eps/\dd s=-q\eps$ we obtain
$s\tau_b'=1+d+q\eps\,\partial_\eps\log B_0(0)=1+d+O(\eps^{1/m})$.
For $d=1/m$ we have $h_d=H_m$ and $s^{-1-d}=\eps$, proving \eqref{eq:xi}.

In this case we can identify the first correction to the slope. Indeed, at $z=0$, \eqref{eq:diffp} and \eqref{eq:boundsB} give
\[
 U(0)=q e^{-H_m}\Gamma(q)\eps^{1/m}+\OO(\eps^{2/m}).
\]
The endpoint term is exponentially small by Lemma~\ref{lem:outer}, and $q\Gamma(q)=\Gamma(q+1)$. Since $P_c^n=1+\OO(\eps)$ and $m\ge2$, taking the $n$th root gives
\[
 s^{1/m}a(s)=1+\frac{A_n}{n}\eps^{1/m}+\OO(\eps^{2/m}).
\]
This term distinguishes (2.10) from (3.48) in \cite{AKG}. Recall that $\mathfrak g(s)=s^q+(1/m)\log s$ and put $D=\mathfrak g-(m/n)s\mathfrak g'$. After multiplication by $s^{1/m}$ the two explicit terms of (3.48) have sum $1+O(s^{-q})$. The two errors there have orders
\[
 O\big((\log s)^2s^{-1-2/m}\big),\qquad
 O\big(s^{1/m}e^{-D}/(\mathfrak g')^m\big)=O(s^{-1}).
\]
Both are $o(\eps^{1/m})$ since $q/m<1$. Thus (3.48) misses the positive term just obtained. To see the loss in passing from the $m$th powers to the slopes on p.~7766 of \cite{AKG}, write $y(\tau)=V_s(n e^{-\tau/n})$ and $\tau_0=(n+3)\log\mathfrak g'(s)$. Then $\tau_0-\tau_b=(3/m)\log s+O(1)>0$ for large $s$. On this interval $0\le y\le a(s)(\tau_0-\tau_b)=o(1)$, and
\[
 0\le a(s)^m-y'(\tau_0)^m=\int_{\tau_b}^{\tau_0}g(y)e^{-\tau}\dd\tau
 \le C e^{-\tau_b}=o(a(s)^m).
\]
Thus $y'(\tau_0)\sim a(s)\sim s^{-1/m}$ as $s\to\infty$. To estimate $a(s)-y'(\tau_0)$ one must divide the difference of powers by
$\sum_{i=0}^{m-1} a(s)^i y'(\tau_0)^{m-1-i}\sim m s^{-(m-1)/m}$ in the same limit.
Since $e^{-\tau_b}=O(e^{-D}/(\mathfrak g')^m)$, this gives the order $O(e^{-D}/\mathfrak g')$ allowed in (2.10).

The integral itself recovers the missing term. Put $\ell_s=\tau_0-\tau_b$. For fixed $t\ge0$ the two slope bounds give $s^{1/m}y(\tau_b+t)\to t$.
On $[0,\ell_s]$ this rescaled function is bounded by $2t$ for large $s$, and $y=o(1)$ uniformly there. Since $\ell_s\to\infty$, dominated convergence with majorant $C t^{1/m}e^{-t}$ gives
\[
 e^{\tau_b}s^{1/m^2}\big(a(s)^m-y'(\tau_0)^m\big)\longrightarrow\Gamma(q).
\]
Using the same divisor and $e^{-\tau_b}\sim e^{-H_m}\eps$, we obtain
\[
 s^{1/m}\big(a(s)-y'(\tau_0)\big)
 \sim \frac{e^{-H_m}\Gamma(q)}{m}\eps^{1/m}
 =\frac{A_n}{n}\eps^{1/m}\qquad(s\to\infty).
\]

The part of the energy still to be added to \eqref{eq:inneren} is
\begin{equation}\label{eq:edge}
 \int_0^b(P^m-P_c^m)\dd u
 =\eps\int_0^L (p^m-P_c^m)\dd z
 =\eps^{1+d}\int_0^L z^{d+1}\frac{B_0(z)}{p(z)}\dd z.
\end{equation}
The last equality uses $(p^m)'=-\eps^d z^d B_0/p$.
By \eqref{eq:Pc} and \eqref{eq:boundsU},
$|p-1|+\eps|\partial_\eps p|\le C(\eps+\eps^d e^{-cz})$.
Consequently the last integral in \eqref{eq:edge} equals
\[
 e^{-h_d}\int_0^\infty z^{d+1}e^{-z}\dd z+\OO(\eps^{1/m})
   =e^{-h_d}\Gamma(d+2)+\OO(\eps^{1/m}).
\]
In its derivative multiplied by $\eps$, the endpoint term $-L^{d+2} B_0(L)/p(L)$ is exponentially small.
Adding \eqref{eq:inneren} yields
\[
 \E=1+\frac{m(1-md)}n\eps+\OO(\eps^2)
      +\eps^{1+d}\left(e^{-h_d}\Gamma(d+2)+\OO(\eps^{1/m})\right).
\]
For $d=m$, $m(1-m^2)/n=-m(m-1)$ and the last term is $\OO(\eps^{1+m})$. This proves Corollary~\ref{cor:MM}. In fact $s\partial_s=-q\eps\partial_\eps$ and the derivative bound in the definition of $\OO$ give, for this power,
\[
 s\E'(s)=q m(m-1)\eps+O_n(\eps^2)>0
 \quad\text{for all sufficiently large }s.
\]

From now on take $d=1/m$. Then $e^{-h_d}\Gamma(d+2)=A_n$ and $2\ge q+1/m$, which gives \eqref{eq:ecr}.
By \eqref{eq:EM}, $M-1=p(0)^n/B_0(0)\to e^{H_m}$.
Equations \eqref{eq:xi}, \eqref{eq:ecr} and \eqref{eq:EM} give
\[
 \frac{\dd M}{\dd\eps}
 =\frac1{m\eps B_0(0)}\frac{\dd\E}{\dd\eps}
 =\frac{q}{m}\Gamma(q+1)\eps^{1/m-1}+O(\eps^{2/m-1}).
\]
Integration from zero proves \eqref{eq:mcr}, including the derivative bound. Applying $-q\eps\partial_\eps$ to \eqref{eq:ecr} gives the claimed expansion of $s\E'$. The other two derivative signs follow in the same way from \eqref{eq:mcr} and \eqref{eq:xi}.

\subsection{Zeros of the linearized solution at large heights}\label{sec:node}
We keep $d=1/m$. Recall that $Z(\rho)=\partial_s V_s(\rho)$ is taken at fixed $\rho$.
In terms of the inverse function $\rho(s,v)$ define
\[
 \mathcal Z=s\,\partial_s\log(\rho(s,v)^n)\big|_v.
\]
Since $\partial_s\rho(s,v)=Z/(-V_s')$, we have $\mathcal Z=nsZ/y$. Thus $\mathcal Z$ has the sign of $Z$ for $0<\rho\le R$.

\begin{proof}[Completion of the proof of Proposition~\ref{prop:far}]
We also prove that the zero has central coordinate $x=\log n+O(\eps)$.
By \eqref{eq:odeP},
$\log(\rho^n)=n\log n-(1+d)\log s+\log\farB-v^q$.
In the outer region, at fixed $v$, $s\partial_s z=z/m$ and $s\partial_s\eps=-q\eps$.
Thus the term $\eps^{1/m}z^q=v^q$ in \eqref{eq:logb} is constant in $s$.
As $\partial_z(\log B_0-\eps^{1/m}z^q)=-1/p(z)$ by \eqref{eq:logb}, the chain rule and the fixed-$z$ bound \eqref{eq:blogder} yield
\[
 \mathcal Z=-(1+d)-\frac{z}{mp(z)}+O(\eps^{1/m}+\eps z)<0
 \quad (0\le z\le L).
\]
Indeed $p$ is bounded above and the error is $o(1+z)$ uniformly.

In the central region $s\partial_s x=(T+x)/m$ at fixed $v$.
First take $1\le x\le X$. With $D(x)$ as in the proof of Lemma~\ref{lem:match},
\[
 \mathcal Z=-(1+d)-\frac{Tu}{m}
       +\frac{T+x}{m}D_x-q\eps\,\partial_\eps D(x).
\]
Here $D_x=m(1/P-1)=O(\eps+e^{-cx})$ and $\partial_\eps D=O(1+x)$.
The latter follows by integration from the derivative bound for $D(1)$ and $|\partial_\eps P|\le CP$.
Since $u\ge b$, we can first fix $X_0>\log n$ sufficiently large and then take $\eps$ sufficiently small to obtain $\mathcal Z<0$ throughout $[X_0,X]$.

On the fixed interval $[0,X_0]$ we have
\begin{align*}
 m\eps P\mathcal Z
 &=-m(1+d)\eps P-mq\eps^2 P\,\partial_\eps\log\farB
     +(1+\eps x)(m-nP u^{1/m})\\
 &=n e^{-x}-1+O_{X_0}(\eps)\qquad\text{in } C^1[0,X_0].
\end{align*}
At $x=0$ the product $m\eps P\mathcal Z=mZ$ extends continuously with value $m$. To check the derivative bound use
$P\partial_\eps\log\farB=m\partial_\eps P+P\partial_\eps\log f-dP\,\partial_\eps\log u$.
Lemma~\ref{lem:central} bounds these terms uniformly. After differentiation in $x$ use $P_x=f$ and $(\partial_\eps\log f)_x=m\partial_\eps\bar l-n\partial_\eps l$ for the same bound.
Also $P=1-e^{-x}+O_{X_0}(\eps)$ in $C^1$.
The limiting function has derivative bounded above by a strictly negative number on this fixed interval and has opposite signs at the endpoints. This proves uniqueness and the asserted location of the zero.
\end{proof}

Proposition~\ref{prop:far} also gives a count at a prescribed coefficient. For every sufficiently small fixed $\mu>0$ the problem
$-\Delta_n v=\mu v^{1/m}e^{v^q}$ has exactly two positive solutions in $W^{1,n}_0(B)$, with no restriction on their energy.
Indeed, $\Xi$ tends to zero at both ends by Corollary~\ref{cor:multiplicity} and \eqref{eq:xi}. It is strictly increasing near zero by Proposition~\ref{prop:turn}, strictly decreasing at infinity by \eqref{eq:xi}, and bounded below by a positive number on the intervening compact interval.

\subsection{Concentration, index and signed count}\label{sec:count}
For the planar problem, del Pino, Musso and Ruf \cite[Section~5]{DMR} study concentration at one point by varying its location and scale.
On the ball in dimension $n\ge3$, we can also determine the first correction to the limiting exponential integral along the concentrating branch.

\begin{prop}\label{prop:count}
Let $s_+=v_+(0)$ and $\mu_+=\Xi(s_+)$ be the larger height and its coefficient in Theorem~\ref{th:super}. As $t\downarrow1$,
\begin{align}
 \mu_+&\sim n^n e^{-H_m}\left(\frac{t-1}{A_n}\right)^{1/q},\label{eq:sheight}\\
 \mathcal J(v_+)
 &=1+e^{H_m}+q\Gamma(q+1)\left(\frac{t-1}{A_n}\right)^{1/n}
       +O_n((t-1)^{2/n}),\label{eq:smass}\\
 |B|^{-1}e^{v_+^q}\dd x&\rightharpoonup |B|^{-1}\dd x+e^{H_m}\delta_0
      \quad\text{on }\overline B.\notag
\end{align}
For all $t>0$ the number of nonnegative critical points is bounded by a constant depending only on $n$.
With $t_{\max}=\max_{s>0}\E(s)$ as in Section~\ref{sec:roots}, the set $\mathfrak C_n=\{\E(s):s>0,\ \E'(s)=0\}$ is a finite subset of $(1,t_{\max}]$.
The constrained kernel at $Y_s$ is trivial if $\E'(s)\ne0$ and is spanned by $\partial_sY_s$ otherwise.
Let $i(s)$ be the constrained Morse index at $Y_s$ for $\|\nabla v\|_n^n/n-\Xi(s)|B|\mathcal J(v)/q$, and let $k(s)$ count the zeros of $Z$ in $(0,R(s))$. Then
\[
 i(s)=
 \begin{cases}
 k(s)-1,&\E'(s)=0\ \text{or}\ \Xi'(s)\E'(s)<0,\\
 k(s),&\text{otherwise}.
 \end{cases}
\]
The following identities hold for each $s$ with $\E'(s)\ne0$ and each $t>0$ outside $\mathfrak C_n$, respectively.
\begin{equation}\label{eq:count}
 (-1)^{i(s)}=\operatorname{sgn}\E'(s),\qquad
 \sum_{\E(s)=t}(-1)^{i(s)}=
 \begin{cases}1,&0<t\le1,\\0,&t>1.\end{cases}
\end{equation}
In particular the number at a regular supercritical energy is even.
\end{prop}

For the disk, the Leray--Schauder degree formula of Malchiodi, Martinazzi and Thizy \cite[Theorem 1.2]{MMT} with $p=2$ and $\chi(B)=1$ gives one at energies $0<\beta\le4\pi$ and zero above $4\pi$.
In \eqref{eq:count} the sign attached to each solution in higher dimensions is obtained directly from the number of zeros of a radial linearized solution.

\begin{proof}[Proof of Proposition~\ref{prop:count} and completion of Theorem~\ref{th:super}]
For $0<t=\lambda^m\le1$, Theorem~\ref{th:unique} gives the maximizers $\pm c_n\lambda^{1/q}U_\lambda$ after rescaling. Under $v=\lambda^{1/q}w$ and $\mu=\lambda^{m-1}\Lambda_\lambda$ the Lagrangian in Section~\ref{sec:fixedenergy} becomes
\[
 \lambda^m\left(\frac1n\|\nabla w\|_n^n
 -\frac{\Lambda_\lambda}q\int_B E_\lambda(|w|^q)\dd x\right)
 -\frac{\mu|B|}{q}.
\]
The scaling identifies the two tangent spaces, so coercivity in Theorem~\ref{th:unique} gives nondegeneracy. This proves part~\textup{(i)}.

For $1<t<1+\eta$ let $s_-<s_+$ be the two roots found in Section~\ref{sec:roots}. Thus $v_\pm=Y_{s_\pm}$, $s_-\to s_*$ and $s_+\to\infty$ as $t\downarrow1$.
At the larger height, \eqref{eq:ecr} gives
$\eps^{1/m}=((t-1)/A_n)^{1/n}(1+O_n((t-1)^{1/n}))$, hence the equivalent for $s_+$ and, by \eqref{eq:mcr} and \eqref{eq:xi}, formulas \eqref{eq:sheight} and \eqref{eq:smass}.
By \eqref{eq:slopelimit}, $|Y_s'(r)|\le 4n s^{-1/m}/r$.
Thus $Y_s\to0$ in $C^1$ on each annulus $r_0\le r\le1$ with $r_0>0$.
Together with the limits of the total masses this proves both assertions on convergence of measures.

Section~\ref{sec:roots} gives finiteness of $\mathfrak C_n$ and the uniform bound on the number of roots. The same compactness and analyticity argument applied to $\Xi'$ using Proposition~\ref{prop:turn} and \eqref{eq:xi} bounds the number for a prescribed positive coefficient, without an energy restriction.

We next relate the index to the zeros of the linearized solution. Keep $W_s=\partial_sY_s$ and $\mathfrak l_s(\phi)=\int_B g(Y_s)\phi\dd x$.
Extend $\mathcal Q_s$ of Section~\ref{sec:pair} to all variations by using the definition of $Q_\lambda$ in Section~\ref{sec:var} with $Y_s,\Xi(s),g$ in place of $v_\lambda,\Lambda_\lambda,g_\lambda$.
For fixed $s>0$, $-Y_s'(r)\simeq r^{1/m}$ and $Y_s(r)\simeq 1-r$ uniformly for $0<r<1$, with constants depending on $n,s$. Hence $\mathcal Q_s$ is continuous on $\HH$.
Identity \eqref{eq:pair} holds at every height by taking spherical averages.
The proof of \eqref{eq:ground} gives strict positivity on the subspace with zero spherical mean.

We compute the index and kernel in $\HH$. The tangent vectors in $W^{1,n}_0(B)$ are dense in $\ker\mathfrak l_s$ by the correction in Section~\ref{sec:var}. Approximating a basis of any finite-dimensional negative subspace preserves negative definiteness, since the matrix entries converge. Thus the two indices agree. A tangent vector in $W^{1,n}_0(B)$ annihilating all such tangent tests also annihilates their closure. The kernel vectors found below belong to $W^{1,n}_0(B)$, so the nullities agree as well.

For $s>0$ set $z(r)=Z(Rr)$.
By the Wronskian argument in Section~\ref{sec:nondeg}, all radial homogeneous solutions of finite weighted energy are multiples of $z$.
Thus the full kernel of $\mathcal Q_s$ is trivial for $\Xi'\ne0$ and equals $\R z=\R W_s$ for $\Xi'=0$, by \eqref{eq:Z} and $W_s(r)=z(r)+rR'V_s'(Rr)$.

Let $r_1<\cdots<r_k$ be the zeros of $z$ in $(0,1)$, with $k=0$ if there are none. Put $P_1=mr^m|Y_s'|^{n-2}$.
They are simple and finite in number. Indeed $z(0)=1$, and accumulation in $(0,1]$ would force both $z$ and $z'$ to vanish there. At $r=1$ the linear system for $(z,P_1z')$ has integrable coefficients since $g'(Y_s)=O_s((1-r)^{1/m-1})$.
For a smooth compactly supported radial function $\phi$ vanishing at the $r_i$, test the equation on each interval with $\phi^2/z$ and complete the square to obtain
\[
 \mathcal Q_s(\phi,\phi)=|\cS|\int_0^1 P_1 z^2|(\phi/z)'|^2\dd r\ge0 .
\]
The boundary terms vanish at the simple zeros since $\phi$ vanishes there. At zero use $P_1 z'\to0$ and $z(0)=1$.
Evaluation at $r_i$ is continuous on the radial subspace. Correcting approximations at these points with smooth functions of disjoint supports gives nonnegativity on the corresponding closed subspace.
Positivity on functions of zero spherical mean now bounds the full index by $k$.

If $k>0$, let $r_0=0$ and $z_i=z\mathbf1_{[r_{i-1},r_i]}$ for $1\le i\le k$.
Then $z_i\in\HH$, $\mathcal Q_s(z_i,z_j)=0$, and for smooth compactly supported radial $\phi$,
\[
 \mathcal Q_s(z_i,\phi)=|\cS|[P_1 z'\phi]_{r_{i-1}}^{r_i}.
\]
In the variables $\phi(r_1),\ldots,\phi(r_k)$ the right hand sides form a lower triangular system with nonzero diagonal since $P_1z'$ vanishes at zero.
Choose such functions $\phi_j$ with $\mathcal Q_s(z_i,\phi_j)=-\delta_{ij}$.
The matrix on $z_i+\tau\phi_i$ is $-2\tau\,\mathrm{Id}+O_s(\tau^2)$, negative definite for small positive $\tau$.
Thus the full index is $k$.

We now impose the energy constraint. By \eqref{eq:Z} and \eqref{eq:EM}, simultaneous vanishing of $\Xi'$ and $\E'$ would give $Z(R)=Z'(R)=0$.
If $\E'=0$, then $\mathfrak l_s(W_s)=0$ and $W_s$ belongs to the constrained kernel by \eqref{eq:pair}.
Every $\phi$ in this kernel satisfies $\mathcal Q_s(\phi,\cdot)=c\mathfrak l_s$. Since $\Xi'\ne0$, the full kernel is trivial and $\phi=(c/\Xi')W_s$.
Choose $\psi\in\HH$ with $\mathfrak l_s(\psi)=1$. On $\operatorname{span}\{W_s,\psi\}$ the matrix of $\mathcal Q_s$ has determinant $-(\Xi')^2<0$. This plane has one negative direction and splits off as an orthogonal summand for $\mathcal Q_s$. Its orthogonal complement is tangent by \eqref{eq:pair}, and the tangent space is the direct sum of that complement and the null line $\R W_s$. Thus $i(s)=k-1$ when $\E'=0$.

If $\E'\ne0$, then $\mathfrak l_s(W_s)=|B|M'/q\ne0$ and \eqref{eq:pair} gives the $\mathcal Q_s$-orthogonal decomposition $\HH=\ker\mathfrak l_s\oplus\R W_s$.
The full kernel has zero intersection with the tangent space. Hence the constrained kernel is trivial.
The sign on the line is $\operatorname{sgn}(\Xi'\E')$, so
\[
 i(s)=k-\mathbf1_{\{\Xi'\E'<0\}} .
\]
For $\Xi'\ne0$ we have $\operatorname{sgn}\Xi'=\operatorname{sgn}z(1)=(-1)^k$.
If $\Xi'=0$, the endpoint is a simple zero and $\operatorname{sgn}\E'=-\operatorname{sgn}z'(1)=(-1)^k$.
This gives $(-1)^{i(s)}=\operatorname{sgn}\E'$.
This argument only requires $\E'(s)\ne0$ at the solution in question.
For $t\notin\mathfrak C_n$ the crossings alternate in direction, beginning with an upward crossing whenever a root exists. For $0<t\le1$ there is exactly one crossing. For $t>1$ the crossings occur in pairs by Section~\ref{sec:roots}. Thus \eqref{eq:count} holds, with each upward crossing contributing one even index and each downward crossing one odd index. The description of the kernel identifies $\mathfrak C_n$ with the exceptional set in Theorem~\ref{th:super}~\textup{(iii)}.

It remains to distinguish the two solutions as $t\downarrow1$. At $s=s_*$, Proposition~\ref{prop:turn} gives $\Xi'<0$, hence $z(1)<0$ by \eqref{eq:Z}. Since $z(0)=1$ and $Z/(-V_s')$ is strictly decreasing by Proposition~\ref{prop:branch}, we have $k=1$.
This persists nearby by continuous dependence in $C^1$ on compact interior intervals and in $C[0,1]$, since both endpoint values of $z$ are nonzero.
At large heights Proposition~\ref{prop:far} again gives $k=1$ and $\Xi'<0$.
Since $\E'(s_-)>0>\E'(s_+)$, the constrained indices are zero and one, respectively.
At $s_+$ the tangent space also contains positive directions of zero spherical mean.
Approximate directions of either sign by smooth tangent vectors and normalize the perturbed functions to the prescribed energy. The opposite signs of the second derivatives give the saddle point assertion.

For the smaller height we prove local maximality even among functions of no greater energy. If this failed arbitrarily close to $s_*$, there would be $s_j\to s_*$ and $0\ne h_j\to0$ in $W^{1,n}_0(B)$ such that, with $w_j=Y_{s_j}$,
\[
 \|\nabla(w_j+h_j)\|_n\le\|\nabla w_j\|_n,\qquad
 \mathcal J(w_j+h_j)\ge\mathcal J(w_j).
\]
Since $w_j\to v_1$ in $C^1(\overline B)$, Lemma~\ref{lem:local} applies with $\lambda_j=1$ and $\Lambda_j=\Xi(s_j)$.
By \eqref{eq:local}, for large $j$,
\[
 \frac{|B|}q\big(\mathcal J(w_j+h_j)-\mathcal J(w_j)\big)
 =P_{1,w_j}(h_j)-\frac{\delta_j^2}{\Xi(s_j)}<0 ,
\]
a contradiction. Choosing $0<\delta_n<\eta$ sufficiently small gives all the assertions of part~\textup{(ii)} on the same interval.
\end{proof}

We conclude with the weighted problem. For $0\le\beta<1$ and $\kappa=1-\beta$, recall that
\[
 \mathcal J_\beta(v)=\frac{\kappa}{|B|}\int_B |x|^{-n\beta}e^{\kappa|v|^q}\dd x
                    =\mathcal J(T_\kappa v).
\]

\begin{cor}\label{cor:superweight}
For each $t>0$ the nonnegative critical points of $\mathcal J_\beta$ on $\mathcal T_t$ are $v=T_{1/\kappa}Y_s$ with $\E(s)=t$. They satisfy
\[
 -\Delta_n v=\Xi(s)\kappa^2|x|^{-n\beta}v^{1/m} e^{\kappa v^q}\quad\text{in }B .
\]
The number of solutions, their constrained indices and their nullities agree with those for $\beta=0$.
In particular the two solutions for $1<t<1+\delta_n$ are a strict local maximum and a saddle point, with the same $\delta_n$ as in Theorem~\ref{th:super}.
For fixed $\beta$, the former converges in $W^{1,n}_0(B)$ to $c_n U_{1,\beta}$ as $t\downarrow1$.
\end{cor}
\begin{proof}
The proof of symmetry in Section~\ref{sec:sym} applies at energy $c_n^nt$.
On radial functions $T_\kappa$ preserves the energy and transforms the equation into \eqref{eq:superPDE} with the same coefficient. For the converse, the radial flux pairs only with the spherical average of a test function, so the inverse transform solves the weak equation for all tests.
Differentiating \eqref{eq:transformb} at a radial function shows that $T_\kappa$ preserves the tangency condition for arbitrary variations.
The identities for the quadratic forms in the proof of Theorem~\ref{th:unique} hold at every such pair, by differentiating the same energy identity.
On radial variations they give equality. On the subspace of zero spherical mean, strict positivity follows from \eqref{eq:ground} and the nonnegative additional angular term.
The two subspaces are orthogonal for the form. The norm comparison in the proof of Theorem~\ref{th:unique} identifies the completions for each fixed $\kappa>0$, isometrically on radial functions. Projection onto the radial space is injective on any negative subspace and its image is still negative. A kernel vector has vanishing angular component by testing against that component. This proves the index and kernel assertions. For fixed $\kappa>0$, $T_\kappa$ and its inverse are bounded on $W^{1,n}_0(B)$. The density argument for the index therefore applies here too, and any radial kernel generator is the inverse image of $W_s$. The radial negative direction and an angular positive direction give the saddle point as before.

If $v\in\mathcal T_t$ is close to $T_{1/\kappa}v_-$, then $w=T_\kappa v$ is close to $v_-$ and $\|\nabla w\|_n^n\le c_n^nt$.
The local maximality just proved under the energy inequality gives $\mathcal J_\beta(v)=\mathcal J(w)<\mathcal J(v_-)$ unless $w=v_-$, that is, $v=T_{1/\kappa}v_-$.
Finally the inverse map is bounded for fixed $\kappa>0$, giving the asserted convergence.
\end{proof}
For fixed $s,\kappa$ the central expansion gives $|(T_{1/\kappa}Y_s)'(r)|\simeq r^{q\kappa-1}$ near zero, with constants depending on $n,s,\kappa$. In particular the radial derivative is unbounded there if $q\kappa<1$.

\medskip
\noindent\textbf{Use of AI.}
The author used ChatGPT and Codex to assist with literature searches, the development and verification of mathematical arguments, and the drafting and revision of the manuscript. The author independently verified all proofs and references and takes full responsibility for the final manuscript.

\setlength{\bibsep}{6pt plus 1pt minus 1pt}

\end{document}